\documentclass{amsart}

\usepackage{amssymb}
\usepackage{mathtools}
\usepackage{mathrsfs}
\usepackage{enumitem}
\usepackage{tikz-cd}
\usepackage[T1]{fontenc}
\usepackage{lmodern}
\usepackage[pdfborder={0 0 0.7}]{hyperref}
 
\newcommand{\perf}{\mathrm{perf}}

\theoremstyle{plain}
\newtheorem{theorem}{Theorem}[section]
\newtheorem{corollary}[theorem]{Corollary}
\newtheorem{lemma}[theorem]{Lemma}
\newtheorem{proposition}[theorem]{Proposition}

\theoremstyle{definition}
\newtheorem{definition}[theorem]{Definition}

\theoremstyle{remark}
\newtheorem{remark}[theorem]{Remark}

\numberwithin{equation}{section}

\newcommand{\Ainfp}{\mathbb A_{\mathrm{inf},1}}
\newcommand{\Acrisp}{\mathbb A_{\mathrm{cris},1}}
\newcommand{\Fet}{\mathrm{F\acute et}}
\newcommand{\et}{\mathrm{\acute{e}t}}
\newcommand{\im}{\operatorname{im}}
\newcommand{\N}{\mathbb{N}}
\newcommand{\Z}{\mathbb{Z}}
\newcommand{\Q}{\mathbb{Q}}
\newcommand{\F}{\mathbb{F}}
\newcommand{\eps}{\varepsilon}

\newcommand{\st}{\::\:}

\newcommand{\bra}{\left\langle}
\newcommand{\ket}{\right\rangle}
\newcommand{\vi}{\varphi}
\newcommand{\w}{\omega}
\newcommand{\id}{\operatorname{id}}
\newcommand{\Aut}{\operatorname{Aut}}
\newcommand{\End}{\operatorname{End}}
\newcommand{\mc}{\mathcal}
\newcommand{\mf}{\mathfrak}
\newcommand{\ti}{\textit}
\newcommand{\Gal}{\operatorname{Gal}}
\newcommand{\Spec}{\operatorname{Spec}}
\newcommand{\ms}{\mathscr}
\newcommand{\Vect}{\mathrm{Vect}}
\newcommand{\Spa}{\operatorname{Spa}}

\newcommand{\Rep}{\operatorname{Rep}}
\newcommand{\Loc}{\operatorname{Loc}}
\newcommand{\Spf}{\operatorname{Spf}}
\newcommand{\Fil}{\operatorname{Fil}}
\newcommand{\Acris}{\mathbb A_{\mathrm{cris}}}
\newcommand{\Ainf}{\mathbb A_{\mathrm{inf}}}
\newcommand{\Tor}{\operatorname{Tor}}
\newcommand{\Ext}{\operatorname{Ext}}
\newcommand{\Mod}{\operatorname{Mod}}
\newcommand{\rank}{\operatorname{rank}}
\newcommand{\DD}{\mathrm{DD}}
\newcommand{\CR}{\mathrm{CR}}
\newcommand{\MIC}{\mathrm{MIC}}
\newcommand{\FilIsoc}{\mathrm{FilIsoc}}

\usepackage{relsize}
\usepackage[bbgreekl]{mathbbol}

\DeclareSymbolFontAlphabet{\mathbb}{AMSb}
\DeclareSymbolFontAlphabet{\mathbbl}{bbold}
\newcommand{\Prism}{{\mathlarger{\mathbbl{\Delta}}}}

\makeatletter

\let\tocwrite@orig\@tocwrite
\def\subsection@name{subsection}
\renewcommand{\@tocwrite}[2]{%
	\def\@tempa{#1}%
	\ifx\@tempa\subsection@name
	\ifnum\@toclevel=0 \else\tocwrite@orig{#1}{#2}\fi
	\else\tocwrite@orig{#1}{#2}\fi
}

\renewcommand*\env@matrix[1][*\c@MaxMatrixCols c]{%
	\hskip -\arraycolsep
	\let\@ifnextchar\new@ifnextchar
	\array{#1}}
\makeatother

\title{Semistable \texorpdfstring{$\Z_p$}{Zp}-local systems and relative Breuil modules}

\author{Nicolas Diaz-Wahl}
\address{Department of Mathematics, Purdue University, West Lafayette, IN 47907, USA}
\date{}

\makeatletter
\def\@textbottom{\vskip 0pt plus 24pt}
\makeatother
\allowdisplaybreaks[1]
\hypersetup{pdftitle={Semistable Zp-local systems and relative Breuil modules},pdfauthor={Nicolas Diaz-Wahl}}
\begin{document}
	\begin{abstract}
		Let $p\geq 3$ be a prime, and $K/\Q_p$ be a $p$-adic field with absolute ramification index $e$. We extend Liu's integral classification of lattices in semistable representations to the setting of $p$-adic local systems on affinoid rigid analytic varieties admitting semistable formal models. For a small semistable base ring $R$ over $\mc O_K$, we define a category of relative Breuil modules over the associated Breuil ring $S_R$. When $eh<p-1$, we establish an equivalence of categories between semistable $\Z_p$-local systems with Hodge--Tate weights in $[0,h]$ and relative Breuil modules of weight $h$. The proof combines Moon's classification of strongly divisible lattices over the completed Shilov points with the purity theorem for prismatic semistability of Du, Liu, Moon, and Shimizu.
	\end{abstract}
	\maketitle
	
	\tableofcontents

	\section{Introduction}\label{sec:introduction}
	Fix a prime number $p\geq 3$. Let $k$ be a perfect field of characteristic $p$, $W(k)$ its ring of Witt vectors, $K_0 = W(k)[p^{-1}]$, $K/K_0$ a finite totally ramified extension, and $e = e(K/K_0)$ the absolute ramification index. In particular, $K$ is a complete discretely valued field of mixed characteristic $(0,p)$ with perfect residue field. Let $\mc O_K$ denote the ring of integers of $K$, $\pi$ a uniformizer, and $E(u)\in W(k)[u]$ the minimal polynomial of $\pi$.
	\subsection*{Motivation and background}
	The earliest results on the classification of integral lattices in $p$-adic Hodge theory are due to Fontaine and Laffaille \cite{fontaine1982construction}, who worked over an unramified base ring and with small Hodge--Tate weights ($0\leq h<p-1$, the so-called \ti{Fontaine--Laffaille range}). Later, Breuil introduced what he called \ti{strongly divisible modules}, now known as \ti{Breuil modules}, and conjectured that these should classify lattices in semistable representations in the Fontaine--Laffaille range (see \cite{breuil2002integral} and its references), with unrestricted ramification. Breuil's conjecture was proved by Liu \cite{liu2008lattices}. Kisin \cite{kisin2006crystalline} recast much of the integral theory in terms of finite-height Frobenius modules, now known as \ti{Breuil--Kisin modules}, which play a central role in many modern approaches, including this paper. We establish a relative version of Liu's classification for semistable $\Z_p$-local systems over a semistable base ring, albeit with restricted ramification.
	
	The prismatic theory \cite{bhatt2022prisms,bhatt2021prismatic} has dramatically improved our understanding of integral $p$-adic Hodge theory. If $X$ is a $p$-adic formal scheme, the absolute prismatic site $X_\Prism$ consists of diagrams $\Spf A\hookleftarrow\Spf A/I\to X$ where $(A,I)$ is a bounded prism. There is also a logarithmic variant, established by Koshikawa \cite{koshikawa2022logarithmicprismaticcohomologyi}. For a bounded $p$-adic log formal scheme $(X,M_X)$, he associates the \ti{absolute log prismatic site} $(X,M_X)_\Prism$ consisting of the same diagrams as before but where $(A,I,M_{\Spf A})$ is a \ti{log prism} (cf. \ti{loc. cit.} for the precise definition). In both the ``classical'' and logarithmic cases, these sites come equipped with a structure sheaf of commutative rings $\mc O_\Prism$ with a Frobenius endomorphism $\vi$, and a distinguished ideal sheaf $\mc I_\Prism\subseteq\mc O_\Prism$ (each obtained by evaluating at the corresponding structures of a (log) prism $(A,I)$ or $(A,I,M_{\Spf A})$). The cohomology of the structure sheaf $\mc O_\Prism$ interpolates between classical $p$-adic cohomology theories, such as the \'{e}tale cohomology of the generic fiber and crystalline cohomology of the special fiber (\cite[Thm. 1.8]{bhatt2022prisms} or \cite[Thm. 2]{koshikawa2025logarithmic} in the logarithmic case).
	
	The sheaves on the prismatic site also interpolate between the coefficient objects of \'{e}tale and crystalline cohomology, namely $\Z_p$-local systems and filtered isocrystals. The category of \ti{prismatic $F$-crystals} $\Vect^\vi(X_\Prism)$ is the category of pairs $(\mc E_\Prism,\vi_{\mc E_\Prism})$ consisting of a vector bundle $\mc E_\Prism$ on $X_\Prism$ and a $\vi$-semilinear map
	\[
	\vi_{\mc E_\Prism}:\mc E_\Prism\longrightarrow
	\mc E_\Prism[\mc I_\Prism^{-1}]
	\]
	whose linearization
	\[
	\Phi_{\mc E_\Prism}:\vi^*\mc E_\Prism[\mc I_\Prism^{-1}]
	\xrightarrow{\sim}\mc E_\Prism[\mc I_\Prism^{-1}]
	\]
	is an isomorphism. When $X$ is smooth over $\mc O_K$, there is a fully faithful \ti{\'{e}tale realization functor}
	\[T_{\mathrm{et}}:\Vect^{\vi}(X_\Prism)\to\Loc_{\Z_p}(X_\eta).\]
	The main theorem \cite[Thm. 1.2]{bhatt2021prismatic} of Bhatt and Scholze states that when $X=\Spf\mc O_K$, the essential image of the \'{e}tale realization consists of the $G_K$-stable $\Z_p$-lattices in crystalline representations (identifying $\Loc_{\Z_p}((\Spf\mc O_K)_\eta)\simeq\Rep_{\Z_p}(G_K)$). The category of prismatic $F$-crystals and the \'{e}tale and crystalline realization functors also make sense in the log prismatic setup. In this context, Du and Liu \cite{du2024prismatic} and Yao \cite{yao2023mathbb} show that the \'{e}tale realization establishes an equivalence between log prismatic $F$-crystals and $G_K$-stable $\Z_p$-lattices in semistable representations.
	
	The geometric character of the prismatic theory allows one to consider the theory above in the context of general $p$-adic formal schemes, not just $\Spf\mc O_K$. In work of Guo and Reinecke \cite{guo2024prismatic}, the authors define a category $\Vect^{\mathrm{an},\vi}(X_\Prism)$ of \ti{analytic prismatic $F$-crystals} generalizing prismatic $F$-crystals to compatible systems of vector bundles on $\Spec A\setminus V(p,I)$ for each prism $(A,I)$. They prove the following.
	\begin{theorem}[{\cite{guo2024prismatic,du2024completed}}]\label{thrm:analytic-prismatic-crystal-equals-crystalline-galois-rep}
		Let $X$ be a smooth $p$-adic formal scheme over $\mc O_K$. There is an equivalence of categories
		\[T_{\mathrm{et}}:\Vect^{\mathrm{an},\vi}(X_\Prism)\xrightarrow{\sim}\Loc_{\Z_p}^{\mathrm{cris}}(X_\eta).\]
	\end{theorem}
	The notion of crystallinity for a $\Z_p$-local system is due to Brinon \cite{brinon2008representations}, who constructs relative crystalline period rings for suitable $p$-adic base rings and defines crystallinity by the corresponding admissibility condition. An analogous notion of semistability is not available for general local systems. Instead, for a semistable $p$-adic log formal scheme $(X,M_X)$, \cite[Def. 3.26]{du2024log} calls a $\Z_p$-local system $\mathbb L$ on $X_\eta$ \ti{prismatic $X$-semistable} if it lies in the essential image of the \'{e}tale realization functor
	\[
	T_{\mathrm{et}}:
	\Vect^{\mathrm{an},\vi}((X,M_X)_\Prism)
	\longrightarrow
	\Vect((X,M_X)_\Prism,\mc O_\Prism[\mc I_\Prism^{-1}]^\wedge_p)^{\vi=1}
	\xrightarrow{\sim}
	\Loc_{\Z_p}(X_\eta).
	\]
	The first arrow is scalar extension along $\mc O_\Prism\to\mc O_\Prism[\mc I_\Prism^{-1}]$, and the isomorphism is \cite[Thm. 3.14]{du2024log} (\cite[Cor. 3.8]{bhatt2021prismatic} when $M_X$ is trivial).
	
	The main result of \cite{du2024log} is the \ti{prismatic purity theorem}, which is crucial to our paper. Let $(X,M_X)$ be a semistable $p$-adic log formal scheme over $\mc O_K$. Its irreducible components determine completed traits $\Delta_j$ with natural morphisms $\iota_j:\Delta_j\to X$, and the associated rank-one points of $X_\eta$ are the Shilov points. We use the precise notation fixed in Definition \ref{def:shilov-point-scheme} below.
	\begin{theorem}[{\cite[Thm. 1.6, Thm. 3.14]{du2024log}}]
		A $\Z_p$-local system $\mathbb L$ on $X_\eta$ is prismatic $X$-semistable if and only if $(\iota_j)^*\mathbb L$ is prismatic $\Delta_j$-semistable on $(\Delta_j)_\eta$ for every $j$.
	\end{theorem}
	Furthermore, prismatic semistability at the Shilov points can be detected via $\mc O\mathbb B_{\mathrm{st}}$-admissibility \cite[Thm. 4.1]{du2024log}; in particular, the corresponding lattices with Hodge--Tate weights in $[0,h]$, $h\leq p-2$, are classified by strongly divisible modules \cite{moon2024strongly}.
	
	There is yet another equivalent notion of semistability. Fix a $\Z_p$-local system $\mathbb L$ on $X_{\eta,\mathrm{pro\acute{e}t}}$, and $(\mc E_\Q,\vi_{\mc E_\Q})$ an $F$-isocrystal on the special fiber $(X_1,M_{X_1}):=(X,M_X)\otimes_{\Z_p}\Z/p$. Following Faltings \cite[p. 67]{Faltings}, \cite{du2024log} define these objects to be \ti{associated} if there is a Frobenius-compatible isomorphism of sheaves of $\mathbb B_{\mathrm{cris}}$-modules on $X_{\eta,\mathrm{pro\acute{e}t}}$ \[\mc E_\Q(\mathbb B_{\mathrm{cris}})\simeq\mathbb B_{\mathrm{cris}}\otimes_{\Z_p}\mathbb L.\]
	\begin{theorem}[{\cite[Cor. 5.2]{du2024log}}]
		A $\Z_p$-local system on $X_\eta$ is prismatic semistable if and only if it is associated to an $F$-isocrystal on $(X_1,M_{X_1})_{\mathrm{CRIS}}$.
	\end{theorem}
	Furthermore, there is an \ti{isocrystalline realization functor}
	\[D_{\mathrm{isoc}}:\Vect^{\mathrm{an},\vi}((X,M_X)_\Prism)\to\Vect^\vi_\Q((X_1,M_{X_1})_{\mathrm{CRIS}}).\]
	The interpolation of \'{e}tale and crystalline coefficient objects is made precise as follows:
	\begin{proposition}[{\cite[Prop. 3.42]{du2024log}}]
		For an analytic prismatic $F$-crystal $\mc E_\Prism$ over $(X,M_X)$, its \'{e}tale realization $T_{\mathrm{et}}(\mc E_\Prism)$ and its isocrystalline realization $D_{\mathrm{isoc}}(\mc E_\Prism)$ are associated.
	\end{proposition}
	\subsection*{Main results}
	Key to our main theorem is the Breuil realization, an integral refinement of the isocrystalline realization in the Fontaine--Laffaille range, which we eventually show to be an equivalence of categories. We make this precise as follows. Fix $1\leq m\leq d$ and set
	\[R^0 := \mc O_K\bra T_1,\dots,T_m,T_{m+1}^{\pm1},\dots,T_d^{\pm1}\ket/(T_1\cdots T_m -\pi).\]
	Let $R$ be a \ti{semistable base ring}, i.e. a connected $\mc O_K$-algebra equipped with a $p$-completely \'{e}tale map $R^0\to R$ inducing a bijection on the irreducible components of the special fibers. Set $X=\Spf R$, and let $M_X$ be the log structure on $X$ induced by $\N^d\to R,e_i\mapsto T_i$ for $i = 1,\dots,d$. We call $(X,M_X)$ a \ti{small affine}. A $p$-adic log formal scheme over $\mc O_K$ is \ti{semistable} if it is \'{e}tale locally isomorphic to a small affine. Set
	\[\mf S_{R^0} := W(k)\bra T_1,\dots,T_m,T_{m+1}^{\pm1},\dots,T_d^{\pm1}\ket[[u]]/(T_1\cdots T_m-u)\]
	with Frobenius $\vi(T_i) = T_i^p$, and let $\mf S$ be the unique $(p,E(u))$-completely \'{e}tale $\mf S_{R^0}$-algebra lifting $R^0\to R$. The tuple $(\mf S,(E(u)),M_{\Spf\mf S})$ is an object of $(X,M_X)_\Prism$ via the isomorphism $\mf S/(E(u))\xrightarrow{\sim}R$ sending $u\mapsto\pi$, called the \ti{Breuil--Kisin log prism}. We also set $S$ to be the $p$-adically completed divided power envelope of $\mf S\to R/p:u\mapsto\pi$, and equip it with the log structure $M_{\Spf S}$ induced from $(\mf S,M_{\Spf\mf S})$ via the composition $\mf S\xrightarrow{\vi}\mf S\to S$ where the second arrow is the inclusion. As such, we obtain a map of log prisms $\vi:(\mf S,(E(u)),M_{\Spf\mf S})\to(S,(p),M_{\Spf S})$. The ring $S$ also comes with the usual $p$-adically completed divided power filtration $\Fil^\bullet S$, where $\Fil^iS\subseteq S$ is the $p$-adic closure of the ideal generated by $\gamma_j(E(u))$ for $j\geq i$.
	
	Choose an integer $h\geq 0$ so that $eh<p-1$. Over $\mf S$, there is the category of \ti{projective Breuil--Kisin modules of height at most $h$} $\Mod^{\vi,h,\mathrm{proj}}(\mf S)$, consisting of pairs $(\mf M,\vi_{\mf M})$ where $\mf M$ is a finite projective $\mf S$-module and $\vi_{\mf M}$ is a $\vi$-semilinear endomorphism whose linearization $\Phi_{\mf M}$ has cokernel killed by $E(u)^h$. Over $S$, there is the category of \ti{projective Breuil modules of weight $h$} $\Mod^{\vi,h,\mathrm{proj}}(S)$, consisting of triples $(\ms M,\Fil^h\ms M,\vi_h)$ where $\ms M$ is a finite projective $S$-module, $\Fil^h\ms M$ is a certain submodule of $\ms M$ (obtained as the highest-weight piece of a certain Nygaard filtration), and $\vi_h:\Fil^h\ms M\to\ms M$ is a $\vi$-semilinear map whose image generates $\ms M$, satisfying certain compatibilities with the Frobenius on $S$. We require that $\ms M/\Fil^h\ms M$ admit a resolution of length at most one by finite projective $\mf S$-modules. There is a natural functor
	\[\underline{\ms M}:\Mod^{\vi,h,\mathrm{proj}}(\mf S)\to\Mod^{\vi,h,\mathrm{proj}}(S).\]
	Proposition \ref{prop:equivalence-of-cat-bk-and-b} (generalizing \cite[Prop. 6.3]{kim2015relative}) shows that this is an equivalence of categories. We further enhance the target category to $\Mod^{\vi,h,\nabla,\mathrm{proj}}(S)$, consisting of tuples $(\ms M,\Fil^h\ms M,\vi_h,\nabla)$ where the underlying triple $(\ms M,\Fil^h\ms M,\vi_h)$ is an object of $\Mod^{\vi,h,\mathrm{proj}}(S)$ and
	\[\nabla:\ms M\to\ms M\otimes_S\w^1_S\]
	is a quasi-nilpotent integrable log connection, which is Griffiths transversal to $\Fil^h\ms M\subseteq\ms M$ and with respect to which the divided Frobenius $\vi_h$ is horizontal (Definition \ref{def:relative-breuil-modules}). This gives the target category for the Breuil realization functor. Let $\Vect^{\vi,h}((X,M_X)_\Prism)$ denote the full subcategory of $\Vect^{\vi}((X,M_X)_\Prism)$ whose objects $(\mc E_\Prism,\vi_{\mc E_\Prism})$ are effective and have the property that $\operatorname{coker}(\Phi_{\mc E_\Prism})$ is killed by $\mc I_\Prism^h$. 
	\begin{proposition}[Proposition \ref{prop:griffiths-transversality}, Lemma \ref{lem:breuil-realization-commutes-with-base-change}]
		There is a natural functor 
		\[\mathbb M_{\mathrm{Breuil}}:\Vect^{\vi,h}((X,M_X)_\Prism)\to\Mod^{\vi,h,\nabla,\mathrm{proj}}(S)\]
		which is compatible with base change along the Shilov points and refines $D_{\mathrm{isoc}}$ (Proposition \ref{prop:breuil-vs-crystalline-realization}).
	\end{proposition}
	We call $\mathbb M_{\mathrm{Breuil}}$ the \ti{Breuil realization functor}. Conversely, given an object $(\ms M,\Fil^h\ms M,\vi_h,\nabla)$, we associate to it a $\Z_p[G_R]$-module
	\[T_{\mathrm{cris}}(\ms M):=\bigl(\Acris(\overline{R})\widehat\otimes_{S}\Fil^h\ms M\bigr)^{\vi_h=1}\]
	where $G_R$ is the \'{e}tale fundamental group of $\Spec R[p^{-1}]$ and $\Acris(\overline R)$ is the period ring of Section~\ref{subsec:ainf-and-acris-prisms}. The $G_R$-action is defined via a Taylor formula involving the components of $\nabla$ (see \eqref{eq:galois-action-taylor-formula}). A key point is that this $T_{\mathrm{cris}}(\ms M)$ is in fact a finite free $\Z_p$-module. This follows from Theorems \ref{thrm:comparison-of-galois-reps} and \ref{thrm:semistable-etale-phi-modules}, which give, respectively, the comparison of $T_{\mf S}(\mf M)$ with $T_{\mathrm{cris}}(\ms M)$, as well as the required theory of \'{e}tale $\vi$-modules over semistable base rings. Furthermore, by base-change compatibility of the $T_{\mathrm{cris}}$ functor, the prismatic purity theorem of \cite{du2024log}, and the comparison between the de Rham and Nygaard-filtered realizations (Proposition \ref{prop:de-rham-nygaard-comparison}), we deduce that
	\begin{proposition}[Proposition \ref{prop:t-cris-is-sst}]
		$T_{\mathrm{cris}}(\ms M)$ is a prismatic semistable $G_R$-representation with Hodge--Tate weights in $[0,h]$.
	\end{proposition}
	Finally, we prove that $T_{\mathrm{cris}}$ and $\mathbb M_{\mathrm{Breuil}}$ are quasi-inverse up to Tate twists and Breuil--Kisin twists. Specifically, if $(\mc E_\Prism,\vi_{\mc E_\Prism})$ is the analytic prismatic $F$-crystal whose \'{e}tale realization gives $T_{\mathrm{cris}}(\ms M)$, we show that
	\[\ms M\simeq\mathbb M_{\mathrm{Breuil}}(\mc E_\Prism\{-h\})\]
	where $\{-h\}$ denotes a Breuil--Kisin twist, and
	\[T_{\mathrm{cris}}(\mathbb M_{\mathrm{Breuil}}(\mc E_\Prism\{-h\}))\simeq T_{\mathrm{et}}(\mc E_\Prism).\]
	This proves our main theorem.
	\begin{theorem}\label{thrm:main-theorem}
		Let $R$ be a semistable base ring and $h\geq 0$ an integer such that $eh<p-1$. The functor
		\[T_{\mathrm{cris}}:\Mod^{\vi,h,\nabla,\mathrm{proj}}(S)\to\Rep_{\Z_p,[0,h]}^{\mathrm{st}}(G_R)\]
		is an equivalence of categories.
	\end{theorem}

	\subsection*{Outline} Section \ref{sec:log-prismatic-crystalline-preliminaries} establishes preliminary results and notation on the log prisms and the absolute prismatic site, in particular definitions and compatibilities between the Breuil--Kisin and Breuil prisms, as well as the $\Ainf$ and $\Acris$-period prisms. Section \ref{sec:prismatic-f-crystals-realizations} recalls the theory of log prismatic $F$-crystals, prismatic semistability, and the relationships among the crystalline, isocrystalline, connection, and filtered realizations.
	
	Section \ref{sec:breuil-kisin-breuil-modules} defines our various categories of Breuil--Kisin and Breuil modules, including torsion variants. Kim's equivalence of categories \cite[Prop. 6.3]{kim2015relative} is also generalized in Section \ref{subsec:equivalence-of-categories} (Proposition \ref{prop:equivalence-of-cat-bk-and-b}). Section \ref{sec:relative-breuil-modules-galois-rep} defines our category of relative Breuil modules with log connection and the Breuil realization functor.
	
	Section \ref{sec:functors-to-gal-reps} attaches a continuous $G_{R_\infty}$-representation $T_{\mf S}(\mf M)$ to a Breuil--Kisin module and a continuous $G_{R_\infty}$-representation $T_{\mathrm{cris}}(\ms M)$ to the associated Breuil module, and proves the canonical $G_{R_\infty}$-equivariant isomorphism $T_{\mathrm{cris}}(\ms M)\simeq T_{\mf S}(\mf M)(h)$. Section \ref{subsec:comparison-galois-actions} extends the $G_{R_\infty}$-action on $T_{\mathrm{cris}}(\ms M)$ to $G_R$, and proves that this representation is prismatic semistable with Hodge--Tate weights in $[0,h]$. Finally, Section \ref{sec:proof-of-main-theorem} establishes the desired equivalence between semistable local systems with Hodge--Tate weights in $[0,h]$ and relative Breuil modules. 
	
	Appendix \ref{sec:etale-phi-modules} extends the theory of \'{e}tale $\vi$-modules in \cite{kim2015relative} to semistable base rings, and Appendix \ref{app:intrinsic-strongly-divisible} compares our Breuil modules over CDVRs with the strongly divisible lattices of \cite{moon2024strongly}.

	\subsection*{Future work}
	We briefly describe two extensions of the results of this paper, which are work in progress and will appear separately. 
	
	\subsubsection*{Torsion analytic Breuil modules} The ramification bound $eh<p-1$ appears in Proposition \ref{prop:small-ram-implies-projective}, which ensures that the analytic prismatic $F$-crystals extend to vector bundles. For $0\leq h\leq p-2$, a $\Z_p$-lattice in a semistable local system still corresponds to an analytic prismatic $F$-crystal, but the associated modules over $\mf S$ and $S$ need not be projective. In forthcoming work, we introduce \ti{analytic Breuil modules} (of both $p$-power torsion and $p$-torsion free types), and prove that they are equivalent to the corresponding categories of prismatic $F$-crystals of height at most $h$. The $p$-torsion-free theory arises from the $p$-power torsion theory by passing to the inverse limit. As a result, we obtain an analogue of Theorem \ref{thrm:main-theorem} for all $h\leq p-2$ without restriction on $e$. We also show that $T_{\mathrm{cris}}$ is exact and faithful on torsion Breuil modules with connection, and fully faithful when $eh<p-1$. These constructions (in particular the one in this paper) globalize to a theory of \ti{(torsion) analytic Breuil crystals} on an arbitrary semistable $p$-adic formal scheme over $\mc O_K$. 
	
	\subsubsection*{Cohomological comparison} 
	Let $f:(Y,M_Y)\to(X,M_X)$ be a proper log smooth morphism of semistable $p$-adic log formal schemes over $\mc O_K$, and let $\mc E_\Prism$ be an effective prismatic $F$-crystal on $(Y,M_Y)$ of height at most $h$. When  $e(h+i)<p-1$, we expect that the $i$-th relative log crystalline cohomology over $S$ of the crystalline realization of $\mc E_\Prism$, together with its Gauss--Manin connection, can naturally be given the structure of a Breuil crystal of weight $h+i$, and that there is a $\pi_1^{\et}(X_\eta,\overline{x})$-equivariant isomorphism 
	\[T_{\mathrm{cris}}(R^if_{\mathrm{cris},*}(\mc E_{\mathrm{cris}}))\simeq R^if_{\eta,*}T_{\et}(\mc E_\Prism)(h+i).\]
	When $\mc E_\Prism = \mc O_\Prism$ and $h = 0$, this gives a relative version of the comparison theorems of Caruso \cite{caruso2008conjecture} and Li and Liu \cite{li2023comparison} over $\mc O_K$. 
	\subsection*{Notation}
	For a formal scheme $X$, we use $X_\eta$ to denote its adic generic fiber. For any locally Noetherian adic space $\mc X$, we denote by $\mc X_{\mathrm{pro\acute{e}t}}$ its pro\'{e}tale site (cf. \cite[\textsection 3]{scholze2013adic}). Write $\Z_{p}$ for the sheaf $\varprojlim\Z/p^n\Z$ on $\mc X_{\mathrm{pro\acute{e}t}}$, and $\Z_p(1):=\varprojlim\mu_{p^n}$, and further set
	\[\Z_{p}(n) := \begin{cases}\Z_{p}(1)^{\otimes n}&n\geq0\\
		\Z_{p}(-n)^{\vee}&n<0.
	\end{cases}\]
	A \ti{local system} on $\mc X$ will mean a locally free sheaf $\mathbb L$ of $\Z_p$-modules on $\mc X_{\mathrm{pro\acute{e}t}}$, and for such $\mathbb L$, we write $\mathbb L(n):=\mathbb L\otimes_{\Z_p}\Z_p(n)$ for the \ti{Tate twists} of $\mathbb L$.
	
	We use the notions of semistable base ring, small affine, and semistable $p$-adic log formal scheme introduced above; Section~\ref{subsec:bk-log-prisms} recalls them together with the relevant log structures. Note that when $m=d=1$, we have $T_1 = \pi$ and $R^0=\mc O_K$, and we are in the situation of \cite{yao2023mathbb}.
	
	To study $p$-adic local systems, we use the log prismatic sites of \cite{koshikawa2022logarithmicprismaticcohomologyi, koshikawa2025logarithmic}. We write a prelog ring as $(A,M_A)$, where the structure map $\alpha_A:M_A\to A$ is suppressed from the notation, and we write $(A,M_{\Spf A})$ for its associated log ring. Accordingly, a prelog prism is denoted by $(A,I,M_A)$ and its associated log prism by
	\[
	(A,I,M_{\Spf A}):=(A,I,M_A)^a.
	\]
	Morphisms displayed between log prisms are always understood to include the corresponding morphisms of log structures.

	We frequently take $p$-adic completions. If $A$ is a ring and $M$ is an $A$-module, we write $A^\wedge$ and $M^\wedge$ to denote their $p$-adic completions, unless otherwise specified.
	If $A\to B$ is a morphism of $p$-complete rings, we write
	\[
	B\widehat\otimes_A M:=(B\otimes_A M)^\wedge_p
	\]
	for completed scalar extension. 
	
	\subsection*{Acknowledgments} I would like to thank first and foremost my Ph.D. advisor Tong Liu for suggesting this project, and for his extensive guidance and conversations involved in the production of this paper. Its mathematical foundations are built upon work of Du, Liu, Moon, and Shimizu \cite{du2024completed, du2024log}, and I extend my thanks to them for providing this fertile ground for my research. Key pillars of the proof are built on results and arguments of Yong Suk Moon \cite{moon2024strongly}, Shizhang Li and Tong Liu \cite{li2023comparison}, and Wansu Kim \cite{kim2015relative}; the main arguments of the paper would not be possible without their contributions. Much of this work was done with the support of grants provided by Daniel Le during the summers of 2024 and 2025. The author was also supported by the Ross Fellowship of Purdue University and a Summer Research Grant provided during the summer of 2026. Thank you to my parents for hosting my lengthy stays during those summers. Lastly, a special thank you to my partner An Mai, for her endless support and encouragement. 
	
	\subsubsection*{AI Disclosure}
	The paper was audited and revised by ChatGPT (OpenAI) and Claude (Anthropic), which identified several errors and gaps and proposed corrections. The main arguments are due to the author, who reviewed all changes and takes full responsibility for the contents of the paper.
	
	\section{Log prismatic and crystalline preliminaries}\label{sec:log-prismatic-crystalline-preliminaries}
	In this section, we recall some results from \cite{du2024log} that we will use throughout the paper.
	Our basic setup follows \cite{du2024log}, which in turn depends on the log prismatic theory introduced in \cite{koshikawa2022logarithmicprismaticcohomologyi, koshikawa2025logarithmic}. We refer to these papers for the basic definitions ($\delta_{\mathrm{log}}$-structures and triples, (bounded) prelog prisms, associated log prisms, etc.). Throughout this section, $(X,M_X)$ denotes a bounded $p$-adic fine and saturated log formal scheme with semistable reduction, where $M_X$ is the canonical divisorial log structure associated with the special fiber. Here bounded means that, affine-locally on $X$, the $p^\infty$-torsion in $\mc O_X$ is killed by a fixed power of $p$. In the semistable cases considered below, $\mc O_X$ is $p$-torsion-free, so boundedness is automatic.
	
	Let $(A,I,M_A)$ be a prelog prism. We write
	\[
	(A,I,M_{\Spf A}):=(A,I,M_A)^a
	\]
	for its associated log prism (cf. Remark \ref{rem:prism-notation} below). 
	\begin{definition}[{cf. \cite[Rem. 4.6]{koshikawa2022logarithmicprismaticcohomologyi}}]
		Let $(X,M_X)_\Prism$ denote the \ti{absolute prismatic site} of $(X,M_X)$: an object of this site consists of a log prism $(A,I,M_{\Spf A})=(A,I,M_A)^a$ together with a diagram of log formal schemes
		\[(\Spf A,M_{\Spf A})\hookleftarrow(\Spf A/I,M_{\Spf A/I})\to(X,M_X).\]
		Fix objects $(A,I,M_{\Spf A})$, $(A',I',M_{\Spf A'})$ with diagrams as above. Maps between such objects are specified by commutative diagrams
		\[\begin{tikzcd}
			(\Spf A',M_{\Spf A'})\ar[d,"f"]\ar[r,hookleftarrow]&(\Spf (A'/I'),M_{\Spf(A'/I')})\ar[d,"\bar{f}"]\ar[r]&(X,M_X)\ar[d,equal]\\
			(\Spf A,M_{\Spf A})\ar[r,hookleftarrow]&(\Spf (A/I),M_{\Spf(A/I)})\ar[r]&(X,M_X).
		\end{tikzcd}\]
		The site structure comes from the strict flat topology: a morphism $f:(A',I',M_{\Spf A'})\to (A,I,M_{\Spf A})$ (with diagrams suppressed) is a cover if $\Spf A'\to\Spf A$ is a $(p,I)$-completely faithfully flat map of formal schemes and the induced map $f^*M_{\Spf A}\to M_{\Spf A'}$ is an isomorphism (this is so-called \ti{strictness} of a morphism of log (formal) schemes). 
		
		The \ti{structure sheaf} $\mc O_\Prism$ is the sheaf associated to the presheaf $(A,I,M_{\Spf A})\mapsto A$. We also have the ideal sheaf $\mc I_\Prism:(A,I,M_{\Spf A})\mapsto I$.
	\end{definition}
	\begin{remark}\label{rem:prism-notation}
		We will usually work commutative-algebraically, so our maps between prisms will be in the category of prisms, rather than the opposite category underlying the absolute prismatic site. As such, we denote our prisms as $(A,I,M_{\Spf A})$ rather than $(\Spf A,I,M_{\Spf A})$ as in \cite{du2024log}. 
	\end{remark}
	\begin{remark}
		Many results in \cite[\S3]{du2024log} are first proved for the \ti{strict} absolute prismatic site $(X,M_X)_\Prism^{\mathrm{str}}$. By \cite[Rem. 3.6, 3.22]{du2024log}, the strict and non-strict sites give the same categories of (analytic) prismatic $F$-crystals and Laurent $F$-crystals, so we pass between them without further comment.
	\end{remark}

	\subsection{Breuil--Kisin log prisms}\label{subsec:bk-log-prisms}
	Fix $1\leq m\leq d$, and set \begin{equation}\label{eq:sst-base-ring}R^0 = \mc O_K\bra T_1,\dots,T_m,T_{m+1}^{\pm1},\dots,T_d^{\pm1}\ket/(T_1\cdots T_m-\pi).\end{equation}
	We equip $R^0$ with the prelog structure $\N^d\to R^0$ sending $e_i\mapsto T_i$ for $1\leq i\leq d$. We call a connected $\mc O_K$-algebra $R$ with a $p$-completely \'{e}tale map $\square:R^0\to R$
	a \ti{semistable base ring}. We further require that it induce a bijection on the irreducible components of the special fibers (which can be arranged by passing to an \'{e}tale cover and localizing $R^0$ accordingly if necessary, cf. \cite[\textsection 2.4]{du2024log}). A $p$-adic log formal scheme $(X,M_X)$ is called \ti{small affine with framing $\square$} if it is of the form $(X,M_X) = (\Spf R,\N^d\to R^0\xrightarrow{\square}R)^a$. We will often refer to the pair $(X,M_X)$ simply as a \ti{small affine}.
	
	Following \cite{du2024log}, we let $\mf S_{R^0} = W(k)\bra T_1,\dots,T_m,T_{m+1}^{\pm1},\dots,T_d^{\pm1}\ket[[u]]/(T_1\cdots T_m - u)$, a $(p,E(u))$-adically complete $W(k)$-algebra such that $\mf S_{R^0}/(E(u))\simeq R^0$. We equip $\mf S_{R^0}$ with the prelog structure $\N^d\to\mf S_{R^0}:e_i\mapsto T_i$, lifting the one on $R^0$ via $\mf S_{R^0}\to R^0$. Since $\square$ is $p$-completely \'{e}tale, it lifts uniquely to a $(p,E(u))$-completely \'{e}tale map
	\[\square_{\mf S}:\mf S_{R^0}\to\mf S_{R,\square}.\]
	When there is no risk of confusion, we write $\mf S_R$ or even $\mf S$ for $\mf S_{R,\square}$, called the \ti{Breuil--Kisin ring} associated to $R$. We further enhance the prelog ring $(\mf S_R,\N^d)$ to a log prism, first by setting $\delta_{\mathrm{log}}(e_i) = 0$ and $\delta(T_j) = 0$ on $\mf S_{R^0}$, so that $(\mf S_{R^0},\delta,(E(u)),\N^d,\delta_{\mathrm{log}})$ is a bounded prelog prism (cf. \cite[Lem. 2.13]{koshikawa2022logarithmicprismaticcohomologyi}); we abbreviate it to $(\mf S_{R^0},(E(u)),\N^d)$. We use $u$ and $T_i$ to refer to the images of the eponymous variables in $R^0$ (resp. $\mf S_{R^0}$) in $R$ (resp. $\mf S_R$).
	\begin{definition}[{\cite[Def. 2.6]{du2024log}}]\label{def:breuil-kisin-log-prism}
		The \ti{Breuil--Kisin log prism} $(\mf S,(E(u)),M_{\Spf\mf S})$ (with respect to $\pi$ and $\square$) is the log prism associated to $(\mf S,(E(u)),\N^d)$. It is an object of $((\Spf R,\N^d)^a)^{\mathrm{str},(\mathrm{op})}_\Prism$ via $R \simeq \mf S/(E(u))$.
	\end{definition}
	\begin{proposition}[{\cite[{Lem. 2.7--2.9}]{du2024log}} ]\label{prop:bk-log-prims-basic-properties}
		Let $(\mf S,(E(u)),M_{\Spf\mf S})$ denote the Breuil--Kisin log prism in the site $(X,M_X)_\Prism$. Then
		\begin{enumerate}[label=(\alph*),font=\upshape]
			\item The Frobenius $\vi_{\mf S}:\mf S\to\mf S$ is faithfully flat.
			\item The object $(\mf S,(E(u)),M_{\Spf\mf S})$ covers the final object of the topos associated to $(X,M_X)_\Prism$ (resp. $(X,M_X)^{\mathrm{str}}_\Prism$).
			\item Let $(A,I,M_{\Spf A})$ be a log prism in the opposite category $(X,M_X)^{\mathrm{str},\mathrm{op}}_\Prism$. Then the coproduct
			\[(A,I,M_{\Spf A})\coprod(\mf S,(E(u)),M_{\Spf\mf S})\]
			of $(A,I,M_{\Spf A})$ and $(\mf S,(E(u)),M_{\Spf\mf S})$ exists in $(X,M_X)^{\mathrm{str},\mathrm{op}}_\Prism$, and the structure map
			\[(A,I,M_{\Spf A})\to(A,I,M_{\Spf A})\coprod(\mf S,(E(u)),M_{\Spf\mf S})\]
			is a cover.
		\end{enumerate}
	\end{proposition}
	Let $\mc O_{L_0}$ be a Cohen ring---a mixed characteristic complete discrete valuation ring (CDVR) with maximal ideal $(p)$---whose residue field has a finite $p$-basis given by the mod $p$ reduction of $\{X_1,\dots,X_b\}\subseteq\mc O_{L_0}$. Write $L_0 = \mc O_{L_0}[p^{-1}]$, and equip $\mc O_{L_0}$ with the Frobenius $\vi:\mc O_{L_0}\to\mc O_{L_0}$ given by $\vi(X_i) = X_i^p$ (see \cite[Cor. 1.2.7(ii)]{berthelot1990theorie}). Let $L/L_0$ be a finite totally ramified extension, $\mc O_L$ the ring of integers of $L$, $\pi_L\in\mc O_L$ a uniformizer, and $E_L(u)\in\mc O_{L_0}[u]$ be the minimal polynomial of $\pi_L$ over $L_0$. We equip $\mc O_L$ with the prelog structure $\N\to\mc O_L:n\mapsto\pi_L^n$. Setting $Y = \Spf\mc O_L$, we let $(Y,M_Y)_\Prism$ denote the absolute prismatic site of the log formal scheme $(Y,M_Y)$ associated to $(\mc O_L,\N\to\mc O_L)$. For the examples relevant to this paper, $L_0$ will contain $K_0$, and $L = L_0\otimes_{K_0}K$, and $E_L(u)$ will be simply $E(u)$. This will be necessary for results dependent on \cite{moon2024strongly}. 
	
	Set $\mf S_L = \mc O_{L_0}[[u]]$ (the \ti{Breuil--Kisin ring of $L$}) with Frobenius lift $\vi(u) = u^p$ compatibly with the $\vi$-structure on $\mc O_{L_0}$, and prelog structure $\N\to\mf S_L:n\mapsto u^n$. We may thus form the tuple $(\mf S_L,(E_L(u)),M_{\Spf\mf S_L})$ where $M_{\Spf\mf S_L}$ denotes the associated log structure on $\Spf\mf S_L$. This is the \ti{Breuil--Kisin log prism of $L$}.
	\begin{remark}[{\cite[Rem. 2.16]{du2024log}}]
		The analogue of Proposition \ref{prop:bk-log-prims-basic-properties} also holds for the Breuil--Kisin log prism of a CDVR.
	\end{remark}
	Let $R^0$ be the ring from \eqref{eq:sst-base-ring}, with the log structure on $\Spf R^0$ described above, and let $X = \Spf R$ be a small semistable formal scheme with framing $\square:R^0\to R$. Recall that $\square$ induces a bijection on the sets of irreducible components of $\Spf R^0$ and $\Spf R$.
	\begin{definition}\label{def:shilov-point-scheme}
		Let $\xi_j\in\Spec(R/\pi)$ be the generic point corresponding under this bijection to $(T_j)$, for $1\leq j\leq m$. Put $\mc O_{L_j}:=R_{\xi_j}^\wedge$, and set $\Delta_j:=\Spf\mc O_{L_j}$. Equip $\Delta_j$ with the pullback log structure $M_{\Delta_j}$, and write
		\[
		\iota_j:(\Delta_j,M_{\Delta_j})\longrightarrow(X,M_X)
		\]
		for the natural map. The triple $(\xi_j,\Delta_j,\iota_j)$ is the \ti{Shilov point data} associated to the $j$th component. We informally refer to $\xi_j$, $\Delta_j$, or $\iota_j$ as a \ti{Shilov point}. This definition extends naturally to any semistable $p$-adic log formal scheme $(X,M_X)$ over $\mc O_K$, by taking $\xi_1,\dots,\xi_m$ to be the generic points of the irreducible components of its special fiber and $\mc O_{L_j}:=\mc O_{X,\xi_j}^\wedge$.
	\end{definition}
	The ring $\mc O_{L_j}$ is a CDVR with uniformizer $\pi$, and $M_{\Delta_j}$ is associated to the prelog structure $\N\to\mc O_{L_j}$ sending $1$ to $\pi$. Choose a subring $\mc O_{L_0,j}\subseteq\mc O_{L_j}$ and a ring endomorphism $\vi$ of $\mc O_{L_0,j}$ so that $\mc O_{L_0,j}$ is a Cohen ring of $\mc O_{L_j}/(\pi) = \operatorname{Frac}(R/(\pi,T_j))$ with $T_i\in\mc O_{L_0,j}$ (for $1\leq i\leq d$, $i\neq j$), and such that $\vi$ is a lift of Frobenius on $\mc O_{L_0,j}/(p)$ with $\vi(T_i) = T_i^p$. We choose $\mc O_{L_0,j}$ compatibly with the induced inclusion $k\to\mc O_{L_j}/(\pi)$, so it carries the unique Frobenius-compatible $W(k)$-algebra structure lifting this inclusion. Since $\pi$ is a uniformizer of $\mc O_{L_j}$ and $E(u)$ remains its minimal polynomial over $\mc O_{L_0,j}$, the natural map
	\[
	\mc O_{L_0,j}\otimes_{W(k)}\mc O_K
	\xrightarrow{\ \sim\ }
	\mc O_{L_j}
	\]
	is an isomorphism. Write $\mc O_{\mc E_R} = \mf S_R[E(u)^{-1}]^\wedge_p$, and for each $j = 1,\dots,m$, set $\mf S_{L_j} :=\mc O_{L_0,j}[[u]]$ and $\mc O_{\mc E_{L_j}}:=\mf S_{L_j}[E(u)^{-1}]^\wedge_p$. There is a map
	\[
	\mf S_{R^0}\to\mf S_{L_j}:\begin{cases*}T_j\mapsto u(T_1\cdots T_{j-1}T_{j+1}\cdots T_m)^{-1},\\
		u\mapsto u,\\
		T_i\mapsto T_i,&$i\neq j$\end{cases*}
	\]
	which lifts uniquely to $\mf S_R\to\mf S_{L_j}$, which is injective, flat, and compatible with $\vi$. The log structure on $\mf S$ induces one on each $\mf S_{L_j}$, and as in \cite[\textsection 2.3, 2.4]{du2024log}, we obtain a log prism $(\mf S_{L_j},(E(u)),M_{\Spf\mf S_{L_j}})$.
	\begin{definition}\label{def:bk-log-prism-shilov}
		The log prism $(\mf S_{L_j},(E(u)),M_{\Spf\mf S_{L_j}})$ is the \ti{Breuil--Kisin log prism associated to the Shilov point $(T_j)$}.
	\end{definition}
	Given a Breuil--Kisin log prism $(\mf S,(E(u)),M_{\Spf\mf S})$ (for a small affine or CDVR), write
	\[
	(\mf S^{(i)},(E(u)),M_{\Spf\mf S^{(i)}})
	\]
	for its $(i+1)$-st self-product in the absolute strict log prismatic site $(X,M_X)^{\mathrm{str}}_\Prism$ (where $X$ is a small affine or $\Spf\mc O_L$ with the appropriate log structure as defined above). Thus $\mf S^{(i)}$ denotes the underlying ring of this log prism.
	From now until the discussion of the period prisms, we suppress the argument of $E(u)$ (and of $E_L(u)$) when it is clear from context, writing simply $E$ (and $E_L$).
	
	Finally, we record a minor variant of the \ti{ring-theoretic purity} results from \cite[\textsection 2.4]{du2024log}. The embeddings $\mf S_R\to\mf S_{L_j}$ extend to $\mc O_{\mc E_R}\to\mc O_{\mc E_{L_j}}$ for each $1\leq j\leq m$. Putting these together, we obtain ``diagonal'' embeddings
	\[\mf S_R\to\prod_{j=1}^m\mf S_{L_j},\quad\text{and}\quad\mc O_{\mc E_R}\to\prod_{j=1}^m\mc O_{\mc E_{L_j}}.\]
	\begin{lemma}\label{lem:kisin-module-purity}
		We have that
		\begin{equation}\label{eq:kisin-ring-purity}\mf S_R = \mc O_{\mc E_R}\cap\prod_{j=1}^m\mf S_{L_j}\end{equation}
		viewed as subrings of $\prod_{j=1}^m\mc O_{\mc E_{L_j}}$. In particular, if $P$ is a finite projective $\mf S_R$-module, then
		there is an equality
		\[
		P
		=
		\left(\mc O_{\mc E_R}\otimes_{\mf S_R}P\right)
		\cap
		\prod_{j=1}^m
		\left(\mf S_{L_j}\otimes_{\mf S_R}P\right)
		\]
		inside $\prod_{j=1}^m
		\mc O_{\mc E_{L_j}}\otimes_{\mf S_R}P$.
	\end{lemma}
	\begin{proof}
		The first assertion follows from \cite[Lem. 2.24]{du2024log}. The second assertion follows at once by \cite[Lem. 3.1]{du2024completed}.
	\end{proof}

	Let $\overline{R}$ denote the union of finite $R$-subalgebras $R'$ inside a fixed algebraic closure of $\operatorname{Frac}(R)$ such that $R'[p^{-1}]$ is \'{e}tale over $R[p^{-1}]$. Let $\mc P$ denote the set of minimal prime ideals of $\overline{R}$ containing $p$. For each $\mf P\in\mc P$, write $\mf p:= R\cap\mf P$. Then $\mc O_L(\mf p):=(R_\mf p)^\wedge$ is a CDVR whose residue field has a $p$-basis given by $\{T_1,\dots,T_{j-1},T_{j+1},\dots,T_d\}$, where the omitted $T_j$ corresponds to $\mf p$. Note that $\pi$ is a uniformizer of $\mc O_L(\mf p)$. Write $L(\mf p):=\mc O_L(\mf p)[p^{-1}]$.
	
	For each $\mf P\in\mc P$, fix a continuous ring map $\overline{R}_{\mf P}^\wedge\to\mc O_{\overline{L(\mf p)}}^\wedge$ which extends the map $R_{\mf p}\to\mc O_{\overline{L(\mf p)}}$. Taking the product over $\mf P$'s induces injective maps
	\[\overline{R}^\wedge\to\prod_{\mf P\in\mc P}\overline{R}_{\mf P}^\wedge\to\prod_{\mf P\in\mc P}\mc O_{\overline{L(\mf p)}}^\wedge,\quad\text{and}\quad\overline{R}^\flat\to\prod_{\mf P\in\mc P}\mc O_{\overline{L(\mf p)}}^\flat,\]
	where $A^\flat$ denotes the tilt $\varprojlim_{x\mapsto x^p}A/p$.
	\begin{lemma}[{\cite[Lem. 2.29]{du2024log}}]\label{lem:purity}
		As subrings of $\prod_{\mf P\in\mc P}W(\overline{L(\mf p)}^\flat)$,
		\[W(\overline{R}^\flat[(\pi^\flat)^{-1}])\cap \prod_{\mf P\in\mc P}W(\mc O_{\overline{L(\mf p)}}^\flat) = W(\overline{R}^\flat).\]
	\end{lemma}
	We will use the following notation below:
	\[
	A:=W(\overline{R}^\flat),\quad
	B:=W\bigl(\overline{R}^\flat[(\pi^\flat)^{-1}]\bigr),\quad
	C:=\prod_{\mf P\in\mc P}W(\mc O_{\overline{L(\mf p)}}^\flat),\quad\text{and}\quad
	D:=\prod_{\mf P\in\mc P}W(\overline{L(\mf p)}^\flat).
	\]
	Thus Lemma \ref{lem:purity} states that $A=B\cap C$ inside $D$.
	\begin{lemma}\label{lem:period-module-intersection}
		Let $P$ be a finite $\mf S_R$-module satisfying one of the following conditions:
		\begin{enumerate}[label=(\alph*),font=\upshape]
			\item $P$ is finite projective over $\mf S_R$;
			\item $P$ admits a finite filtration whose successive quotients are killed by $p$ and finite projective over $\mf S_R/(p)$.
		\end{enumerate}
		Then, inside $D\otimes_{\mf S_R}P$, there is an equality
		\begin{equation}\label{eq:period-module-intersection}
			A\otimes_{\mf S_R}P
			=
			\left(B\otimes_{\mf S_R}P\right)
			\cap
			\left(C\otimes_{\mf S_R}P\right).
		\end{equation}
	\end{lemma}
	\begin{proof}
		In case (a), this follows from Lemma \ref{lem:purity} and the module-intersection formula for finite projective modules \cite[Lem. 3.1]{du2024completed}. We prove case (b) by \ti{d\'{e}vissage}. First suppose that $pP=0$ and that $P$ is finite projective over $\mf S_R/(p)$. The characteristic-$p$ equality underlying Lemma \ref{lem:purity} is $A/(p)=B/(p)\cap C/(p)$ inside $D/(p)$. Applying the finite projective module-intersection formula over $\mf S_R/(p)$ gives \eqref{eq:period-module-intersection} for $P$. In both the projective case and this characteristic-$p$ case, the maps from the three modules on the left of \eqref{eq:period-module-intersection} to $D\otimes_{\mf S_R}P$ are injective. The same remains true under extensions, by the exact base-change sequences used below, so the indicated intersection is well-defined throughout the \ti{d\'{e}vissage}.
		
		Suppose that
		\[0\longrightarrow P'\longrightarrow P\longrightarrow P''\longrightarrow0\]
		is exact and that the formula holds for $P'$ and $P''$. Since these modules have finite filtrations with $\mf S_R/(p)$-projective successive quotients, tensoring this sequence with any of the $p$-torsion-free $A,B,C,D$ preserves exactness. Let $x_B\in B\otimes_{\mf S_R}P$ and $x_C\in C\otimes_{\mf S_R}P$ have the same image in $D\otimes_{\mf S_R}P$. Then their images in $B\otimes_{\mf S_R}P''$ and $C\otimes_{\mf S_R}P''$ come from an element $x_A''\in A\otimes_{\mf S_R}P''$. Choose a lift $x_A\in A\otimes_{\mf S_R}P$, and let $\widetilde{x_B}$ (resp. $\widetilde{x_C}$) denote its images in $B\otimes_{\mf S_R}P$ (resp. $C\otimes_{\mf S_R}P$). Then $x_B-\widetilde{x_B}$ and $x_C-\widetilde{x_C}$ vanish in $B\otimes_{\mf S_R}P''$ (resp. $C\otimes_{\mf S_R}P''$), and in particular have the same image in $D\otimes_{\mf S_R}P'$. Since the result is known for $P'$, these differences come from some $x_A'\in A\otimes_{\mf S_R}P'$. Therefore $x_A' + x_A\in A\otimes_{\mf S_R}P$ maps to both $x_B$ and $x_C$. This proves the reverse inclusion in \eqref{eq:period-module-intersection}. The forward inclusion is tautological. Induction on the length of the filtration proves case (b).
	\end{proof}
	\begin{remark}
		Under the hypothesis of part (b) above, we also have
		\[P = (\mc O_{\mc E}\otimes_{\mf S_R}P)\cap \left(\prod_{j=1}^m\mf S_{L_j}\otimes_{\mf S_R}P\right)\]
		by essentially the same proof.
	\end{remark}
	\subsection{Breuil prisms and the log crystalline site}\label{subsec:breuil-prisms-and-log-crys-site}
	Let $(X,M_X)$ be a semistable log formal scheme, or the log formal spectrum of a CDVR. Set $(X_1,M_{X_1}) = (X,M_X)\otimes_{\Z_p}\Z/p$, and let $(X_1,M_{X_1})_{\mathrm{CRIS}}$ denote the absolute log crystalline site of $(X_1,M_{X_1})$ \cite[Def. B.5]{du2024log}. Suppose $(X,M_X) = (\Spf R,\N^d)^a$ is small affine with framing $\square:R^0\to R$, and let $(\mf S,(E),M_{\Spf\mf S})\in (X,M_X)_\Prism$ be the associated Breuil--Kisin log prism.
	
	Define $S_{R,\square}$ to be the $p$-adic completion of the log PD-envelope of $\mf S_{R,\square}$ with respect to the kernel of the exact surjection $\mf S_{R,\square}\to R/p$. By \cite[Cor. 2.39]{bhatt2022prisms}, $S_{R,\square} \simeq\mf S_{R,\square}\{\vi(E)/p\}^\wedge_{\delta}$ where $\{-\}_{\delta}$ denotes adjoining elements as a $\delta$-ring. As before, we will abbreviate $S_{R,\square}$ to $S_R$ or simply $S$ when there is no risk of confusion. We let
	\[\Fil^iS = \bra \gamma_j(E)\st j\geq i\ket^\wedge\]
	denote the $p$-completed divided power filtration on $S$, and for $i<p$, we let
	\[\vi_{i} = \vi/p^i:\Fil^iS\to S\]
	denote the divided Frobenius. By \cite[Rem. 3.2.2]{kim2015relative}, we have that $\Fil^1S_R + pS_R$ is contained in the Jacobson radical of $S_R$.
	
	We write $\vi:\mf S\to S$ for $\vi:\mf S\xrightarrow{\vi}\mf S$ followed by the inclusion $\mf S\subseteq S$. Since $c_1:=\vi(E)/p\in S$ is a unit, we obtain a well-defined morphism of prisms $(\mf S,(E))\to(S,(p))$. We denote the prelog structure on $S$ induced via the map $\vi:\mf S\to S$ by $\vi^*\N^d$, and set $(S,(p),M_{\Spf S}):=(S,(p),\vi^*\N^d)^a$. This is the \ti{Breuil log prism}. The map $\vi:\mf S\to S$ induces a morphism of log prisms
	\begin{equation}\label{eq:breuil-kisin-log-prism-to-breuil-log-prism}
		\vi:(\mf S,(E),M_{\Spf\mf S})\to (S,(p),M_{\Spf S}).
	\end{equation}
	Set $D_X = \Spf S$, and write $M_{D_X}$ for the log structure on $D_X$ induced from the prelog structure $\N^d$ with $e_i\mapsto T_i$. Then the exact closed immersion $X_1\hookrightarrow D_X$ is a log PD-thickening, and $(X_1,D_{X},M_{D_X})$ defines an ind-object $\varinjlim_n(X_1,\Spec (S_{R,\square}/p^n))$ of $(X_1,M_{X_1})^{\mathrm{aff}}_{\mathrm{CRIS}}$.
	\begin{lemma}[{\cite[Lem. 3.28]{du2024log}}]\label{lem:breuil-thickening-is-weakly-final}
		$(X_1,D_X,M_{D_X})$ is a weakly final object.
	\end{lemma}
	For each $i\geq 0$, let $(X_1,\Spf S^{(i)},M_{\Spf S^{(i)}})$ be the $(i+1)$-st self-product of the object $(X_1,D_{X},M_{D_X})$ in $(X_1,M_{X_1})_{\mathrm{CRIS}}$. By taking coproducts of the map \eqref{eq:breuil-kisin-log-prism-to-breuil-log-prism}, we obtain morphisms
	\[\vi:(\mf S^{(i)},(E),M_{\Spf\mf S^{(i)}})\to(S^{(i)},(p),M_{\Spf S^{(i)}})\]
	for any $i\geq 0$.
	\begin{lemma}[{\cite[Lem. 3.32]{du2024log}}]\label{lem:crystalline-and-prismatic-products-agree}
		The underlying rings of the self-products of Breuil log prisms in the prismatic and strict prismatic sites agree. Moreover, they agree with the underlying rings of the self-products of the log PD-thickening $(X_1\to D_X,M_{D_X})$ in the log crystalline site.
	\end{lemma}
	Just as for Breuil--Kisin log rings and prisms, we may also define Breuil log rings and prisms in the CDVR case. Let $\mc O_L$ be a CDVR, so that we have rings $\mc O_{L_0}$, $L_0$, $L$, and $\mf S_L$, and set $(Y,M_Y) = (\Spf\mc O_L,M_{\Spf\mc O_L})$ (with notation as in Section~\ref{subsec:bk-log-prisms}). As in the small affine situation, we define $S_L$ to be the $p$-adic completion of the log PD-envelope of $\mf S_L$ with respect to the kernel of the exact surjection $\mf S_L\to \mc O_L/(p)$. For the same reason, we have an isomorphism $S_L\simeq\mf S_L\{\vi(E_L)/p\}^\wedge_\delta$, and we give $S_L$ the log structure induced from the one on $\mf S_L$ via the map $\vi:\mf S_L\to S_L$. Thus $(S_L,(p),M_{\Spf S_L})$ is the Breuil log prism of $L$. The analogues of Lemmas \ref{lem:breuil-thickening-is-weakly-final} and \ref{lem:crystalline-and-prismatic-products-agree} hold for Breuil log prisms over a CDVR by the same argument.
	\begin{lemma}\label{lem:breuil-shilov-base-change}
		For each Shilov point $1\leq j\leq m$, the natural map
		\[
		\left(
		\mf S_{L_j}\otimes_{\mf S_R}S_R
		\right)^\wedge_p
		\xrightarrow{\ \sim\ }
		S_{L_j}
		\]
		is an isomorphism,
		\(S_R\to S_{L_j}\) is $p$-completely flat, and for each $i\geq 0$,
		\[
		S_{L_j}\widehat\otimes_{S_R}\Fil^iS_R
		\xrightarrow{\ \sim\ }
		\Fil^iS_{L_j}.
		\]
	\end{lemma}
	\begin{proof}
		The first two claims follow by applying the base change compatibility statement in \cite[Lem. 2.38]{bhatt2022prisms} and taking $p$-completions. For the filtration assertion, let $S_R^{\mathrm{nc}}$ and $S_{L_j}^{\mathrm{nc}}$ denote the uncompleted PD-envelopes, and let $\Fil^i$ denote the ideals generated by $\gamma_n(E)$ for $n\geq i$. By the same base change statement, $\mf S_{L_j}\otimes_{\mf S_R}S_R^{\mathrm{nc}}\simeq S_{L_j}^{\mathrm{nc}}$, and since $\mf S_R\to\mf S_{L_j}$ is flat, this restricts to an isomorphism $\mf S_{L_j}\otimes_{\mf S_R}\Fil^iS_R^{\mathrm{nc}}\simeq\Fil^iS_{L_j}^{\mathrm{nc}}$. The quotients $S_R^{\mathrm{nc}}/\Fil^i$ and $S_{L_j}^{\mathrm{nc}}/\Fil^i$ are $p$-torsion-free, being successive extensions of the free modules $R\cdot\gamma_n(E)$ and $\mc O_{L_j}\cdot\gamma_n(E)$. Hence reducing modulo powers of $p$ and taking inverse limits gives the asserted isomorphism.
	\end{proof}
	\begin{lemma}\label{lem:breuil-ring-shilov-injective}
		The Shilov-localization maps induce an injective ring homomorphism
		\[
		S_R\longrightarrow\prod_{j=1}^m S_{L_j}.
		\]
	\end{lemma}
	\begin{proof}
		We first show that, for every $a\geq 1$, the natural map
		\[
		R/p^a\longrightarrow
		\prod_{j=1}^m\mc O_{L_j}/p^a
		\]
		is injective.\footnote{The case $a=1$ is also used in the proof of \cite[Lem. 2.24]{du2024log}, where it is deduced from the injectivity of $R/\pi\to\prod_j\mc O_{L_j}/\pi$.} When $a=1$, $R/p$ is Cohen--Macaulay, thus its associated primes are precisely its generic points $(T_1),\dots,(T_m)$ \cite[Tags 031Q and 02CE]{stacks-project}. The claim now follows from \cite[Tag 0311]{stacks-project}, as $R_{(T_j)}/p\simeq\mc O_{L_j}/p$. The assertion for general $a$ follows by induction, using the $p$-torsion-freeness of $R$ and of the $\mc O_{L_j}$. Taking inverse limits, we find that
		\[
		R\longrightarrow\prod_{j=1}^m\mc O_{L_j}
		\]
		is injective. Now equip $S_R$ and each $S_{L_j}$ with their PD-filtrations. Then $\operatorname{gr}^n S_R\simeq R\cdot\gamma_n(E)$ and $\operatorname{gr}^n S_{L_j}\simeq\mc O_{L_j}\cdot\gamma_n(E)$ for every $n\geq 0$, and these identifications are compatible with the Shilov-localization maps. Thus, the map on associated graded pieces is identified with
		\[
		R\cdot\gamma_n(E)
		\longrightarrow
		\prod_{j=1}^m
		\mc O_{L_j}\cdot\gamma_n(E),
		\]
		and is therefore injective. Finally, the PD-filtration on $S_R$ is separated, so if a nonzero element $x\in S_R$ mapped to zero in every $S_{L_j}$, there would be an $n\geq 0$ such that $x\in\Fil^nS_R$ but $x\notin\Fil^{n+1}S_R$. Its nonzero initial term in $\operatorname{gr}^nS_R$ would map to zero in every $\operatorname{gr}^nS_{L_j}$, contradicting the injectivity shown above.
	\end{proof}
	\begin{lemma}\label{lem:breuil-ring-intersect-shilov-bk}
		For each $j$, regard $S_R\cap\mf S_{L_j}$ as a subring of $S_R$, where
		the intersection is taken inside $S_{L_j}$. Then
		\[\mf S_R=\bigcap_{j=1}^m(S_R\cap\mf S_{L_j}).\]
	\end{lemma}
	\begin{proof}
		The inclusion from left to right is clear. For the reverse direction, fix
		$f\in S_R$ whose image in $S_{L_j}$ belongs to $\mf S_{L_j}$ for every
		$j$. We show that the class of $f$ in $S_R/\mf S_R$ vanishes. As shown in the proof of Lemma \ref{lem:breuil-ring-shilov-injective}, the map $R/p^a\to\prod_{j=1}^m\mc O_{L_j}/p^a$ is injective for every $a\geq1$.
		
		Filter $\mf S_R$ by $E^\bullet\mf S_R$ and $S_R$ by $\Fil^\bullet S_R$. The
		inclusion $\mf S_R\subseteq S_R$ is strict for these filtrations, and the
		induced filtration on the quotient $S_R/\mf S_R$ is given by
		\[
		\Fil^i(S_R/\mf S_R)
		:=
		(\Fil^iS_R+\mf S_R)/\mf S_R
		\simeq
		\Fil^iS_R/E^i\mf S_R.
		\]
		We claim that this filtration is separated. Let the class of
		$f\in S_R$ belong to $\Fil^i(S_R/\mf S_R)$ for every $i\geq1$.
		For each $i$, choose $a_i\in\mf S_R$ such that
		$f-a_i\in\Fil^iS_R$. Then
		\[
		a_{i+1}-a_i\in\mf S_R\cap\Fil^iS_R=E^i\mf S_R,
		\]
		where the equality is the strictness of
		$\mf S_R\hookrightarrow S_R$. Since $E$ is topologically
		nilpotent and $\mf S_R$ is complete, the sequence $(a_i)$
		converges to some $a\in\mf S_R$. The ideals $E^i\mf S_R$ are
		closed, so $a-a_i\in E^i\mf S_R\subseteq\Fil^iS_R$. Hence
		$f-a\in\Fil^iS_R$ for every $i$. The divided-power filtration
		on $S_R$ is separated, and therefore $f=a\in\mf S_R$. Thus the
		class of $f$ in $S_R/\mf S_R$ is zero.
		
		For any $n\geq 1$, the associated graded is
		\begin{align}
			\operatorname{gr}^n(S_R/\mf S_R)&\simeq (\Fil^nS_R/E^n\mf S_R)/(\Fil^{n+1}S_R/E^{n+1}\mf S_R)\notag\\
			&\simeq(\Fil^nS_R/\Fil^{n+1}S_R)/(E^n\mf S_R/E^{n+1}\mf S_R)\notag\\
			&\simeq (\gamma_n(E)R)/(E^nR)\notag\\
			&\simeq R/n!R.\label{eq:graded-breuil-over-bk}
		\end{align}
		The same computation holds in the CDVR case, i.e. $\operatorname{gr}^n(S_{L_j}/\mf S_{L_j})\simeq\mc O_{L_j}/n!\mc O_{L_j}$ for any $n\geq 1$.
		
		Suppose that the class of $f$ in $S_R/\mf S_R$ were nonzero. By separatedness, there is a smallest $n_0\geq 0$ where $f$ has nonzero image $f_{n_0}\in\operatorname{gr}^{n_0}(S_R/\mf S_R)$, which by \eqref{eq:graded-breuil-over-bk} is represented by a nonzero element of $R/n_0!R$. Since the image of $f$ belongs to $\mf S_{L_j}$ for every $j$, the image of $f_{n_0}$ in $\mc O_{L_j}/{n_0}!\mc O_{L_j}$ vanishes for each $j$. As $n_0!$ is a unit times a
		power of $p$, the injectivity above implies that $f_{n_0}=0$, a contradiction, and thus $f\in\mf S_R$ as desired.
	\end{proof}

	\subsection{The period prisms \texorpdfstring{$\Ainf$}{Ainf} and \texorpdfstring{$\Acris$}{Acris}}\label{subsec:ainf-and-acris-prisms}
	We use the notation of Section~\ref{subsec:bk-log-prisms}. Let $R$ (resp. $\mc O_L$) be a semistable base ring (resp. CDVR). Define $\Ainf(\overline{R}):=W(\overline{R}^\flat)$ and $\Ainf(\mc O_{\overline{L}}):=W(\mc O_{\overline{L}}^\flat)$. Fix compatible systems of $p$-power roots $\pi^\flat:=(\pi^{1/p^n})_{n\geq 0}$ and $T_i^\flat:=(T_{i}^{1/p^n})_{n\geq 0}$ for $i=1,\dots,d$ in $\overline{R}$, chosen so that $\prod_{i=1}^mT_i^\flat=\pi^\flat$ in $\overline R^\flat$. In the CDVR case, fix compatible systems $\pi_L^\flat:=(\pi_L^{1/p^n})_{n\geq 0}$ and $X_i^\flat:=(X_{i}^{1/p^n})_{n\geq 0}$ for $i=1,\dots,b$ in $\mc O_{\overline{L}}$. Together with the chosen Frobenius lifts on the coefficient rings, these choices define Frobenius-compatible maps
	\begin{align*}
		&\mf S_R\to\Ainf(\overline{R}):u\mapsto[\pi^\flat],\;T_i\mapsto[T_i^\flat],\\
		&\mf S_L\to\Ainf(\mc O_{\overline{L}}):u\mapsto[\pi_L^\flat],\;X_i\mapsto[X_i^\flat].
	\end{align*}
	The prelog structures on $\mf S_R$ and $\mf S_L$ induce prelog (and $\delta_{\log}$) structures on $\Ainf(\overline{R})$ and $\Ainf(\mc O_{\overline{L}})$ respectively, and we may thus form the associated log prisms \[(\Ainf(\overline{R}),(E([\pi^\flat])),\N^d)^a\quad\text{and}\quad(\Ainf(\mc O_{\overline{L}}),(E_L([\pi_L^\flat])),\N)^a.\] We write their associated log structures as $M_{\Spf\Ainf(\overline{R})}$ and $M_{\Spf\Ainf(\mc O_{\overline{L}})}$, respectively. By \cite[Rem. 2.5]{du2024log}, these induced log structures are independent of the choices of $p$-power roots, and thus $G_R$ (resp. $G_L$) acts on $(\Ainf(\overline{R}),(E([\pi^\flat])),\N^d)^a$ (resp. $(\Ainf(\mc O_{\overline{L}}),(E_L([\pi_L^\flat])),\N)^a$). The rings $\widehat{\overline{R}}$ and $(\mc O_{\overline{L}})^\wedge_p$ are integral perfectoid (\cite[Def. 3.5, Lem. 3.10]{bhatt2018integral}), so Fontaine's $\theta$ maps are surjective. Their kernels are generated by $E([\pi^\flat])$ and $E_L([\pi_L^\flat])$, respectively.
	
	Let $\Acris(\overline{R})$ denote the $p$-complete log PD-envelope of $\Ainf(\overline{R})$ with respect to $\ker\theta$; we use $\Fil^\bullet\Acris$ to denote the PD filtration (see Section~\ref{subsec:breuil-prisms-and-log-crys-site}). Thus the map $\mf S_R\to\Ainf(\overline{R})$ uniquely extends to $
	S_R\to\Acris(\overline{R})$, inducing a log structure $M_{\Spf\Acris(\overline{R})}$ on $\Acris(\overline{R})$ (independent of the choices of $p$-power roots above). In particular, $(\Acris(\overline{R}),(p),M_{\Spf\Acris(\overline{R})})$ is the associated $\Acris$ log prism. We can place these maps into a commutative diagram
	\[\begin{tikzcd}
		(\mf S_R,(E(u)),\N^d)^a\ar[r]\ar[d,"\vi"]&(\Ainf(\overline{R}),(E([\pi^\flat])),\N^d)^a\ar[d,"\vi"]\\
		(S_R,(p),\vi^*\N^d)^a\ar[r]&(\Acris(\overline{R}),(p),\vi^*\N^d)^a.
	\end{tikzcd}\]
	\begin{lemma}\label{lem:period-completed-base-change}
		The diagram above is commutative, and the untwisted structural maps on the underlying rings induce isomorphisms
		\[
		\Acris(\overline R)
		\simeq
		\Ainf(\overline R)\widehat\otimes_{\mf S_R}S_R
		\]
		and $\Acris(\overline R)\widehat\otimes_{S_R}\Fil^iS_R\simeq\Fil^i\Acris(\overline R)$ for every $i\geq0$. In particular, there is a natural isomorphism
		\[
		\Acris(\overline R)\widehat\otimes_{S_R}N
		\simeq
		\Ainf(\overline R)\widehat\otimes_{\mf S_R}N
		\]
		for any $p$-complete $S_R$-module $N$.
	\end{lemma}
	\begin{proof}
		Commutativity is clear. Since $E$ is a non-zero-divisor in both $\mf S_R/p$ and $\Ainf(\overline R)/p$, \cite[Lem. 2.38]{bhatt2022prisms} identifies the uncompleted PD-envelope of $E$ in $\Ainf(\overline R)$ with $\Ainf(\overline R)\otimes_{\mf S_R}S_R^{\mathrm{nc}}$, in the notation of the proof of Lemma \ref{lem:breuil-shilov-base-change}. The quotient $S_R^{\mathrm{nc}}/\Fil^i$ is a successive extension of copies of $\mf S_R/E$, and $\operatorname{Tor}_1^{\mf S_R}(\Ainf(\overline R),\mf S_R/E)=0$, so this identification is compatible with the PD-filtrations. We conclude by $p$-completing as in Lemma \ref{lem:breuil-shilov-base-change}.
	\end{proof}
	The same discussion applies to the CDVR case. Henceforth, we suppress the arguments of $E(u)$, $E([\pi^\flat])$, $E_L(u)$, and $E_L([\pi_L^\flat])$ whenever they are clear from context, writing simply $E$ or $E_L$ accordingly.
	\subsection{Log crystals and connections} \label{subsec:log-crys-and-connection}
	We recall the setup from \cite[\textsection B.2]{du2024log}. Let $(X,M_X)$ be either (1) a small affine or (2) the log formal spectrum of a CDVR (with notation as in Section~\ref{subsec:bk-log-prisms}). Let $(X_1,M_{X_1}):=(X,M_X)\otimes_{\Z_p}\Z/p$, and let $(X_1,M_{X_1})_{\mathrm{CRIS}}$ denote the big log crystalline site, as in \cite[Def. B.5]{du2024log}.
	We generally drop subscripts from Breuil--Kisin and Breuil rings and prisms to treat the small affine and CDVR cases simultaneously. As in \cite[Ex. B.22]{du2024log}, set $D = \Spf S$ with log structure $M_D$. The pair $(X_1,D)$ is weakly final in $(X_1,M_{X_1})^{\mathrm{aff}}_{\mathrm{CRIS}}$ by \cite[Lem. 3.28]{du2024log}. Let $(D^{(i)},M_{D^{(i)}}) = (\Spf S^{(i)},M_{\Spf S^{(i)}})$ denote its $(i+1)$-st self-product in the log crystalline site. We have the module of \ti{logarithmic differentials} $\w^1_{(\mf S,M_{\mf S})/\Z_p}$ (\cite[Def. 1.7]{katolog}). Since we always endow $\mf S$ with the log structures of Section~\ref{subsec:bk-log-prisms}, we write $\w^1_{\mf S/\Z_p}$ instead of $\w^1_{(\mf S,M_{\mf S})/\Z_p}$ for simplicity. We have
	\[\w^1_{\mf S_R/\Z_p} = \bigoplus_{i=1}^d \mf S_R\,d\log T_i\quad\text{with } d\log u=\sum_{i=1}^m d\log T_i\]
	in the small affine case, and
	\[\w^1_{\mf S_L/\Z_p} = \mf S_L\,d\log u\oplus \bigoplus_{i=1}^b\mf S_L\,d\log(X_i)\]
	where $\{X_i\}_{i=1}^b\subseteq\mc O_{L_0}$ is a lift of a $p$-basis of the residue field of $\mc O_L$ in the CDVR case. Set $\w^1_S:=S\otimes_{\mf S}\w^1_{\mf S/\Z_p}$. At each Shilov point (Definition \ref{def:shilov-point-scheme}), with $X_i=T_i$ for $i\neq j$, the natural map
	\[
	S_{L_j}\otimes_{S_R}\w^1_{S_R}\xrightarrow{\sim}\w^1_{S_{L_j}}
	\]
	is an isomorphism. Indeed, the source has basis $d\log T_1,\dots,d\log T_d$, while the target has basis $d\log u$ together with the $d\log T_i$ for $i\neq j$, and under this map
	\[
	d\log T_j=d\log u-\sum_{\substack{1\leq i\leq m\\i\neq j}}d\log T_i.
	\]
	The universal log derivation on $\mf S$ extends to a derivation $d:S\to\w^1_S$. A \ti{log connection} on an $S$-module $\ms M$ is an additive map
	\[\nabla:\ms M\to\ms M\otimes_{S}\w^1_S\]
	such that $\nabla(fm) = f\nabla(m) + m\otimes df$ for $f\in S$ and $m\in\ms M$. We extend the connection to higher differentials by maps
	\[\nabla^i:\ms M\otimes_{S}\w^i_S\to \ms M\otimes_{S}\w^{i+1}_S\]
	defined by $\nabla^i(m\otimes\omega)=\nabla(m)\wedge\omega+m\otimes d\omega$.
	We say $\nabla$ is \ti{integrable} if $\nabla^1\circ\nabla = 0$ (equivalently, $\nabla^{i+1}\circ\nabla^{i} = 0$ for every $i\geq 0$). In the small affine case, let $N_{T_i}:\ms M\to\ms M$ be the component of $\nabla$ along $d\log T_i$ for $i=1,\dots,d$. In the CDVR case, define $N_u$ and $N_{X_i}$ analogously using the displayed basis. Integrability is equivalent to pairwise commutativity of the corresponding operators \cite[Thm. 4.8]{berthelot2015notes}. We say that $\nabla$ is \ti{quasi-nilpotent} if the pullback $(\ms M,\nabla)$ to $S/p^n$ is quasi-nilpotent in the sense of \cite[Thm. 6.2(iii)]{katolog} and \cite[p. 19]{ogus1994f} for every $n\geq 1$.
	Now we recall the following definition.
	\begin{definition}[{cf. \cite[Def. B.23]{du2024log}}]
		Let $\ms M$ be an $S$-module. An \ti{HPD-stratification} on $\ms M$ is an isomorphism
		\[\eta:S^{(1)}\otimes_{s_0,S}\ms M\to S^{(1)}\otimes_{s_1,S}\ms M\]
		of $S^{(1)}$-modules, where $s_0,s_1:S\to S^{(1)}$ denote the coface maps, satisfying the cocycle condition on $S^{(2)}$ (cf. \cite[Rem. B.24]{du2024log}). In particular, the base change of $\eta$ along the ``multiplication'' map $S^{(1)}\to S$ is the identity on $\ms M$.
	\end{definition}
	The following result is an immediate application of the cited proposition.
	\begin{proposition}[{\cite[Prop. B.25]{du2024log}}]\label{prop:crystals-vs-hpd-vs-connection}
		The following categories are equivalent:
		\begin{enumerate}[label=(\alph*),font=\upshape]
			\item $\CR((X_1,M_{X_1})_{\mathrm{CRIS}})$ of coherent crystals on $(X_1,M_{X_1})_{\mathrm{CRIS}}$;
			\item the category of finitely generated quasi-coherent $S$-modules together with HPD-stratifications;
			\item the category of finite-type $S$-modules $\ms M$ together with a quasi-nilpotent integrable log connection
			\[\nabla:\ms M\to\ms M\otimes_{S}\w^1_S.\]
		\end{enumerate}
	\end{proposition}
	We briefly describe the equivalence. Let $s_{ij}:S^{(1)}\to S^{(2)}$, $0\leq i<j\leq 2$, denote the coface maps. Evaluating a coherent crystal $\mc E$ on the weakly final object $(X_1,D)$ and its self-products along the diagram
	\[
	\begin{tikzcd}[column sep=large]
		S
		\ar[r,shift left=.7ex,"s_0"]
		\ar[r,shift right=.7ex,swap,"s_1"]
		& S^{(1)}
		\ar[r,shift left=1.2ex,"s_{01}"]
		\ar[r,"s_{02}" description]
		\ar[r,shift right=1.2ex,swap,"s_{12}"]
		& S^{(2)}
	\end{tikzcd}
	\]
	gives a finite-type $S$-module with an HPD-stratification: the crystal condition gives an isomorphism between the pullbacks along $s_0$ and $s_1$, and the cocycle condition follows by checking that the relevant diagram commutes after pullback along the maps $s_{ij}$. The weak finality of $(X_1,D)$ and crystalline descent show that the HPD-stratification uniquely determines the coherent crystal, establishing the equivalence of (a) and (b). Given a pair $(\ms M,\eta)$ consisting of an $S$-module with HPD-stratification $\eta:s_0^*\ms M\xrightarrow{\sim}s_1^*\ms M$, reducing $\eta$ modulo the square of the PD-ideal of the diagonal gives a connection
	\[
	\nabla(m) = \sum_{i=1}^r N_i(m)\otimes d\log t_i,
	\]
	where $t_1,\dots,t_r$ are the framed logarithmic coordinates, i.e. $T_1,\dots,T_d$ in the small affine case and $u,X_1,\dots,X_b$ in the CDVR case. Conversely, $\eta$ is recovered from $\nabla$ by the logarithmic Taylor formula. For each $i$, let $U_i\in(S^{(1)})^\times$ be the unit satisfying $s_0(t_i)=U_is_1(t_i)$ in the log structure of $S^{(1)}$, and for $J=(j_1,\dots,j_r)\in\N^r$ set
	\[
	\gamma_J(U-1):=\prod_{i=1}^r\gamma_{j_i}(U_i-1),\quad\text{and}\quad N^{(J)}:=\prod_{i=1}^r\prod_{k=0}^{j_i-1}(N_i-k).
	\]
	Then by \cite[Constr. 3.12]{inoue2025log} (following the proof of \cite[Thm. 6.2]{katolog}), we have
	\begin{equation}\label{eq:taylor-formula-descent}
		\eta(1\otimes m)=\sum_{J\in\N^r}\gamma_J(U-1)\otimes N^{(J)}(m)
	\end{equation}
	in $S^{(1)}\otimes_{s_1,S}\ms M$. Formally, the right-hand side is $\sum_J\prod_i\gamma_{j_i}(\log U_i)\otimes\prod_iN_i^{j_i}(m)$, although the latter series does not converge over $S^{(1)}$ in general. We show in Lemma \ref{lem:galois-action-commutes-fil-frob} that it does converge, to the same value, after evaluation in $\Acris$. The cocycle condition guarantees that $\nabla$ is an integrable connection (cf. \cite[Thm. 6.2]{katolog} in the logarithmic case, following \cite[Thm. 4.2.11]{berthelot1974cohomologie} in the classical case); hence the corresponding differential operators commute, and the convergence condition is precisely quasi-nilpotence. Moreover, this recipe is reversible, thereby establishing the equivalence of (b) and (c).

	\section{Prismatic \texorpdfstring{$F$}{F}-crystals, semistability, and realizations}\label{sec:prismatic-f-crystals-realizations}
	We recall basic definitions and results on prismatic $F$-crystals, Laurent $F$-crystals, and various realization functors in the small affine and log CDVR settings. Most material is from \cite[\textsection 3]{du2024log}, and a critical result we restate for our purposes is \cite[Prop. 6.23]{inoue2025log} comparing Hodge and Nygaard filtrations on the filtered $F$-isocrystal attached to an analytic prismatic $F$-crystal (Proposition \ref{prop:de-rham-nygaard-comparison}). We also show that, under our ramification restriction, analytic prismatic $F$-crystals of height at most $h$ extend to genuine prismatic $F$-crystals (Proposition \ref{prop:small-ram-implies-projective}).
	\subsection{Log prismatic \texorpdfstring{$F$}{F}-crystals}\label{subsec:log-prismatic-f-crystals}
	In this section, we take for $(X,M_X)$ either (1) a small affine or (2) the log formal spectrum of a CDVR. For a log prism $(A,I,M_{\Spf A})\in (X,M_X)_\Prism$, the $\delta$-structure on $A$ induces a Frobenius $\vi_A$ on $A$, and $\vi_A$ acts on $\Spec A\setminus V(p,I)$.
	\begin{definition}[cf. {\cite[Def. 3.3]{du2024log}}]\label{def:prismatic-f-crystals}
		\indent
		\begin{enumerate}
			\item[1.] Write $\Vect^{\vi}(A,I)$ for the category of pairs $(\mf M_A,\vi_{\mf M_A})$, where $\mf M_A$ is a finite projective $A$-module and $\vi_{\mf M_A}:\mf M_A\longrightarrow\mf M_A[I^{-1}]$ is $\vi_A$-semilinear, such that its $A$-linearization
			\[
			\Phi_{\mf M_A}:\mf M_A^*[I^{-1}]
			:=\bigl(A\otimes_{\vi_A,A}\mf M_A\bigr)[I^{-1}]
			\xrightarrow{\sim}\mf M_A[I^{-1}],
			\quad a\otimes m\longmapsto a\vi_{\mf M_A}(m),
			\]
			is an isomorphism. We call the objects of this category \ti{projective Breuil--Kisin modules over $A$}.
			\item[1'.] Write $\Vect^{\mathrm{an},\vi}(A,I)$ for the category of pairs $(\mc E_A,\vi_{\mc E_A})$, where $\mc E_A$ is a vector bundle on $\Spec A\setminus V(p,I)$ and
			\[
			\vi_{\mc E_A}:\mc E_A\longrightarrow\mc E_A[I^{-1}]
			\]
			is $\vi_A$-semilinear, such that its linearization
			\[
			\Phi_{\mc E_A}:\vi_A^*\mc E_A[I^{-1}]
			\xrightarrow{\sim}\mc E_A[I^{-1}]
			\]
			is an isomorphism. We call the objects of this category \ti{analytic Breuil--Kisin modules over $A$}.
			\item[2.] A \ti{prismatic $F$-crystal} $(\mc E,\vi_{\mc E})$ on the logarithmic prismatic site $(X,M_X)_\Prism$ is a vector bundle $\mc E$ on $((X,M_X)_\Prism,\mc O_\Prism)$ together with a $\vi$-semilinear map
			\[
			\vi_{\mc E}:\mc E\longrightarrow\mc E[\mc I_\Prism^{-1}]
			\]
			whose linearization is an isomorphism
			\[
			\Phi_{\mc E}:\vi^*\mc E[\mc I_\Prism^{-1}]
			\xrightarrow{\sim}\mc E[\mc I_\Prism^{-1}].
			\]
			Thus $\vi_{\mc E}(m)=\Phi_{\mc E}(1\otimes m)$, and conversely $\Phi_{\mc E}(a\otimes m)=a\vi_{\mc E}(m)$; in particular, this is the same datum as the convention of \cite[Def. 3.3]{du2024log}. Write $\Vect^\vi((X,M_X)_\Prism)$ for the category of prismatic $F$-crystals on $(X,M_X)$. By \cite[Prop. 3.2]{du2024log}, there is a natural equivalence of categories
			\[
			\Vect^\vi((X,M_X)_\Prism)\simeq\lim_{(A,I,M_{\Spf A})\in (X,M_X)_\Prism}\Vect^\vi(A,I).
			\]
			\item[2'.] The category $\Vect^{\mathrm{an},\vi}((X,M_X)_\Prism)$ of \ti{analytic prismatic $F$-crystals} over $(X,M_X)_\Prism$ is defined as
			\[
			\Vect^{\mathrm{an},\vi}((X,M_X)_\Prism)
			:=\lim_{(A,I,M_{\Spf A})\in (X,M_X)_\Prism}\Vect^{\mathrm{an},\vi}(A,I).
			\]
		\end{enumerate}
		A prismatic $F$-crystal $(\mc E,\vi_{\mc E})$ is \ti{effective} if $\vi_{\mc E}$ takes values in $\mc E$, or equivalently if $\Phi_{\mc E}$ restricts to a map $\vi^*\mc E\to\mc E$, which we again denote by $\Phi_{\mc E}$. We use the analogous definition for (analytic) Breuil--Kisin modules and analytic prismatic $F$-crystals. We write $\Vect^{\vi,\mathrm{eff}}((X,M_X)_\Prism)$ for the full subcategory of $\Vect^\vi((X,M_X)_\Prism)$ consisting of effective prismatic $F$-crystals.
		
		An effective prismatic $F$-crystal $(\mc E,\vi_{\mc E})$ has \ti{height at most $h$} if
		\[
		\mc I_\Prism^h\mc E\subseteq
		\Phi_{\mc E}(\vi^*\mc E)\subseteq\mc E,
		\]
		or equivalently if $\operatorname{coker}(\Phi_{\mc E})$ is killed by $\mc I_\Prism^h$. For an effective (analytic) Breuil--Kisin module $(\mf M_A,\vi_{\mf M_A})$ over $(A,I)$, the analogous condition is
		\[
		I^h\mf M_A\subseteq
		\Phi_{\mf M_A}(\mf M_A^*)\subseteq\mf M_A.
		\]
		The least such $h$ is called the \ti{height}. We denote the category of effective (analytic) Breuil--Kisin modules of height at most $h$ by $\Vect^{(\mathrm{an}),\vi,h}(A,I)$ and effective prismatic $F$-crystals of height at most $h$ by $\Vect^{\vi,h}((X,M_X)_\Prism)$. Similarly, we have the category of \ti{effective analytic prismatic $F$-crystals of height at most $h$}
		\[\Vect^{\mathrm{an},\vi,h}((X,M_X)_\Prism):=\varprojlim_{(A,I,M_{\Spf A})\in(X,M_X)_\Prism}\Vect^{\mathrm{an},\vi,h}(A,I).\]
		We will drop the subscript $A$ from $(\mf M_A,\vi_{\mf M_A})$ when it is clear from context.
	\end{definition}
	\begin{remark}[cf. {\cite[\textsection 3.1]{du2024log}}]
		For a prism $(A,I)$, its \ti{Breuil--Kisin twist} $A\{1\}$ is defined in \cite[\textsection 2.3, 2.5]{bhatt2022absolute}. This yields an object $\mc O_\Prism\{1\}\in\Vect^\vi((X,M_X)_\Prism)$ whose underlying $\mc O_\Prism$-module is invertible. For each $n\in\Z$, write $\mc O_\Prism\{n\}:=(\mc O_\Prism\{1\})^{\otimes n}$. We have a canonical isomorphism $\vi^*\mc O_\Prism\{n\}\simeq\mc I_\Prism^{-n}\mc O_\Prism\{n\}$ by \ti{loc. cit.}. For any $\mc E_\Prism\in\Vect^{\mathrm{an},\vi}((X,M_X)_\Prism)$, we define $\mc E_\Prism\{n\}:=\mc E_\Prism\otimes_{\mc O_\Prism}\mc O_\Prism\{n\}$. The crystal $\mc E_\Prism\{n\}$ is effective for $n\ll 0$ (\cite[Rem. 3.10(1)]{du2024log}).
	\end{remark}
	Let $(\mf S,(E),M_{\Spf\mf S})$ be the Breuil--Kisin log prism associated to $(X,M_X)$, and let
	\[
	p_0,p_1:(\mf S,(E),M_{\Spf\mf S})
	\rightrightarrows
	(\mf S^{(1)},(E),M_{\Spf\mf S^{(1)}})
	\]
	denote the two projection morphisms to its first self-product in the log prismatic site (Proposition \ref{prop:bk-log-prims-basic-properties}).
	\begin{definition}[{\cite[Def. 3.7]{du2024log}}]\label{def:bk-descent-data}
		Let $\DD_{\mf S}:=\DD_{\mf S_{R,\square}}$ denote the category of \ti{(integral) Breuil--Kisin descent data}: objects are triples $(\mf M, \vi_{\mf M}, \eps)$ where
		\begin{itemize}
			\item $\mf M$ is a torsion-free finite $\mf S_R$-module such that $\mf M[p^{-1}]$ is $\mf S_R[p^{-1}]$-projective\footnote{By \cite[Rem. 3.10(2), Prop. 5.14]{du2024log}, this condition is redundant.}, $\mf M[E^{-1}]$ is $\mf S[E^{-1}]$-projective, and $\mf M = \mf M[p^{-1}]\cap\mf M[E^{-1}]$;
			\item $\vi_{\mf M}:\mf M\to\mf M[E^{-1}]$ is $\vi_{\mf S}$-semilinear, and its linearization
			\[
			\Phi_{\mf M}:\mf M^*[E^{-1}]
			:=\bigl(\mf S\otimes_{\vi,\mf S}\mf M\bigr)[E^{-1}]
			\xrightarrow{\sim}\mf M[E^{-1}]
			\]
			is an isomorphism of $\mf S[E^{-1}]$-modules;
			\item $\eps\colon \mf S^{(1)}\otimes_{p_0,\mf S}\mf M\xrightarrow{\sim}\mf S^{(1)}\otimes_{p_1,\mf S}\mf M$ is an isomorphism of $\mf S^{(1)}$-modules that satisfies the cocycle condition over $\mf S^{(2)}$ and is compatible with $\Phi_{\mf M}$ after inverting $E$. Explicitly, if $\eps^*$ denotes the induced isomorphism between the Frobenius pullbacks, then
			\begin{equation}\label{eq:frob-desc-comp}
				\eps\circ(1\otimes\Phi_{\mf M})
				=(1\otimes\Phi_{\mf M})\circ\eps^*.
			\end{equation}
		\end{itemize}
		Morphisms of $\DD_{\mf S}$ are $\mf S$-linear maps which are compatible with all the structures. An object is \ti{effective} if $\vi_{\mf M}$ takes values in $\mf M$, equivalently if $\Phi_{\mf M}(\mf M^*)\subseteq\mf M$, and it has \ti{height at most $h$} if
		\[
		E^h\mf M\subseteq\Phi_{\mf M}(\mf M^*)\subseteq\mf M.
		\]
		We let $\DD_{\mf S}^h$ denote the category of objects of height at most $h$, $\DD_{\mf S}^{\mathrm{vb}}$ the full subcategory of $\DD_{\mf S}$ for which $\mf M$ is projective, and $\DD^{\mathrm{vb},h}_{\mf S}$ the intersection of the two.
	\end{definition}
	Evaluation of an analytic prismatic $F$-crystal $(\mc E,\vi_{\mc E})$ along the diagram
	\[p_0,p_1:(\mf S,(E),M_{\Spf\mf S})\to(\mf S^{(1)},(E),M_{\Spf\mf S^{(1)}})\]
	yields an object $(\mf M,\vi_{\mf M},\eps)$ of $\DD_{\mf S}$, where $
	\mf M = \mc E((\mf S,(E),M_{\Spf\mf S}))$ and \[\vi_{\mf M}=\vi_{\mc E}((\mf S,(E),M_{\Spf\mf S})):
	\mf M\longrightarrow\mf M[E^{-1}].\]
	The descent datum $\eps$ is the identification
	\[\eps:\mf S^{(1)}\otimes_{p_0,\mf S}\mf M\simeq\mc E((\mf S^{(1)},(E),M_{\Spf\mf S^{(1)}}))\simeq\mf S^{(1)}\otimes_{p_1,\mf S}\mf M\]
	which satisfies the cocycle condition $p_{12}^*\eps\,\circ\, p_{01}^*\eps = p_{02}^*\eps$ over $\mf S^{(2)}$ (where $p_{ij}^*$ denotes $\mf S^{(2)}\otimes_{p_{ij},\mf S^{(1)}}(-)$).
	\begin{lemma}[cf. {\cite[Lem. 3.8]{du2024log}}]\label{lem:descent-lemma-module-version}
		The functor defined above gives an equivalence of categories \[\Vect^{\mathrm{an},\vi}((X,M_X)_\Prism)\xrightarrow{\sim}\DD_{\mf S}\]
		which restricts to an equivalence
		\[\Vect^{\vi}((X,M_X)_\Prism)\xrightarrow{\sim}\DD^{\mathrm{vb}}_{\mf S}.\]
		Moreover, it preserves effectivity and, for every $h\geq0$, restricts to equivalences
		\[
		\Vect^{\mathrm{an},\vi,h}((X,M_X)_\Prism)
		\xrightarrow{\sim}\DD_{\mf S}^h,\quad\text{and}\quad
		\Vect^{\vi,h}((X,M_X)_\Prism)
		\xrightarrow{\sim}\DD_{\mf S}^{\mathrm{vb},h}.
		\]
	\end{lemma}
	\begin{proof}
		The two underlying equivalences are \cite[Lem. 3.8]{du2024log}, and their compatibility with effectivity is \cite[Lem. 3.5]{du2024log}. It remains only to check the assertion about height. Evaluation on the Breuil--Kisin log prism carries $\Phi_{\mc E}$ to $\Phi_{\mf M}$ and carries the distinguished ideal $\mc I_\Prism$ to $(E)$. Thus, the inclusion
		\[
		\mc I_\Prism^h\mc E\subseteq
		\Phi_{\mc E}(\vi^*\mc E)\subseteq\mc E
		\]
		evaluates to
		\[
		E^h\mf M\subseteq\Phi_{\mf M}(\mf M^*)\subseteq\mf M.
		\]
		In the analytic case, we take sections over $\Spec\mf S-V(p,E)$, which commutes with $\vi_{\mf S}^*$ since $\vi_{\mf S}$ is flat. Conversely, under the descent equivalence the latter inclusions base change to the corresponding inclusions on the prismatic cover used to reconstruct $\mc E$. The height condition is equivalently the vanishing of the morphism
		\[
		\mc I_\Prism^h\mc E\longrightarrow
		\operatorname{coker}(\Phi_{\mc E}),
		\]
		and vanishing of a morphism of finite quasi-coherent modules is faithfully flat local. The condition therefore descends to $\mc E$. Thus the height-at-most-$h$ conditions are equivalent, and in particular the least possible heights agree.
	\end{proof}
	This lemma gives the Kisin-module description of prismatic $F$-crystals. Recall that $e$ is the absolute ramification index of $\mc O_K$.
	\subsection{Projectivity under small ramification}\label{subsec:fontaine-lafaille-is-projective}
	\begin{proposition}\label{prop:small-ram-implies-projective}
		Let $(\mf M,\vi_{\mf M})$ be an analytic Breuil--Kisin module over $\mf S_R$ of height at most $h$ and suppose $eh<p-1$. Then $\mf M$ is finite projective.
	\end{proposition}
	\begin{proof}
		Put $\mf S=\mf S_R$. Fix a maximal ideal $\mf q$ of $\mf S$, and denote the $\mf q$-adic completion of $\mf S$ by $\mf S_{\mf q}^\wedge$. Write $\mf M^\wedge_{\mf q}:=\mf S_{\mf q}^\wedge\otimes_{\mf S}\mf M$, and $(\mf M^\wedge)^*_{\mf q}:=\mf S_{\mf q}^\wedge\otimes_{\vi,\mf S}\mf M$. It suffices to show that $\mf M^\wedge_{\mf q}$ is projective at every such maximal ideal $\mf q$ of $\mf S$. The Frobenius $\vi$ on $\mf S$ uniquely extends to $\mf S_{\mf q}^\wedge$, and by the proof of \cite[Lem. 2.7]{du2024completed}, $\vi$ is faithfully flat on $\mf S_{\mf q}^\wedge$. By the proof of \cite[Prop. 5.14]{du2024log}, we can find some $s_i\in\mf q$ so that
		\begin{equation}\label{eq:breuil-kisin-completion-structure}
			\mf S_{\mf q}^\wedge=
			\begin{cases}
				W(k_{\mf q})[[s_1,\dots,s_{d-1}]][[u]],& \\
				W(k_{\mf q})[[s_1,\dots,s_{d-a}]][[T_1,\dots,T_a]],&2\leq a\leq m,
			\end{cases}
		\end{equation}
		for a finite extension $k_{\mf q}$ of $k$. The first case occurs when $\mf q$ contains exactly one of $T_1,\dots,T_m$, and the second when (up to renaming) $T_1,\dots,T_a$ are the $T_i$ contained in $\mf q$ and $a\geq 2$. In the first case, $\mf q = (p,u,s_1,\dots,s_{d-1})$, and in the second, $\mf q = (p,T_1,\dots,T_a,s_1,\dots,s_{d-a})$. The following argument does not distinguish between these cases, so we simply write 
		\[\mf S_{\mf q}^\wedge = W(k_{\mf q})[[x_1,\dots,x_{d}]]\]
		with $x_1 = u$ and $x_i = s_{i-1}$ for $2\leq i\leq d$ in the first case, and $x_i = T_i$ for $1\leq i\leq a$ and $x_i = s_{i-a}$ for $a+1\leq i\leq d$. We write $u = wv$ with $w = u$ and $v = 1$ in the first case, and $w = x_1\cdots x_a$ and $v = T_{a+1}\cdots T_m\in\mf S_{\mf q}^\times$ in the second. Let $r = eh$, and note that $E^h\equiv u^{eh} = u^r = w^rv^r\bmod{p}$. We now suppress most $\mf q$-subscripts for simplicity. By flatness, we have that $(\mf M^\wedge)^*:=\mf S^\wedge\otimes_{\vi,\mf S_{\mf q}}\mf M_{\mf q}$ is $E$-torsion-free, and the height-condition supplies maps 
		\[\Phi:(\mf M^\wedge)^*\to\mf M^\wedge\quad\text{and}\quad\Psi:\mf M^\wedge\to(\mf M^\wedge)^*\]
		with $\Phi\Psi = E^h$ and $\Psi\Phi = E^h$. Indeed, $\Phi$ is injective as it becomes an isomorphism after inverting $E$. Let $\overline{\mf S}=\mf S^\wedge/p$ and $\overline{\mf M}:=\mf M^\wedge/p$. Reducing modulo $p$ and absorbing the unit into $\Psi$, we obtain $\overline{\mf S}$-linear maps 
		\[f:\overline{\mf M}^*\to\overline{\mf M}\quad\text{and}\quad g:\overline{\mf M}\to\overline{\mf M}^*\]
		satisfying $fg = w^r$ and $gf = w^r$. Moreover, $\overline{\mf M}[w^{-1}]$ is projective, since $\mf M[E^{-1}]$ is projective. 
		
		Fix $i>0$ and set $H=\Ext_{\overline{\mf S}}^i(\overline{\mf M},\overline{\mf S})$. These are finite modules, and $H[w^{-1}]=0$ because $\overline{\mf M}_{\mf q}[w^{-1}]$ is projective. Flatness of $\vi$ implies
		\[
		\Ext_{\overline{\mf S}}^i(\overline{\mf M}^*,\overline{\mf S})\simeq H^*:=\overline{\mf S}\otimes_{\vi,\overline{\mf S}}H.
		\]
		The maps $f$ and $g$ induce maps $f:H\to H^*$ and $g:H^*\to H$ (arrows reversed since $\Ext_{\overline{\mf S}}^i(-,\overline{\mf S})$ is contravariant) whose composites $gf$ and $fg$ give multiplication by $w^r$. Since $H[w^{-1}] = 0$ and $H$ is a finite $\overline{\mf S}$-module, we have $w^nH = 0$ for some $n\geq 0$. Choose the smallest such $n$; we aim to show $n = 0$, i.e. $H = 0$. Since multiplication by $w^r$ on $H^*$ factors through $H$, we have $w^{n+r}H^* = 0$. Write $n+r = pq + t$ with $0\leq t<p$. Then for any $z\in H$, 
		\[0 = w^{n+r}(1\otimes z) = w^t\otimes w^qz\quad\text{in $H^*$}.\]
		Now note that the monomials $x^\alpha = x_1^{\alpha_1}\cdots x_d^{\alpha_d}$ with $0\leq \alpha_i<p$ form a basis of $\overline{\mf S}$ as a module over itself via the Frobenius, and $w^t= x_1^t\cdots x_a^t$ is one of these basis elements. Hence $H\to H^*:z\mapsto w^t\otimes z$ is injective, hence $w^qz = 0$. Since $z$ was arbitrary, $w^qH= 0$. If $n>0$, then $q = \lfloor\frac{n+r}{p}\rfloor<n$ since $r<p-1$, contradicting the minimality of $n$. Hence $n = 0$ and $H = 0$ for any $i>0$, meaning that $\overline{\mf M}$ is projective, since $\overline{\mf S}$ is a regular local ring. Since $\mf M^\wedge$ is finitely generated and $p$-torsion-free, it is itself projective. Since $\mf q$ was arbitrary and completion is faithfully flat, $\mf M$ is projective. 
	\end{proof}
	\begin{remark}
		Under the first case of \eqref{eq:breuil-kisin-completion-structure}, the argument of \cite[Prop. 4.3]{liu2020relative} (given there for $h=1$) shows that $\mf M$ is projective, but it does not handle the second case. 
	\end{remark}
	\begin{remark}
		The restriction functor $\Vect^{\vi}((X,M_X)_\Prism)\to\Vect^{\mathrm{an},\vi}((X,M_X)_\Prism)$ realizes prismatic $F$-crystals as a full subcategory of analytic prismatic $F$-crystals. By Proposition \ref{prop:small-ram-implies-projective}, an analytic prismatic $F$-crystal of height at most $h$ extends to a genuine prismatic $F$-crystal whenever $eh<p-1$, i.e. the restriction induces an equivalence $\Vect^{\vi,h}((X,M_X)_\Prism)\xrightarrow{\sim}\Vect^{\mathrm{an},\vi,h}((X,M_X)_\Prism)$. In the CDVR case, this holds without any restriction on $e$ and $h$ (\cite[Cor. 3.9]{du2024log}). In forthcoming work, we remove the restriction on $e$ in the small affine case by working with torsion and analytic variants of Breuil modules, for which projectivity is not required.
	\end{remark}

	\subsection{Laurent \texorpdfstring{$F$}{F}-crystals and the \'{e}tale realization}\label{subsec:laurent-and-etale-phi}
	Let $(X,M_X)$ be a bounded $p$-adic fine and saturated log formal scheme. We recall the definition of Laurent $F$-crystals on the absolute log prismatic site and their relation to $\Z_p$-local systems on the generic fiber $X_\eta$ of $X$.
	\begin{definition}[{\cite[Def. 3.12]{du2024log}}]\label{def:laurent-f-crystal}
		A \ti{Laurent $F$-crystal} on $(X,M_X)_\Prism$ consists of a pair $(\mc E,\vi_{\mc E})$ where $\mc E$ is a crystal in vector bundles on the ringed site $((X,M_X)_\Prism,\mc O_\Prism[\mc I_\Prism^{-1}]^\wedge_p)$ and $\vi_{\mc E}:\mc E\to\mc E$ is $\vi$-semilinear, whose linearization $\Phi_{\mc E}:\vi^*\mc E\xrightarrow{\sim}\mc E$ is an isomorphism. We write
		\[\Vect((X,M_X)_\Prism,\mc O_\Prism[\mc I_\Prism^{-1}]^\wedge_p)^{\vi=1}\]
		for the category of Laurent $F$-crystals on $(X,M_X)_\Prism$.
	\end{definition}
	Let $R$ be a small affine, or let $R = \mc O_L$ be a CDVR, and let $(X,M_X) = (\Spf R,M_{\Spf R})$ be the $p$-adic log formal scheme from Section~\ref{subsec:bk-log-prisms}. With the notation from the end of Section~\ref{subsec:bk-log-prisms}, let $G_R = \Gal(\overline{R}[p^{-1}]/R[p^{-1}])$ if $R$ is small affine, and let $G_R = \Gal(\overline{L}/L)$ if $R = \mc O_L$.
	\begin{theorem}[{\cite[Thm. 3.14, Rem. 3.15]{du2024log}}]\label{thrm:prism-crys-equals-loc-systm}
		Assume that $(X,M_X)$ is semistable or the log formal spectrum of a CDVR. There is a natural equivalence of categories
		\[
		\Vect((X,M_X)_\Prism,\mc O_\Prism[\mc I_\Prism^{-1}]^\wedge_p)^{\vi=1}\xrightarrow{\sim}\Loc_{\Z_p}(X_\eta).
		\]
		If $X=\Spf R$ is as above, then $\Loc_{\Z_p}(X_\eta)\simeq\Rep_{\Z_p}(G_R)$, and the composite maps a Laurent $F$-crystal $(\mc E,\vi_{\mc E})$ to $\mc E(\Ainf(\overline{R}))^{\vi = 1}$.
	\end{theorem}
	\subsection{Prismatic semistability and purity}\label{subsec:prismatic-semistability-and-purity}
	\begin{definition}[{\cite[Def. 3.17]{du2024log}, \cite[Def. 3.26]{du2024log}}]\label{def:prismatic-semistable}
		Let $(X,M_X)$ be a semistable $p$-adic log formal scheme or the log formal spectrum of a CDVR.
		\begin{enumerate}
			\item The \ti{\'{e}tale realization functor} is defined to be the composite
			\[T_{\mathrm{et}}: \Vect^{\mathrm{an},\vi}((X,M_X)_\Prism)\to\Vect((X,M_X)_\Prism,\mc O_\Prism[\mc I_\Prism^{-1}]^\wedge_p)^{\vi = 1}\xrightarrow[\text{Thm. \ref{thrm:prism-crys-equals-loc-systm}}]{\sim}\Loc_{\Z_p}(X_\eta).\]
			\item By \cite[Prop. 3.20]{du2024log}, the \'{e}tale realization functor is fully faithful. A $\Z_p$-local system $\mathbb L$ on $X_\eta$ is \ti{prismatic semistable} if it is in the essential image of $T_{\mathrm{et}}$.
			\item Suppose that $X=\Spf R$ is small affine or the formal spectrum of a CDVR, and let $V$ be a finite free $\Z_p$-representation of $G_R$. We say that $V$ is \ti{prismatic semistable} if the associated local system $\mathbb L$ on $X_\eta$ is prismatic semistable.
		\end{enumerate}
	\end{definition}
	The \'{e}tale realization is compatible with Breuil--Kisin and Tate twists: for $\mc E_\Prism\in\Vect^{\mathrm{an},\vi}((X,M_X)_\Prism)$ and $n\in\Z$, there is a natural isomorphism $T_{\mathrm{et}}(\mc E_\Prism\{n\})\simeq T_{\mathrm{et}}(\mc E_\Prism)(n)$ (\cite[Construction 4.8, Example 4.9]{bhatt2021prismatic}).
	Let $(X,M_X)$ be a semistable $p$-adic log formal scheme over $\mc O_K$, and retain the notation $\xi_j$, $(\Delta_j,M_{\Delta_j})$, and $\iota_j:(\Delta_j,M_{\Delta_j})\to(X,M_X)$ for its Shilov data from Definition \ref{def:shilov-point-scheme}. The morphisms $\iota_j$ induce maps $(\iota_j)_\eta:(\Delta_j)_\eta\to X_\eta$ on generic fibers. The main theorem of \cite{du2024log} is the following purity theorem.
	\begin{theorem}[{\cite[Thm. 4.1, Thm. 5.1, Cor. 5.5]{du2024log}}]\label{thrm:purity}
		Let $X$ be a semistable formal scheme, and let $\mathbb L$ be a $\Z_p$-local system on $X_\eta$. The following are equivalent:
		\begin{enumerate}[label=(\alph*),font=\upshape]
			\item $\mathbb L$ is prismatic semistable;
			\item $(\iota_j)_\eta^{*}\mathbb L$ is prismatic semistable for each $j = 1,\dots,m$;
			\item $(\iota_j)_\eta^*\mathbb L$ is $\mc O\mathbb B_{\mathrm{st}}$-admissible for each $j=1,\dots,m$.
		\end{enumerate}
	\end{theorem}
	
	\subsection{The integral crystalline and isocrystalline realizations}\label{subsec:crystalline-realization}
	Let $(X,M_X)$ be a small affine or the log formal spectrum of a CDVR, and set $(X_1,M_{X_1}):=(X,M_X)\otimes_{\Z_p}\Z/p$. On this ``special fiber,'' we consider the absolute log crystalline site $(X_1,M_{X_1})_{\mathrm{CRIS}}$ (cf. \cite[Def. B.5]{du2024log}). Write $\Vect^\vi((X_1,M_{X_1})_{\mathrm{CRIS}})$ for the category of locally free $F$-crystals on this site. Thus an object is a locally free crystal $\mc E_{\mathrm{cris}}$ equipped with a semilinear Frobenius
	\[
	\vi_{\mc E_{\mathrm{cris}}}:\mc E_{\mathrm{cris}}\longrightarrow\mc E_{\mathrm{cris}}
	\]
	whose linearization
	\[
	\Phi_{\mc E_{\mathrm{cris}}}:\vi^*\mc E_{\mathrm{cris}}\longrightarrow\mc E_{\mathrm{cris}}
	\]
	is an isogeny. We recall the constructions from \cite[\textsection 3.5]{du2024log}. Fix $(\mc E_\Prism,\vi_{\mc E_\Prism})\in\Vect^{\vi}((X,M_X)_\Prism)$, and let $(\mf M,\vi_{\mf M},\eps)\in\DD_{\mf S}$ be the associated Breuil--Kisin module with descent datum. For each $n\geq 1$, set
	\[\ms M_n:= S\otimes_{\vi,\mf S}\mf M/p^n\mf M.\]
	Taking the base change of $\eps$ gives an isomorphism
	\[\eta_n:S^{(1)}\otimes_{s_0,S}\ms M_n\xrightarrow{\sim}S^{(1)}\otimes_{s_1,S}\ms M_n\]
	satisfying the cocycle condition; such data constitute an \ti{HPD-stratification} (\cite[Def. B.23]{du2024log}). The object $(\ms M,\eta):=\varprojlim_n(\ms M_n,\eta_n)$
	determines a locally free crystal $\mc E_{\mathrm{cris}}$ on $(X_1,M_{X_1})_{\mathrm{CRIS}}$ (\cite[Prop. B.25]{du2024log}). The HPD-stratification functorially determines a quasi-nilpotent integrable connection
	\[\nabla:\ms M\to\ms M\otimes_{S}\w^{1}_{(S,M_S)/\Z_p},\]
	and the pairs $(\ms M,\eta)$ and $(\ms M,\nabla)$ determine one another (cf. \ti{loc. cit.}). The semilinear Frobenius $\vi_{\mf M}$, equivalently its linearization $\Phi_{\mf M}$, induces after inverting $p$ a semilinear Frobenius $\vi_{\ms M[p^{-1}]}$ on $\ms M[p^{-1}]$ whose linearization $\Phi_{\ms M[p^{-1}]}$ is an isomorphism and is compatible with $\eta[p^{-1}]$. We therefore obtain the $F$-isocrystal $(\mc E_{\mathrm{cris},\Q},\vi_{\mc E_{\mathrm{cris},\Q}})\in\Vect^\vi_\Q((X_1,M_{X_1})_{\mathrm{CRIS}})$ determined by the triple $(\ms M[p^{-1}],\vi_{\ms M[p^{-1}]},\eta[p^{-1}])$,
	as in \cite[Lem. 3.34]{du2024log}.
	
	Suppose now that $\mc E_\Prism$ is effective. Then $\vi_{\mf M}$ takes values in $\mf M$, and the formula
	\[
	\vi_{\ms M}(s\otimes m):=\vi_S(s)\otimes\vi_{\mf M}(m)
	\]
	defines a semilinear Frobenius on $\ms M=S\otimes_{\vi,\mf S}\mf M$. Frobenius compatibility of the descent datum $\eps$ implies that $\vi_{\ms M}$ is compatible with the HPD-stratification $\eta$, and hence defines a Frobenius $\vi_{\mc E_{\mathrm{cris}}}$ on the corresponding crystal. Since $\Phi_{\mf M}$ is an isomorphism after inverting $E$ and $\vi(E)=pc_1$ with $c_1\in S^\times$, the linearization $\Phi_{\mc E_{\mathrm{cris}}}$ is an isogeny. Thus $(\mc E_{\mathrm{cris}},\vi_{\mc E_{\mathrm{cris}}})$ is a locally free $F$-crystal.
	\begin{definition}
		The \ti{integral crystalline realization} is the functor
		\[
		D_{\mathrm{cris}}:
		\Vect^{\vi,\mathrm{eff}}((X,M_X)_\Prism)
		\longrightarrow
		\Vect^\vi((X_1,M_{X_1})_{\mathrm{CRIS}}),
		\quad
		(\mc E_\Prism,\vi_{\mc E_\Prism})
		\longmapsto
		(\mc E_{\mathrm{cris}},\vi_{\mc E_{\mathrm{cris}}}).
		\]
		The rational construction above extends canonically to analytic prismatic $F$-crystals (\cite[Cor. 3.31]{du2024log}) and defines the \ti{isocrystalline realization} functor
		\[
		D_{\mathrm{isoc}}:
		\Vect^{\mathrm{an},\vi}((X,M_X)_\Prism)
		\longrightarrow
		\Vect^\vi_\Q((X_1,M_{X_1})_{\mathrm{CRIS}}),
		\quad
		\mc E_\Prism\longmapsto
		(\mc E_{\mathrm{cris},\Q},\vi_{\mc E_{\mathrm{cris},\Q}}).
		\]
	\end{definition}
	If $\mc E_\Prism$ has height at most $h$, then its integral crystalline realization satisfies the analogous height condition
	\[
	p^h\mc E_{\mathrm{cris}}
	\subseteq
	\Phi_{\mc E_{\mathrm{cris}}}(\vi^*\mc E_{\mathrm{cris}})
	\subseteq
	\mc E_{\mathrm{cris}}.
	\]
	Indeed, this follows by applying $S\otimes_{\vi,\mf S}(-)$ to the corresponding inclusions for $\Phi_{\mf M}$ and using $\vi(E)=pc_1$ with $c_1\in S^\times$.
	\begin{remark}
		This notation differs slightly from \cite[Def. 6.14]{inoue2025log}, where $T$ is used in place of $D$. Moreover, \cite{du2024log} refers to the isocrystalline realization as the ``crystalline realization''. For every effective prismatic $F$-crystal there is a natural identification
		\[
		D_{\mathrm{cris}}(\mc E_\Prism)[p^{-1}]
		\simeq
		D_{\mathrm{isoc}}(\mc E_\Prism).
		\]
	\end{remark}
	
	We now use the conventions of \cite[\textsection 3.6]{du2024log} on period rings and period sheaves. Fix a locally free $F$-isocrystal $(\mc E_\Q,\vi_{\mc E_\Q})$ on $(X_1,M_{X_1})_{\mathrm{CRIS}}$. Let $U\in\operatorname{Perfd}/X_{\eta,\mathrm{pro\acute{e}t}}$, and let $\widehat{U}=\Spa(A,A^+)$ be the associated affinoid perfectoid. Set
	\[\mc E_\Q(\mathbb B_{\mathrm{cris}}^+)(U):=\mathbb B_{\mathrm{cris}}^+(U)\otimes_{\mathbb B_{\mathrm{cris}}^+(A^+)}\mc E_\Q(\mathbb A_{\mathrm{cris}}(A^+)).\]
	For a $\Z_p$-local system $\mathbb L$ on $X_{\eta,\mathrm{pro\acute{e}t}}$, we say that $\mathbb L$ and $(\mc E_\Q,\vi_{\mc E_\Q})$ are \ti{associated} if there is an isomorphism
	\[\alpha_{\mathrm{cris},\mathbb L,\mc E_\Q}:\mc E_\Q(\mathbb B_{\mathrm{cris}})\xrightarrow{\sim}\mathbb B_{\mathrm{cris}}\otimes_{\Z_p}\mathbb L\]
	of sheaves of $\mathbb B_{\mathrm{cris}}$-modules on $X_{\eta,\mathrm{pro\acute{e}t}}$ that is compatible with Frobenius. Let $\mf M\in\DD_{\mf S}$ denote the Breuil--Kisin module with descent datum associated to $\mc E_\Prism$, and let $T=\bigl(\mc E_\Prism(\Ainf(\overline{R}))[E^{-1}]^\wedge_p\bigr)^{\vi=1}$ be the $G_R$-representation corresponding to $T_{\mathrm{et}}(\mc E_\Prism)$ under Theorem \ref{thrm:prism-crys-equals-loc-systm}. By \cite[Prop. 3.42]{du2024log}, $\mathbb L:=T_{\mathrm{et}}(\mc E_\Prism)$ and $D_{\mathrm{isoc}}(\mc E_\Prism)$ are associated. In our setting (the small affine or CDVR case), this means that there are $(\vi,G_R)$-equivariant isomorphisms
	\[\mathbb B_{\mathrm{cris}}(\overline{R})\otimes_{\mf S}\mf M\simeq\mathbb B_{\mathrm{cris}}(\overline{R})\otimes_{S}\ms M\simeq \mathbb B_{\mathrm{cris}}(\overline{R})\otimes_{\Z_p}T,\]
	where the first isomorphism is induced by $\Phi_{\mf M}^{-1}$, since $E$ divides $t$ in $\Acris(\overline{R})[p^{-1}]$ and is therefore invertible in $\mathbb B_{\mathrm{cris}}(\overline{R})$.
	\subsection{The de Rham realization}
	Let $\MIC(X_\eta)$ denote the category of vector bundles with integrable connection on $X_\eta$. A \ti{filtered $F$-isocrystal} on $(X,M_X)$ is a pair $((\mc E_\Q,\vi_{\mc E_\Q}),(\mathbb E,\nabla_{\mathbb E},\Fil^\bullet\mathbb E))$ consisting of an $F$-isocrystal $(\mc E_\Q,\vi_{\mc E_\Q})$ and a triple $(\mathbb E,\nabla_{\mathbb E},\Fil^\bullet\mathbb E)$, where $(\mathbb E,\nabla_{\mathbb E})=\MIC(\mc E_\Q,\vi_{\mc E_\Q})$ and $\Fil^\bullet$ is a $\Z$-indexed decreasing, separated, and exhaustive filtration by $\mc O_{X_\eta}$-submodules of $\mathbb E$ with locally free graded pieces, satisfying \ti{Griffiths transversality} ($\nabla(\Fil^i\mathbb E)\subseteq\Fil^{i-1}\mathbb E\otimes_{\mc O_{X_\eta}}\w^1_{X_\eta/\Z_p}$). We denote the category of filtered vector bundles with integrable connection by $\MIC^{\operatorname{fil}}(X_\eta)$ and the category of filtered $F$-isocrystals by $\FilIsoc^{\vi}(X,M_X)$.
	
	Now we use the de Rham period sheaves $\mathbb B_{\mathrm{dR}}^+$, $\mathbb B_{\mathrm{dR}}$, $\mc O\mathbb B_{\mathrm{dR}}^+$, and $\mc O\mathbb B_{\mathrm{dR}}$ on $X_{\eta,\mathrm{pro\acute{e}t}}$ defined in \cite[Def. 6.1, 6.8]{scholze2013adic} (with the correction in \cite{scholze2016corrigendum}). Given $T\in\Rep_{\Z_p}(G_R)$, we set
	\begin{align*}
		D_{\mathrm{dR}}(T)&:=(\mc O\mathbb B_{\mathrm{dR}}(\overline{R})\otimes_{\Z_p}T)^{G_R}\\
		\nabla_{D_{\mathrm{dR}}(T)}&:=\nabla_{\mc O\mathbb B_{\mathrm{dR}}(\overline{R})}\otimes\id_T\\
		\Fil^\bullet D_{\mathrm{dR}}(T)&:=(\Fil^\bullet\mc O\mathbb B_{\mathrm{dR}}(\overline{R})\otimes_{\Z_p}T)^{G_R}.
	\end{align*}
	\begin{definition}\label{def:de-rham-realization}
		The triple $(D_{\mathrm{dR}}(T),\nabla_{D_{\mathrm{dR}}(T)},\Fil^\bullet D_{\mathrm{dR}}(T))\in\MIC^{\mathrm{fil}}(X_\eta)$ is the \ti{de Rham realization} of $T$, and we will often shorten this to $D_{\mathrm{dR}}(T)$ for simplicity. We say the representation $T$ is \ti{de Rham} if $\rank_{\Z_p}T = \rank_{R[p^{-1}]}D_{\mathrm{dR}}(T)$. An integer $i\in\Z$ is a \ti{Hodge--Tate weight} of $T$ if $\operatorname{gr}^{-i}D_{\mathrm{dR}}(T)\neq 0$. In particular, $\Q_p(1)$ has Hodge--Tate weight $1$, and twisting shifts weights by
		\[
		\operatorname{HT}(T(n))=\operatorname{HT}(T)+n.
		\]
		For integers $a\leq b$, we write $\Rep_{\Z_p,[a,b]}^{\mathrm{st}}(G_R)$ for the category of prismatic semistable $\Z_p$-representations whose Hodge--Tate weights lie in $[a,b]$. When $R=\mc O_L$ is a CDVR, prismatic semistability agrees with classical semistability by \cite[Thm. 4.1]{du2024log}.
		
		If $(\mc E_\Prism,\vi_{\mc E_\Prism})\in\Vect^{\mathrm{an},\vi}((X,M_X)_\Prism)$, then the tuple
		\[\mathbb D_{\mathrm{dR}}(\mc E_\Prism):=(D_{\mathrm{isoc}}(\mc E_\Prism),D_{\mathrm{dR}}(T_{\mathrm{et}}(\mc E_\Prism)))\]
		is the \ti{de Rham realization} of $\mc E_\Prism$.
	\end{definition}
	In the small affine case, the de Rham realization $\mathbb D_{\mathrm{dR}}(\mc E_\Prism)$ is a filtered $F$-isocrystal by \cite[Cor. 3.46]{du2024log}. The CDVR case is treated in the proof of Proposition \ref{prop:de-rham-nygaard-comparison}.
	\subsection{The Nygaard-filtered realization and Hodge--Tate weights}
	\label{subsec:nygaard-filtered-isocrystalline-realization}
	We define 
	\[
	D_{\mathrm{HT}}:\Vect^{\mathrm{an},\vi}((X,M_X)_\Prism)\xrightarrow{D_{\mathrm{isoc}}}\Vect^\vi_\Q((X_1,M_{X_1})_{\mathrm{CRIS}})
	\xrightarrow{\MIC}
	\MIC(X_\eta)
	\]
	where the second arrow is described in \cite[Rem. B.33]{du2024log}. For the remainder of this subsection, fix $(\mc E_\Prism,\vi_{\mc E_\Prism})
	\in\Vect^{\mathrm{an},\vi}((X,M_X)_\Prism)$, let $(\mf M,\vi_{\mf M},\eps)\in\DD_{\mf S}$ be the associated Breuil--Kisin module with descent datum, and $(\ms M,\vi_{\ms M},\eta)$ denote its base change along $\vi:\mf S\to S$. In the small affine case, its global sections are given by
	\[
	\Gamma(X_\eta,D_{\mathrm{HT}}(\mc E_\Prism))
	\simeq\mf M^*[p^{-1}]/E\mf M^*[p^{-1}]\simeq
	R[p^{-1}]\otimes_{q,S_R[p^{-1}]}\ms M[p^{-1}],
	\]
	where $q:S_R[p^{-1}]\to R[p^{-1}]$ maps $\gamma_i(E(u))$ to $0$ for all $i\geq 1$. In the CDVR case, the last term reads
	\[
	D_{\mathrm{HT}}(\mc E_\Prism)
	\simeq
	L\otimes_{q,S_L[p^{-1}]}\ms M[p^{-1}],
	\]
	where $q:S_L[p^{-1}]\to L$ has the same description. In both cases, the connection is obtained from $\nabla:\ms M\to\ms M\otimes_{S}\w^1_{(S,M_S)/\Z_p}$ by inverting $p$ and then pulling back along $q$. For every $i\in\Z$, define
	\[
	N^i\mf M^*
	:=
	\mf M^*[p^{-1}]\cap
	\Phi_{\mf M}^{-1}\bigl(E^i\mf M[p^{-1}]\bigr)
	\subseteq
	\mf M^*[p^{-1},E^{-1}],
	\]
	where $E^i\mf M[p^{-1}]$ is interpreted as a submodule of
	$\mf M[p^{-1},E^{-1}]$ when $i<0$. Define a decreasing filtration on $D_{\mathrm{HT}}(\mc E_\Prism)$ by
	\begin{equation}\label{eq:nygaard-filtration-general-prismatic}
		\Fil_N^iD_{\mathrm{HT}}(\mc E_\Prism)
		:=
		\operatorname{im}\left(
		N^i\mf M^*
		\longrightarrow
		\mf M^*[p^{-1}]/E\mf M^*[p^{-1}]
		\right).
	\end{equation}
	This construction is functorial in $\mc E_\Prism$, since a morphism of analytic prismatic $F$-crystals induces a morphism of Breuil--Kisin modules commuting with the linearized Frobenii and therefore preserving the submodules $N^i\mf M^*$. We set
	\[
	D_{\mathrm{Nyg}}(\mc E_\Prism)
	:=
	\bigl(D_{\mathrm{HT}}(\mc E_\Prism),\nabla,\Fil_N^\bullet\bigr)
	\in\MIC^{\operatorname{fil}}(X_\eta),
	\]
	and define the \ti{Nygaard-filtered crystalline realization} by
	\[
	\mathbb D_{\mathrm{Nyg}}(\mc E_\Prism)
	:=
	\left(
	D_{\mathrm{isoc}}(\mc E_\Prism),
	D_{\mathrm{Nyg}}(\mc E_\Prism)
	\right).
	\]
	The following proposition shows, in particular, that
	$\Fil_N^\bullet$ has locally free graded pieces and satisfies
	Griffiths transversality, so that this construction defines a
	functor
	\[
	\mathbb D_{\mathrm{Nyg}}:
	\Vect^{\mathrm{an},\vi}((X,M_X)_\Prism)
	\longrightarrow
	\FilIsoc^{\vi}(X,M_X).
	\]
	\begin{proposition}\label{prop:de-rham-nygaard-comparison}
		Let $
		(\mc E_\Prism,\vi_{\mc E_\Prism})
		\in\Vect^{\mathrm{an},\vi}((X,M_X)_\Prism)$.
		\begin{enumerate}[label=(\alph*),font=\upshape]
			\item
			There is a natural isomorphism
			\[
			\mathbb D_{\mathrm{Nyg}}(\mc E_\Prism)
			\xrightarrow{\sim}
			\mathbb D_{\mathrm{dR}}(\mc E_\Prism)
			\]
			of filtered $F$-isocrystals.
			\item Suppose that there are integers $a\leq b$ such
			that
			\begin{equation}\label{eq:frobenius-relative-position-a-b}
				E^b\mf M[p^{-1}]
				\subseteq
				\Phi_{\mf M}\bigl(\mf M^*[p^{-1}]\bigr)
				\subseteq
				E^a\mf M[p^{-1}]\quad\text{
					inside }\mf M[p^{-1},E^{-1}].
			\end{equation}
			Then
			\[
			\operatorname{gr}^i
			D_{\mathrm{dR}}\bigl(T_{\mathrm{et}}(\mc E_\Prism)\bigr)=0
			\quad\text{unless}\quad
			a\leq i\leq b.
			\]
			Equivalently, the Hodge--Tate weights of
			$T_{\mathrm{et}}(\mc E_\Prism)$ lie in $[-b,-a]$.
		\end{enumerate}
		
		In particular, if $\mc E_\Prism$ is effective of height at most
		$h$, then $T_{\mathrm{et}}(\mc E_\Prism)$ has Hodge--Tate weights in
		$[-h,0]$.
	\end{proposition}
	
	\begin{proof}
		First suppose that $(X,M_X)$ is small affine. Under the identification
		\[
		D_{\mathrm{HT}}(\mc E_\Prism)
		\simeq
		R[p^{-1}]\otimes_{\mf S_R[p^{-1}]}\mf M^*[p^{-1}],
		\]
		the filtration \eqref{eq:nygaard-filtration-general-prismatic}
		is precisely the Nygaard filtration of
		\cite[\textsection 6.4]{inoue2025log}. Thus
		\cite[Prop. 6.23]{inoue2025log} identifies
		$D_{\mathrm{Nyg}}(\mc E_\Prism)$ with the de Rham realization
		$D_{\mathrm{dR}}(T_{\mathrm{et}}(\mc E_\Prism))$ as filtered vector bundles
		with integrable connection. The $F$-isocrystal in both filtered
		$F$-isocrystals is $D_{\mathrm{isoc}}(\mc E_\Prism)$. This gives
		the asserted isomorphism of filtered $F$-isocrystals.
		
		Now suppose that $(X,M_X)$ is the log formal spectrum of a CDVR $\mc O_L$, and put $T:=T_{\mathrm{et}}(\mc E_\Prism)$. By \cite[Prop. 3.42]{du2024log}, $T$ and $D_{\mathrm{isoc}}(\mc E_\Prism)$ are associated. The proofs of \cite[Prop. 3.44(1), Prop. 3.45(1)]{du2024log} apply verbatim with the coordinates $X_1,\dots,X_b$, so $T$ is de Rham and there is a natural horizontal isomorphism $D_{\mathrm{HT}}(\mc E_\Prism)\simeq D_{\mathrm{dR}}(T)$. It remains to compare the filtrations. Let $k'$ be the perfection of the residue field of $\mc O_L$, let $\mc O_{L_0}\to W(k')$ be the Frobenius-compatible map lifting its inclusion, and set $L':=W(k')\otimes_{\mc O_{L_0}}L$. Then $L'$ is a complete discretely valued field with perfect residue field $k'$ and uniformizer $\pi_L$, and $\mf S_L\to\mf S_{L'}:=W(k')[[u]]$ is a flat map inducing a map of Breuil--Kisin log prisms. By flatness, the formation of $\Fil_N^\bullet$ commutes with base change along $\mf S_L\to\mf S_{L'}$. On the other hand, since $T$ is de Rham, there is a filtered isomorphism
		\[
		\mc O\mathbb B_{\mathrm{dR}}(\mc O_{\overline{L}})\otimes_LD_{\mathrm{dR}}(T)\simeq \mc O\mathbb B_{\mathrm{dR}}(\mc O_{\overline{L}})\otimes_{\Z_p}T.
		\]
		Base changing along $\mc O\mathbb B_{\mathrm{dR}}(\mc O_{\overline{L}})\to\mathbb B_{\mathrm{dR}}(\mc O_{\overline{L'}})$ and taking $G_{L'}$-invariants gives $L'\otimes_L\Fil^\bullet D_{\mathrm{dR}}(T)\simeq\Fil^\bullet D_{\mathrm{dR}}(T|_{G_{L'}})$. Over both $L$ and $L'$, the isomorphism $D_{\mathrm{HT}}(\mc E_\Prism)\simeq D_{\mathrm{dR}}(T)$ is the one induced by the evaluation of $D_{\mathrm{isoc}}(\mc E_\Prism)$ and its association with $T$, so it is compatible with base change along $L\to L'$. The small affine case over $\mc O_{L'}$ with $d=m=1$ therefore shows that the two filtrations agree after the faithfully flat base change $L\to L'$, so they agree. Griffiths transversality of $\Fil^\bullet D_{\mathrm{dR}}(T)$ follows from that of $\Fil^\bullet\mc O\mathbb B_{\mathrm{dR}}$.
		
		We prove the assertion concerning the range of the filtration.
		Suppose first that $i\leq a$. The right-hand inclusion in
		\eqref{eq:frobenius-relative-position-a-b} gives
		\[
		\Phi_{\mf M}\bigl(\mf M^*[p^{-1}]\bigr)
		\subseteq
		E^a\mf M[p^{-1}]
		\subseteq
		E^i\mf M[p^{-1}].
		\]
		Hence $
		N^i\mf M^*=\mf M^*[p^{-1}]$ and thus $\Fil_N^iD_{\mathrm{HT}}(\mc E_\Prism)=D_{\mathrm{HT}}(\mc E_\Prism)$. Now suppose that $i\geq b+1$. The left-hand inclusion in
		\eqref{eq:frobenius-relative-position-a-b} implies that
		\[
		\Psi_b:\mf M[p^{-1}]\longrightarrow\mf M^*[p^{-1}],
		\quad
		y\longmapsto
		\Phi_{\mf M}^{-1}(E^by),
		\]
		is well-defined, and satisfies $\Phi_{\mf M}\circ\Psi_b=E^b\id_{\mf M[p^{-1}]}$. If $x\in N^i\mf M^*$, write $\Phi_{\mf M}(x)=E^iy$ for some $y\in\mf M[p^{-1}]$. Then
		\[
		\Phi_{\mf M}(x)
		=
		E^{i-b}\Phi_{\mf M}\bigl(\Psi_b(y)\bigr)
		=
		\Phi_{\mf M}\bigl(E^{i-b}\Psi_b(y)\bigr).
		\]
		Since $\Phi_{\mf M}$ is an isomorphism after inverting $E$, it
		follows that $x=E^{i-b}\Psi_b(y)\in E\mf M^*[p^{-1}]$. Thus the image of $N^i\mf M^*$ vanishes in
		$\mf M^*[p^{-1}]/E\mf M^*[p^{-1}]$, and hence $
		\Fil_N^iD_{\mathrm{HT}}(\mc E_\Prism)=0$ for all $i\geq b+1$. We deduce that \[
		\operatorname{gr}^i_{\Fil_N}D_{\mathrm{HT}}(\mc E_\Prism)=0
		\quad \text{for $i\notin[a,b]$}.
		\]
		By the filtered comparison above, the same holds for
		$D_{\mathrm{dR}}(T_{\mathrm{et}}(\mc E_\Prism))$. Since our convention is
		that $j$ is a Hodge--Tate weight precisely when $\operatorname{gr}^{-j}D_{\mathrm{dR}}(T_{\mathrm{et}}(\mc E_\Prism))\neq0$, this is precisely the statement that the Hodge--Tate weights lie in $[-b,-a]$. In particular, that $\mc E_\Prism$ is effective of height at most $h$ means
		\[
		E^h\mf M
		\subseteq
		\Phi_{\mf M}(\mf M^*)
		\subseteq
		\mf M.
		\]
		Thus \eqref{eq:frobenius-relative-position-a-b} holds with
		$a=0$ and $b=h$, giving Hodge--Tate weights in $[-h,0]$.
	\end{proof}

	\section{Breuil--Kisin and Breuil modules}\label{sec:breuil-kisin-breuil-modules}
	We define purely algebraic categories of Breuil--Kisin and Breuil modules, describe their compatibilities with base change, and extend Kim's equivalence \cite[Prop. 6.3]{kim2015relative} over semistable base rings (Proposition \ref{prop:equivalence-of-cat-bk-and-b}). From here through Section~\ref{sec:functors-to-gal-reps}, we only assume that $0\leq h\leq p-2$, with no restriction on $e$.
	\subsection{Regular sequences and torsion-freeness}
	Let $R$ be a small affine with framing $\square:R^0\to R$, and $\mf S_R$ be the associated Breuil--Kisin prism. Let $\mc O_L$ be a CDVR, and $\mf S_L$ be the associated Breuil--Kisin prism.
	\begin{lemma}\label{lem:reg-sequence}  
		For any $i\geq 0$, the sequences $(p,E)$ and $(E,p)$ are regular in $\mf S_R^{(i)}$, $\mf S_{L}^{(i)}$, $\Ainf(\mc O_{\overline{L}})$, and $\Ainf(\overline{R})$.
	\end{lemma}
	\begin{proof}
		This is trivial in the CDVR case, so we first treat the small affine Breuil--Kisin ring. Begin with the basic ring
		\[\mf S_{R^0}:=W(k)\bra T_1,\dots,T_m,T_{m+1}^{\pm1},\dots,T_d^{\pm1 }\ket[[u]]/(T_1\cdots T_m-u).\]
		Clearly $p$ is a non-zero-divisor, and we have
		\[
		\mf S_{R^0}/p
		=
		\left(k[T_1,\dots,T_m,T_{m+1}^{\pm1},\dots,T_d^{\pm1}]\right)^{\wedge}_{(T_1\cdots T_m)},
		\]
		where the displayed ring is the $(T_1\cdots T_m)$-adic completion; equivalently, it retains the defining presentation with the formal variable $u$ and the relation $u=T_1\cdots T_m$.
		This is a flat $k[[u]]$-algebra; hence $u^e = E(u)\bmod{p}$ is a non-zero-divisor in $\mf S_{R^0}/p$. Since $p$ is in the Jacobson radical of $\mf S_{R^0}$, it follows that $(E,p)$ is also a regular sequence. The map $\mf S_{R^0}/p\to\mf S_R/p$ is $u$-completely \'{e}tale, and hence flat because $\mf S_{R^0}/p$ is Noetherian \cite[Tag 0912]{stacks-project}, so $\mf S_R/p$ is $E$-torsion-free. Note also that $\mf S_R$ is classically $p$-complete. That $p$ is a non-zero-divisor in $\mf S_R$ and in $\mf S_R/(E)\simeq R$ is now a consequence of the following lemma, applied to $\mf S_{R^0}\to\mf S_R$ and $R^0\to R$. The same argument applies to the self-products: their structure maps from $\mf S_R$ are $(p,E)$-completely flat, so regularity is preserved after reduction modulo either member of the sequence. The statement for the self-products follows as the maps $\mf S\to\mf S^{(i)}$ are faithfully flat (Proposition \ref{prop:bk-log-prims-basic-properties}(c)).
		
		Now let $\Ainf = \Ainf(\overline{R})$ or $\Ainf(\mc O_{\overline{L}})$. The element $p\in\Ainf$ is regular, as it is in the ring of Witt vectors of any perfect ring of characteristic $p>0$. Moreover, $E$ generates the kernel of Fontaine's $\theta$-map and is therefore a non-zero-divisor by \cite[Lem. 3.10]{bhatt2018integral}. The quotient $\Ainf/(E)$ is $\widehat{\overline R}$ or $\widehat{\mc O}_{\overline L}$, respectively, and both rings are $p$-torsion-free. Hence $(E,p)$ is a regular sequence. Since $\Ainf$ is $(p,E)$-complete, $(p,E)$ is also a regular sequence.
	\end{proof}
	\begin{lemma}\label{lem:tor-free-complete-flat}
		Let $A\to B$ be a ring map such that (1) $A$ is $f$-torsion-free, (2) $A/f^n\to B/f^n$ is flat for every $n\geq 1$, and (3) $B$ is $f$-adically separated. Then $B$ is $f$-torsion-free.
	\end{lemma}
	\begin{proof}
		Suppose $fb = 0$ for some $b\in B$. Since $A$ is $f$-torsion-free,
		\[0\to A/f^{n}\xrightarrow{f}A/f^{n+1}\to A/f\to 0\]
		is exact for any $n\geq 1$. Since $B/f^{n+1}$ is $A/f^{n+1}$-flat, so is the sequence
		\[0\to B/f^{n}\xrightarrow{f}B/f^{n+1}\to B/f\to 0.\]
		The class of $b$ in $B/f^{n}$ maps to $0$ in $B/f^{n+1}$, hence $b\in f^{n}B$. Hence $b\in f^nB$ for every $n$. Since $B$ is $f$-adically separated, we conclude that $b=0$.
	\end{proof}
	
	\subsection{Breuil--Kisin modules and torsion variants}\label{subsec:bk-mod-and-b-mod}
	Let $(A,(E),M_{\Spf A})$ be the Breuil--Kisin log prism of a small affine or CDVR, or one of the associated $\Ainf$-prisms, where $E$ also denotes the image of $E(u)$ in $\Ainf$. These are transversal with finite flat Frobenius. We write ${}'\Mod^{\vi}(A)$ for the category of finitely generated $A$-modules $\mf M$ equipped with a $\vi_A$-semilinear endomorphism $\vi_{\mf M}$. Put
	$\mf M^*:=A\otimes_{\vi,A}\mf M$ and let $\Phi_{\mf M}:=1\otimes\vi_{\mf M}:\mf M^*\longrightarrow\mf M$ denote the linearization of $\vi_{\mf M}$. Morphisms in ${}'\Mod^{\vi}(A)$ are $A$-linear maps commuting with Frobenius. We write ${}'\Mod^{\vi,h}(A)$ for the category of \ti{generalized Breuil--Kisin modules of height at most $h$}: its objects are those of ${}'\Mod^{\vi}(A)$ equipped with an $A$-linear map $\Psi_{\mf M}:\mf M\longrightarrow\mf M^*$
	such that $\Psi_{\mf M}\circ\Phi_{\mf M}=E^h\id_{\mf M^*}$ and $\Phi_{\mf M}\circ\Psi_{\mf M}=E^h\id_{\mf M}$. Morphisms are required to commute with both $\Phi$ and $\Psi$. When $\Phi_{\mf M}$ is injective, the map $\Psi_{\mf M}$ is uniquely determined by $\Phi_{\mf M}$, and the displayed condition is equivalent to $\operatorname{coker}(\Phi_{\mf M})$ being killed by $E^h$.
	
	We let $\Mod^{\vi,h,\mathrm{proj}}(A)$ be the full subcategory of ${}'\Mod^{\vi,h}(A)$ consisting of objects whose underlying $A$-module is finite projective. Following \cite[\textsection 1.1.8]{kisin2009moduli}, we define $\Mod^{\vi,h,\mathrm{tor}}(A)$ to be the smallest full extension-closed subcategory of ${}'\Mod^{\vi,h}(A)$ containing every object killed by $p$ whose underlying $A/(p)$-module is finite projective. Equivalently, an object belongs to $\Mod^{\vi,h,\mathrm{tor}}(A)$ if it admits a finite filtration by Breuil--Kisin submodules whose successive quotients are killed by $p$ and finite projective over $A/(p)$. We call the objects of these two subcategories \ti{projective} and \ti{torsion Breuil--Kisin modules}, respectively, and a sequence in either category short exact if it is short exact on the underlying $A$-modules.
	
	When $A=\mf S$, an object $\mf M\in{}'\Mod^{\vi,h}(\mf S)$ is called \ti{\'{e}tale} if the natural map $\mf M\to\mc O_{\mc E_R}\otimes_{\mf S}\mf M$ is injective. Since $E(u)$ is a unit in $\mc O_{\mc E_R}$, the map $\Phi_{\mf M}$ is then injective (cf. \cite[\S6]{li2023comparison}). We denote the full subcategory of \'{e}tale objects by $\Mod^{\vi,h}(\mf S)\subseteq{}'\Mod^{\vi,h}(\mf S)$. The projective and torsion categories just defined are full subcategories of $\Mod^{\vi,h}(\mf S)$: this is immediate for projective objects, while for torsion objects it follows by d\'{e}vissage from the regularity of $E$ on $\mf S/(p)$ in Lemma \ref{lem:reg-sequence}. Thus, throughout the paper, an undecorated Breuil--Kisin module of height at most $h$ means an object of $\Mod^{\vi,h}(\mf S)$.
	\begin{remark}\label{rem:vect-and-mod-notation}
		For a Breuil--Kisin log prism $(\mf S,(E),M_{\Spf\mf S})$, the projective objects in the notation of Section \ref{subsec:bk-mod-and-b-mod} are precisely the projective Breuil--Kisin modules of height at most $h$ over its underlying prism from Definition \ref{def:prismatic-f-crystals}, i.e.
		\[
		\Vect^{\vi,h}(\mf S,(E))
		=
		\Mod^{\vi,h,\mathrm{proj}}(\mf S).
		\]
		The notation $\Vect^{\vi,h}(\mf S,(E))$ was used in the definition of analytic prismatic $F$-crystals. We will exclusively use the $\Mod^{\vi,h,\mathrm{proj}}(\mf S)$ notation going forward.
	\end{remark}
	
	\subsection{From Breuil--Kisin modules to Breuil modules}\label{subsec:from-bk-to-breuil}
	Fix $(A,(E),M_{\Spf A})$ as above. Let $B=A\{\vi(E)/p\}^\wedge$ be the $p$-completed PD-envelope, with its log prism $(B,(p),M_{\Spf B})$, and let
	\[\vi:(A,(E),M_{\Spf A})\longrightarrow(B,(p),M_{\Spf B})\]
	be the Frobenius morphism of log prisms. Throughout this subsection, $\mf M$ denotes an object of $\Mod^{\vi,h,\mathrm{proj}}(A)$ or $\Mod^{\vi,h,\mathrm{tor}}(A)$.
	\begin{lemma}\label{lem:linearized-frobenius-after-base-change}
		Let $C$ be an $A$-algebra. Suppose either that $\mf M$ is projective and $E$ is a non-zero-divisor on $C$, or that $\mf M$ is torsion and $(p,E)$ is a regular sequence on $C$. Then
		\[
		\id_C\otimes\Phi_{\mf M}:C\otimes_A\mf M^*\longrightarrow C\otimes_A\mf M
		\]
		is injective. In particular, when $A=\mf S_R$, the extension of $\Phi_{\mf M}$ along $\mf S_R\to\Ainf(\overline{R})$ is injective for both projective and torsion $\mf M$.
	\end{lemma}
	\begin{proof}
		After tensoring the identity $\Psi_{\mf M}\circ\Phi_{\mf M}=E^h\id_{\mf M^*}$ with $C$, every element in the kernel of $C\otimes_A\Phi_{\mf M}$ is killed by $E^h$. If $\mf M$ is projective, then $C\otimes_A\mf M^*$ is finite projective over $C$ and hence $E$-torsion-free, proving the assertion.
		
		Suppose that $\mf M$ is torsion, and let
		\[\mf M^* = \mf M_0^*\supseteq\mf M_1^*\supseteq\cdots\supseteq\mf M_n^*\supseteq\mf M_{n+1}^* = 0\]
		be a filtration with $A/(p)$-projective quotients. Write $\mf M_{i,C}^*:=C\otimes_{A}\mf M_i^*$. We claim that we still have a filtration
		\[\mf M_C^* = \mf M_{0,C}^*\supseteq\mf M_{1,C}^*\supseteq\cdots\supseteq\mf M_{n,C}^*\supseteq\mf M_{n+1,C}^* = 0\]
		and that the successive quotients are $C/(p)$-projective. Indeed, each sequence
		\[0\to\mf M_{i+1}^*\to\mf M_i^*\to\mf M_i^*/\mf M_{i+1}^*\to 0\]
		is exact, and $\Tor_1^A(C,\mf M_i^*/\mf M_{i+1}^*) = 0$ for each $i$ because $C$ is $p$-torsion-free, and the corresponding successive quotients of $C\otimes_A\mf M^*$ are finite projective over $C/(p)$ and are therefore $E$-torsion-free (since $E$ is a non-zero-divisor on $C/(p)$). It follows by \ti{d\'{e}vissage} that $C\otimes_A\mf M^*$ is $E$-torsion-free, and the kernel again vanishes. The final assertion follows from Lemma \ref{lem:reg-sequence}.
	\end{proof}
	For $0\leq i\leq p-1$, define the \ti{Breuil--Kisin filtration} on $\mf M^*$ by
	\[\Fil^i\mf M^* = \{x\in\mf M^*\st \Phi_{\mf M}(x)\in E^i\mf M\}.\]
	The formula $a\otimes m\mapsto\vi_A(a)\otimes\vi_{\mf M}(m)$ defines a $\vi_A$-semilinear endomorphism $\vi_{\mf M^*}$ of $\mf M^*$. By \cite[\textsection 6.1]{li2023comparison},
	\[
	\vi_{\mf M^*}(\Fil^i\mf M^*)\subseteq
	\vi((a_0^{-1}E)^i)\mf M^*,
	\]
	where $a_0p=E(0)$. Thus we may define
	\[\vi_i:\Fil^i\mf M^*\to\mf M^*,\quad\vi_i(x):=\frac{\vi_{\mf M^*}(x)}{\vi((a_0^{-1}E)^i)}.\]
	The maps $\Phi_{\mf M}$ and multiplication by $E$ are injective by the preceding lemma applied with $C=A$ (using Lemma \ref{lem:reg-sequence}). Thus for $\bullet\in\{\mathrm{proj},\mathrm{tor}\}$ and an object $\mf M\in\Mod^{\vi,h,\bullet}$, 
	\[
	\Psi_{\mf M}:\mf M\xrightarrow{\sim}\Fil^h\mf M^*
	\]
	is an isomorphism. We define the divided Frobenius intrinsically by
	\[
	\vi_h\bigl(\Psi_{\mf M}(m)\bigr)
	:=\vi(a_0)^h(1\otimes m).
	\]
	This agrees with the preceding quotient formula whenever division is unique, since
	\[
	\vi_{\mf M^*}\bigl(\Psi_{\mf M}(m)\bigr)
	=\vi(E)^h(1\otimes m).
	\]
	We now recall the associated Breuil-module data. For $i\geq 0$, write $\Fil^iB$ for the $p$-completed divided power filtration on $B$. We have that $\vi(\Fil^iB)\subseteq p^iB$ for $0\leq i\leq p-1$, so we define the \ti{divided Frobenii} $\vi_i:\Fil^iB\to B$ via $\vi_i:=p^{-i}\vi$. We also set $c_1 = \vi(E)/p\in B^\times$.
	
	Let $'\Mod^{\vi,h}(B)$ denote the category whose objects are triples $(\ms M,\Fil^h\ms M,\vi_h)$ consisting of
	\begin{enumerate}
		\item a $B$-module $\ms M$,
		\item a $B$-submodule $\Fil^h\ms M\subseteq\ms M$ containing $\Fil^hB\cdot\ms M$,
		\item a $\vi$-semilinear map $\vi_h:\Fil^h\ms M\to\ms M$ such that for all $f\in\Fil^h B$ and $m\in\ms M$, we have
		\begin{equation}\label{eq:compatibility axiom}\vi_h(fm) = c_1^{-h}\vi_h(f)\vi_h(E^hm).\end{equation}
		\item $\vi_h(\Fil^h\ms M)$ generates $\ms M$ as a $B$-module.
	\end{enumerate}
	Morphisms in this category are maps on the underlying $B$-modules preserving the $\Fil^h$-submodules and commuting with $\vi_h$-maps. We often simplify notation by writing $\ms M$ to represent the triple $(\ms M,\Fil^h\ms M,\vi_h)$. We call a sequence $0\to\ms M'\to\ms M\to\ms M''\to 0$ short exact in this category if it is short exact as a sequence of $B$-modules and induces a short exact sequence on the $\Fil^h$-submodules as well.
	
	Let $\Mod^{\vi,h,\mathrm{proj}}(B)$ be the full subcategory of ${}'\Mod^{\vi,h}(B)$ consisting of objects for which $\ms M$ is finite projective over $B$ and the quotient $Q:=\ms M/\Fil^h\ms M$, viewed as an $A$-module through the untwisted structural map $A\to B$, is finitely presented and satisfies $\operatorname{pd}_A(Q)\leq1$. We define $\Mod^{\vi,h,\mathrm{tor}}(B)$ to be the smallest full extension-closed subcategory containing every object killed by $p$ whose underlying $B/(p)$-module is finite projective. Equivalently, its objects admit a finite filtration by Breuil submodules whose successive quotients are killed by $p$ and finite projective over $B/(p)$. We call these the projective and torsion Breuil modules over $B$.
	
	We now define the Breuil-module construction. For $\mf M\in\Mod^{\vi,h,\bullet}(A)$, where $\bullet\in\{\mathrm{proj},\mathrm{tor}\}$, set $\ms M:=B\otimes_{\vi,A}\mf M$,
	\[\Fil^h\ms M:=\{x\in\ms M\st (1\otimes\Phi_{\mf M})(x)\in\Fil^hB\otimes_{A}\mf M\}\]
	and define $\vi_h:\Fil^h\ms M\to\ms M$ as the composite
	\[\Fil^h\ms M\xrightarrow{1\otimes\Phi_{\mf M}}\Fil^hB\otimes_{A}\mf M\xrightarrow{\vi_{B,h}\otimes 1}B\otimes_{\vi,A}\mf M = \ms M.\]
	We call $(\ms M,\Fil^h\ms M,\vi_h)$ the \ti{Breuil-module data associated to $\mf M$}. We will often denote the resulting triple simply by $\ms M$.
	\begin{lemma}\label{lem:im-of-phi-h-generates}
		For $\bullet\in\{\mathrm{proj},\mathrm{tor}\}$, the construction above defines an exact functor
		\[
		\Mod^{\vi,h,\bullet}(A)
		\longrightarrow
		\Mod^{\vi,h,\bullet}(B).
		\]
		In particular, the construction commutes with reduction modulo $p^n$ on projective objects.
	\end{lemma}
	\begin{proof}
		For projective objects, this is \cite[Prop. 2.1.2]{caruso2009quasi}, which in turn relies on \cite[Prop. 1.1.11]{kisin2009moduli}; the required finite projective resolution of the filtered quotient is verified directly in Lemma \ref{lem:projective-quotient} below. We explain the extension to torsion objects. First suppose that $\mf M$ is killed by $p$ and finite projective over $A/(p)$. Zariski locally on $\Spec(A/(p))$, the module $\mf M$ is free, and the proof of \cite[Prop. 1.1.11]{kisin2009moduli} adapted to height $h$ (cf. \cite[Prop. 6.12]{li2023comparison}) shows that the associated Breuil module is finite projective over $B/(p)$.
		
		Let $0\to\mf M_1\to\mf M_2\to\mf M_3\to0$ be a short exact sequence in which $\mf M_3$ is obtained by successive extensions of such $p$-torsion projective objects. The ring $B$ is $p$-torsion-free, so $\Tor_1^{A}(B,\mf P)=0$ for every $A/(p)$-projective module $\mf P$, where $B$ is regarded as an $A$-module through Frobenius. By d\'{e}vissage the same vanishing holds with $\mf P$ replaced by $\mf M_3$, so the associated sequence of underlying $B$-modules is exact. The filtration-lifting argument in the proof of \cite[Prop. 1.1.11]{kisin2009moduli} then shows that the sequence of $\Fil^h$-submodules is exact as well. Induction on the lengths of the defining filtrations proves exactness on $\Mod^{\vi,h,\mathrm{tor}}(A)$ and shows that its image lies in $\Mod^{\vi,h,\mathrm{tor}}(B)$. The final assertion follows immediately from the construction.
	\end{proof}
	\begin{remark}\label{rem:divided-frob-factor}
		The divided Frobenii $\vi_{h,\mf M}$ and $\vi_{h,\ms M}$ differ by an $S$-unit on the image of $\Fil^h\mf M^*$. Here, we use the natural map $\Fil^h\mf M^*\to\Fil^h\ms M$, which is injective if $\mf M$ is projective, but not in general if $\mf M$ is torsion, as $E^p=p!\gamma_p(E)$ vanishes in $S/p$. By definition of the divided Frobenius (see Section~\ref{subsec:from-bk-to-breuil}), for $x=\Psi_{\mf M}(m)$ we have 
		\[\vi_{h,\mf M}(x) = \vi(a_0)^h(1\otimes m)\]
		while 
		\[\vi_{h,\ms M}(x) = \vi_h(E^h)\otimes m = c_1^h(1\otimes m).\]
		Setting $c:=c_1/\vi(a_0)$, we deduce that $\vi_{h,\ms M}(x) = c^h\vi_{h,\mf M}(x)$. 
	\end{remark}
	\subsection{Filtrations, base change, and resolutions of filtered quotients}
	\begin{lemma}\label{lem:kisin-fil-flat-base-change}
		Let $A\to A'$ be a flat, Frobenius-compatible morphism of Breuil--Kisin rings in the small affine or CDVR case, and let $B\to B'$ be the induced morphism of their Breuil rings. Assume that $B'\simeq A'\widehat\otimes_A B$ via the untwisted structural maps and that $B\to B'$ is $p$-completely flat, as for the Shilov maps of Lemma \ref{lem:breuil-shilov-base-change}. Let $\mf M\in\Mod^{\vi,h,\bullet}(A)$, where $\bullet\in\{\mathrm{proj},\mathrm{tor}\}$, put $\mf M':=A'\otimes_A\mf M$, and let $\ms M$ and $\ms M'$ denote the associated Breuil-module data. For every $0\leq i\leq p-1$, the following hold:
		\begin{enumerate}[label=(\alph*),font=\upshape]
			\item $\Fil^i((\mf M')^*) = A'\otimes_{A}\Fil^i\mf M^*$;
			\item Let $\Fil^i\ms M:=\{x\in\ms M\st(1\otimes\Phi_{\mf M})(x)\in\Fil^iB\otimes_A\mf M\}$ denote the Nygaard filtration, and let $F^i\ms M$ be the submodule
			\[
			F^i\ms M
			:=
			\operatorname{im}\bigl(B\otimes_A\Fil^i\mf M^*\longrightarrow\ms M\bigr)
			+\Fil^pB\cdot\ms M,
			\]
			where the displayed map is induced by $\Fil^i\mf M^*\hookrightarrow\mf M^*$ and the canonical identification $B\otimes_A\mf M^*\simeq\ms M$. Then
			\[
			F^i\ms M = \Fil^i\ms M
			\]
			and $\Fil^i\ms M$ is $p$-adically complete. If $\mf M$ is projective, it is moreover $p$-saturated in $\ms M$. Under the canonical identification $\ms M'=B'\otimes_B\ms M$, one has
			\[
			B'\widehat\otimes_B\Fil^i\ms M
			\xrightarrow{\sim}\Fil^i\ms M'.
			\]
			In the torsion case the completed tensor product agrees with the ordinary tensor product.
		\end{enumerate}
	\end{lemma}
	
	\begin{proof}
		(a) The filtration on $\mf M^*$ fits into an exact sequence
		\[
		0\to\Fil^i\mf M^*\to\mf M^*\to\mf M/E^i\mf M.
		\]
		Tensoring along $A\to A'$, we obtain the exact sequence
		\[
		0\to A'\otimes_{A}\Fil^i\mf M^*\to(\mf M')^*\to A'\otimes_{A}(\mf M/E^i\mf M)
		\]
		and the last term is $\mf M'/E^i\mf M'$, again by flatness of $A\to A'$. This argument applies in both the projective and torsion cases.
		
		(b) That $F^i\ms M\subseteq\Fil^i\ms M$ is clear. Now fix $m\in\Fil^i\ms M$. Using $B=A+\Fil^pB$, choose $m'\in\mf M^*$ and $m''\in\Fil^pB\otimes_A\mf M^*$ whose images in $\ms M$ sum to $m$. By definition, $(1\otimes\Phi_{\mf M})(m)$ lies in the image of $\Fil^iB\otimes_A\mf M$, and the same is true of $(1\otimes\Phi_{\mf M})(m'')$ because $i\leq p-1$. It follows that the image of $\Phi_{\mf M}(m')$ vanishes in
		\[
		(B/\Fil^iB)\otimes_A\mf M
		\simeq
		(A/E^iA)\otimes_A\mf M
		\simeq
		\mf M/E^i\mf M.
		\]
		Thus $m'\in\Fil^i\mf M^*$, and hence
		\[m\in\operatorname{im}\bigl(B\otimes_A\Fil^i\mf M^*\to\ms M\bigr)+\Fil^pB\cdot\ms M=F^i\ms M.\]
		Put $Q_i=\ms M/\Fil^i\ms M$ and set $\ms M^\vi := B\otimes_A\mf M$. Note that $\Fil^i\ms M$ is the kernel of 
		\[1\otimes\Phi_{\mf M}:\ms M\to \ms M^\vi/\operatorname{im}(\Fil^iB\otimes_A\mf M),\]
		and since $B/\Fil^iB=A/E^i$, the target is isomorphic to $\mf M/E^i\mf M$. Hence \begin{equation}\label{eq:breuil-quotient-kisin-im}
			Q_i=\operatorname{im}\bigl(\mf M^*\xrightarrow{\Phi_{\mf M}}\mf M/E^i\mf M\bigr).
		\end{equation}
		Suppose first that $\mf M$ is projective. Then $Q_i$ is finite over the Noetherian $p$-complete ring $A$, and is therefore $p$-complete. It is also $p$-torsion-free because $\mf M/E^i\mf M$ is. We deduce that $\Fil^i\ms M$ is closed in $\ms M$ and
		$\Fil^i\ms M\cap p^n\ms M=p^n\Fil^i\ms M$ for every $n$, establishing its completeness and $p$-saturation. Reducing $0\to\Fil^i\ms M\to\ms M\to Q_i\to0$ modulo $p^n$, tensoring with the flat $B/p^n$-algebra $B'/p^n$, and taking inverse limits gives an exact sequence
		\[
		0\to B'\widehat\otimes_B\Fil^i\ms M
		\to\ms M'\to B'\widehat{\otimes}_BQ_i\to0
		\]
		because the transition maps on the left are surjective. Lemma \ref{lem:breuil-shilov-base-change} gives $B'\widehat{\otimes}_BQ_i\simeq A'\otimes_A Q_i$, and flat base change along $A\to A'$ applied to \eqref{eq:breuil-quotient-kisin-im} identifies $A'\otimes_AQ_i$ with $\ms M'/\Fil^i\ms M'$. Thus
		\[B'\widehat\otimes_B\Fil^i\ms M
		\xrightarrow{\sim}\Fil^i\ms M'.\]
		
		Now suppose that $\mf M$ is torsion, and choose $n\geq1$ such that $p^n\mf M=0$. Since $B\to B'$ is $p$-completely flat, $B'/p^n$ is flat over $B/p^n$. Tensoring the exact sequence
		\[
		0\to\Fil^i\ms M\to\ms M\to Q_i\to0
		\]
		with $B'/p^n$ therefore gives an exact sequence
		\[
		0\to B'\otimes_B\Fil^i\ms M
		\to\ms M'\to B'\otimes_BQ_i\to0.
		\]
		Thus the same argument as above gives
		\[
		B'\widehat\otimes_B\Fil^i\ms M
		\xrightarrow{\sim}\Fil^i\ms M',
		\]
		which finishes the proof.
	\end{proof}
	\begin{lemma}\label{lem:projective-quotient}
		Let $\mf M\in\Mod^{\vi,h,\mathrm{proj}}(A)$, and let $(\ms M,\Fil^h\ms M,\vi_h)$ be its associated Breuil-module data over $B$. There is a natural isomorphism
		\[
		\ms M/\Fil^h\ms M
		\simeq\Phi_{\mf M}(\mf M^*)/E^h\mf M
		\simeq\operatorname{coker}(\Psi_{\mf M}:\mf M\to\mf M^*).
		\]
		In particular, $\ms M/\Fil^h\ms M$ has a resolution of length at most one by finite projective $A$-modules, and the Breuil-module data is an object of $\Mod^{\vi,h,\mathrm{proj}}(B)$.
	\end{lemma}
	\begin{proof}
		The identification $B/\Fil^hB\simeq A/(E^h)$ and the defining preimage formula for $\Fil^h\ms M$ identify $\ms M/\Fil^h\ms M$ with the image of
		\[
		\mf M^*/E^h\mf M^*\longrightarrow\mf M/E^h\mf M.
		\]
		Since $E^h\mf M\subseteq\Phi_{\mf M}(\mf M^*)$, this image is $\Phi_{\mf M}(\mf M^*)/E^h\mf M$. The identity $\Phi_{\mf M}\Psi_{\mf M}=E^h\operatorname{id}_{\mf M}$ now gives the exact sequence
		\[
		0\longrightarrow\mf M\xrightarrow{\Psi_{\mf M}}\mf M^*\longrightarrow \ms M/\Fil^h\ms M\longrightarrow0.
		\]
		Both terms on the left are finite projective over $A$, proving the assertion. Equivalently, one can use the concrete resolution $0\to E^h\mf M\to\Phi_{\mf M}(\mf M^*)\to \ms M/\Fil^h\ms M\to0$.
	\end{proof}
	\begin{lemma}\label{lem:quotient-pd-tor}
		Let $Q$ be a finitely presented $A$-module annihilated by $E^h$ with $\operatorname{pd}_A(Q)\leq1$. If $C$ is an $A$-algebra on which $E$ is a non-zero-divisor, then
		\[
		\Tor_i^A(C,Q)=0\quad\text{for }i>0.
		\]
		If, in addition, $C$ is $p$-adically complete and $(p,E)$ is a regular sequence on $C$, then $C\otimes_AQ$ is $p$-torsion-free and $p$-adically complete.
	\end{lemma}
	\begin{proof}
		Choose a finite projective resolution $0\to P_1\xrightarrow{d}P_0\to Q\to0$. Since $E^hQ=0$, there is a map $s:P_0\to P_1$ with $ds=E^h\operatorname{id}_{P_0}$; injectivity of $d$ also gives $sd=E^h\operatorname{id}_{P_1}$. Thus, $1\otimes d$ is injective after any base change on which $E$ is regular. The base-changed resolution proves the Tor vanishing.
		
		Under the additional hypotheses, $E$ is regular on $C/p^n$ for every $n\geq1$. Thus the resolution remains exact modulo $p^n$. For $n=1$ this shows that $C\otimes_AQ$ is $p$-torsion-free. Taking inverse limits of the exact sequences modulo $p^n$ recovers the original cokernel: the modules $C\otimes_AP_i$ are $p$-complete, and the transition maps on $(C\otimes_AP_1)/p^n$ are surjective. Hence $C\otimes_AQ$ is $p$-complete as well.
	\end{proof}
	\begin{lemma}\label{lem:completed-filtered-base-change}
		Let $A\to A'$ and $B\to B'$ be as in Lemma \ref{lem:kisin-fil-flat-base-change}, and let $\ms M\in\Mod^{\vi,h,\mathrm{proj}}(B)$. Put $Q=\ms M/\Fil^h\ms M$. Then $\Fil^h\ms M$ is $p$-adically complete and $p$-saturated in $\ms M$, and there is a natural exact sequence
		\[
		0\to B'\widehat\otimes_B\Fil^h\ms M
		\to B'\otimes_B\ms M
		\to A'\otimes_AQ\to0.
		\]
		In particular, the completed tensor product on the left identifies with the $p$-adic closure of the image of $B'\otimes_B\Fil^h\ms M$ in $B'\otimes_B\ms M$.
	\end{lemma}
	\begin{proof}
		By Lemma \ref{lem:quotient-pd-tor}, applied with $C=A$ and $C=A'$, both $Q$ and $A'\otimes_AQ$ are $p$-torsion-free and $p$-complete. Hence the quotient sequence for $\ms M$ is exact modulo every $p^n$, and $\Fil^h\ms M$ is closed and $p$-saturated, therefore $p$-complete. Moreover,
		\[
		B'\widehat\otimes_BQ
		\simeq A'\widehat\otimes_AQ
		=A'\otimes_AQ.
		\]
		Reducing the quotient sequence mod $p^n$, tensoring with $B'/p^n$, and taking inverse limits now proves the claimed exact sequence, as in Lemma \ref{lem:kisin-fil-flat-base-change}. Since its quotient is $p$-torsion-free, the topology on the kernel is its intrinsic $p$-adic topology. The ordinary tensor product is dense in its completion, giving the final assertion.
	\end{proof}
	\begin{remark}\label{rem:quotient-pd-classical}
		Set $Q = \ms M/\Fil^h\ms M$. For a projective Breuil module, $E^hQ=0$ because $E^h\ms M\subseteq\Fil^h\ms M$. Lemma \ref{lem:quotient-pd-tor}, applied with $C=A$, shows that $Q$ is $p$-torsion-free. If $h=1$ and both $A$ and $A/(E)$ are regular, the condition $\operatorname{pd}_A(Q)\leq1$ is equivalent to finite projectivity over $A/(E)$, by the Auslander--Buchsbaum formula applied locally. Thus it recovers the quotient condition of \cite[Def. 3.2.3(2)]{kim2015relative} in weight one.
		
		In the CDVR case, $A=\mf S_L$ is a regular local ring of dimension two. For any finite $A/(E^h)$-module $Q$, $p$-torsion-freeness implies $\operatorname{depth}_A(Q)\geq1$ when $Q\neq0$, and hence $\operatorname{pd}_A(Q)\leq1$ by Auslander--Buchsbaum. Therefore, in this case our quotient condition is equivalent to the usual $p$-torsion-freeness condition, for every allowed $h$. Of course when $Q = 0$ there is nothing to say. 
	\end{remark}
	\subsection{Equivalence of categories between Breuil--Kisin and Breuil modules}\label{subsec:equivalence-of-categories}
	
	In this subsection, we compare the projective categories $\Mod^{\vi,h,\mathrm{proj}}(\mf S_R)$ and $\Mod^{\vi,h,\mathrm{proj}}(S_R)$. We adapt \cite[Prop. 6.3]{kim2015relative} to semistable base rings and height $h\leq p-2$. Kim discusses the higher-weight extension in \cite[Rem. 6.4.8]{kim2015relative}. Some work is needed to accomplish the claim there, however, as we only assume $\operatorname{pd}_{\mf S_R}(\ms M/\Fil^h\ms M)\leq 1$, and not any direct projectivity of this quotient. As such, the map $B:\ms M\to\Fil^1\ms M$ of \cite[Lem. 6.4.2]{kim2015relative} cannot be constructed in the same way, as the analogous ``Hodge filtration'' does not split in the higher-weight case. A weaker variant of \cite[Lem. 6.4.2]{kim2015relative} does hold, and our proof of the equivalence uses a similar successive-approximation argument as \cite[Lem. 6.4.3]{kim2015relative}. 
	\begin{proposition}\label{prop:equivalence-of-cat-bk-and-b}
		The construction of Section~\ref{subsec:from-bk-to-breuil} defines an equivalence of categories
		\[
		\Mod^{\vi,h,\mathrm{proj}}(\mf S_R)
		\xrightarrow{\ \sim\ }
		\Mod^{\vi,h,\mathrm{proj}}(S_R).
		\]
	\end{proposition}
	The same statement holds for a CDVR $\mc O_L$: full faithfulness is \cite[Thm. 5.1.3(1)]{gao2020integral}, and the proof of essential surjectivity below applies verbatim.
	\begin{lemma}\label{lem:intersection-shilov}
		Let \begin{align*}
			&\mf M\in\Mod^{\vi,h,\mathrm{proj}}(\mf S_R);\\
			&\mf M_j = \mf S_{L_j}\otimes_{\mf S_R}\mf M\in\Mod^{\vi,h,\mathrm{proj}}(\mf S_{L_j}),\;\;j=1,\dots,m;\\
			&\ms M = S_R\otimes_{\vi,\mf S_R}\mf M\in\Mod^{\vi,h,\mathrm{proj}}(S_R);\\
			&\ms M_j = S_{L_j}\otimes_{\vi,\mf S_{L_j}}\mf M_j\in\Mod^{\vi,h,\mathrm{proj}}(S_{L_j}),\;\;j=1,\dots,m.
		\end{align*}
		We have
		\[\mf M^* = \bigcap_{j=1}^m(\mf M_j^*\cap\ms M),\quad\text{and}\quad\Fil^h\mf M^* = \bigcap_{j=1}^m(\Fil^h\mf M_j^*\cap\ms M).\]
	\end{lemma}
	\begin{proof}
		Since $\mf M^*_j = \mf S_{L_j}\otimes_{\vi,\mf S_R}\mf M$ and $\ms M = S_R\otimes_{\vi,\mf S_R}\mf M$, the first identity follows at once from Lemma
		\ref{lem:breuil-ring-intersect-shilov-bk}. For the second, note that since $\Fil^h\mf M^*$ is projective and $\Fil^h\mf M_j^*\simeq\mf S_{L_j}\otimes_{\mf S_R}\Fil^h\mf M^*$ by Lemma \ref{lem:kisin-fil-flat-base-change}, we have
		\[\Fil^h\mf M^* = \bigcap_{j=1}^m\bigl(\Fil^h\mf M_j^*\cap (S_R\otimes_{\mf S_R}\Fil^h\mf M^*)\bigr).\]
		For the reverse inclusion, take $x\in\bigcap_{j=1}^m(\Fil^h\mf M_j^*\cap\ms M)$. In particular, $x\in\bigcap_{j=1}^m(\mf M_j^*\cap\ms M) = \mf M^*$, so $y=\Phi_{\mf M}(x)\in\mf M$, and the image $x_j$ of $x$ in $\mf M_j^*$ lies in each $\Fil^h\mf M_j^*$, hence $y_j:=\Phi_{\mf M_j}(x_j)\in E^h\mf M_j$ for each $j$. Set $z:=E^{-h}y\in\mc O_{\mc E_R}\otimes_{\mf S_R}\mf M$. By what we just observed, the images $z_j = E^{-h}y_j$ still belong to $\mf M_j$ for every $j$. Applying Lemma \ref{lem:kisin-module-purity}, we deduce that $z\in\mf M$, hence $y = E^hz\in E^h\mf M$, and thus $x\in\Fil^h\mf M^*$ as needed. 
	\end{proof}
	\begin{lemma}[cf. {\cite[Lem. 6.2]{kim2015relative}}]
		The functor
		\[
		\Mod^{\vi,h,\mathrm{proj}}(\mf S_R)
		\longrightarrow
		\Mod^{\vi,h,\mathrm{proj}}(S_R)
		\]
		is fully faithful.
	\end{lemma}
	\begin{proof}
		Let $\mf M_1,\mf M_2\in\Mod^{\vi,h,\mathrm{proj}}(\mf S_R)$, put $\ms M_i=S_R\otimes_{\vi,\mf S_R}\mf M_i$, and let $f:\ms M_1\to\ms M_2$ be a morphism of Breuil modules. By \cite[Thm. 5.1.3(1)]{gao2020integral},\footnote{Gao assumes $h\geq1$, but this is not necessary, e.g. by regarding objects of height $0$ as objects of height at most $1$.} its base change along each Shilov point preserves the $\mf M_{i,j}^*$, the $\Fil^h$-submodules, and the divided Frobenii. Thus by Lemma \ref{lem:intersection-shilov} we obtain the map $g^*:\mf M_1^*\to\mf M_2^*$ by restricting $f$ to $\mf M_1^*$. Now let $x\in\Fil^h\mf M_1^*$. For every $j$, the base change $f_j$ of $f$ is a morphism of Breuil modules and therefore carries the image of $x$ into $\Fil^h\mf M_{2,j}^*$. Since $f(x)\in\ms M_2$, the second intersection identity in Lemma \ref{lem:intersection-shilov} gives
		\[
		g^*(x)=f(x)\in \bigcap_{j=1}^m\bigl(\Fil^h\mf M_{2,j}^*\cap\ms M_2\bigr)=\Fil^h\mf M_2^*.
		\]
		Thus $g^*$ restricts to a map $\Fil^h\mf M_1^*\to\Fil^h\mf M_2^*$. Define
		\[
		g:=\Psi_{\mf M_2}^{-1}\circ(g^*|_{\Fil^h\mf M_1^*})\circ\Psi_{\mf M_1}:\mf M_1\longrightarrow\mf M_2.
		\]
		The identity $\vi_h\Psi_{\mf M_i}(m)=\vi(a_0)^h(1\otimes m)$ gives $1\otimes g=g^*$. Applying $\Phi_{\mf M_2}$ to $g^*\Psi_{\mf M_1}=\Psi_{\mf M_2}g$ and using $\Psi_{\mf M_1}\Phi_{\mf M_1}=E^h$ shows, by $E$-torsion-freeness, that $\Phi_{\mf M_2}(1\otimes g)=g\Phi_{\mf M_1}$. Thus $g$ is a morphism of Breuil--Kisin modules of height $h$ inducing $f$. The displayed formula also proves uniqueness.
	\end{proof}
	
	\begin{lemma}\label{lem:breuil-auxiliary-injection}
		Let $\mf S=\mf S_R$, $S=S_R$, and $\ms M\in\Mod^{\vi,h,\mathrm{proj}}(S)$, where $0\leq h\leq p-2$. There is a finite projective $\mf S$-module $\mf N$ with an identification $S\otimes_{\mf S}\mf N\simeq\ms M$. For any such choice, put
		\[
		\mf M=\ker\bigl(\mf N\longrightarrow\ms M/\Fil^h\ms M\bigr).
		\]
		Then $\mf N\to\ms M/\Fil^h\ms M$ is surjective, $\mf M$ is finite projective over $\mf S$, and $E^h\mf N\subseteq\mf M\subseteq\mf N$. The natural map $S\otimes_{\mf S}\mf M\to\ms M$ is injective,
		\[
		E^h\ms M\subseteq S\otimes_{\mf S}\mf M\subseteq\Fil^h\ms M,
		\quad\text{and}\quad
		\Fil^h\ms M=S\otimes_{\mf S}\mf M+\Fil^pS\cdot\ms M.
		\]
		Moreover, the map
		\[
		\lambda_0:S\otimes_{\vi,\mf S}\mf M\xrightarrow{\sim}\ms M,
		\quad f\otimes m\longmapsto c_1^{-h}f \vi_{h,\ms M}(1\otimes m),
		\]
		is an isomorphism.
	\end{lemma}
	
	\begin{proof}
		Lift the finite projective $\mf S/(E)$-module $\ms M/\Fil^1S\cdot\ms M$ to the $E$-adically complete ring $\mf S$. Since $\Fil^1S$ is contained in the Jacobson radical of $S$, lifting the resulting isomorphism modulo $\Fil^1S$ gives $S\otimes_{\mf S}\mf N\simeq\ms M$. This is precisely the argument of \cite[Lem. 6.4.1]{kim2015relative}.
		
		The map $\mf N\to\ms M/\Fil^h\ms M$ factors as 
		\[\mf N\to S\otimes_{\mf S}\mf N\to (S/\Fil^hS)\otimes_{\mf S}\mf N\simeq \ms M/\Fil^hS\ms M\to\ms M/\Fil^h\ms M.\]
		The composition of the first two maps identifies with the quotient $\mf N\to\mf N/E^h\mf N$, whence $\mf N\to\ms M/\Fil^h\ms M$ is surjective. Since $\ms M/\Fil^h\ms M$ is finitely presented with $\operatorname{pd}_{\mf S}(\ms M/\Fil^h\ms M)\leq1$, the kernel $\mf M$ is finite projective. Clearly $E^h\mf N\subseteq\mf M$. The inclusion $\iota:\mf M\to\mf N$ and the map $\varsigma:\mf N\to\mf M$ given by multiplication by $E^h$ satisfy $\varsigma\iota=E^h$ and $\iota\varsigma=E^h$. Since $E$ is regular on $S$ and $\mf M$ is projective, these identities imply that $S\otimes_{\mf S}\mf M\to S\otimes_{\mf S}\mf N$ is injective as well as the asserted containment of $E^h\ms M$.
		
		Since $E^h\mf N\subseteq\mf M$, the sequence
		$0\to\mf M/E^h\mf N\to\mf N/E^h\mf N\to\ms M/\Fil^h\ms M\to0$ is exact and
		maps isomorphically to
		$0\to\Fil^h\ms M/\Fil^hS\ms M\to\ms M/\Fil^hS\ms M\to\ms M/\Fil^h\ms M\to0$. In particular, we have that $\Fil^h\ms M=(S\otimes_{\mf S}\mf M)+\Fil^hS\cdot\ms M$. Since $\Fil^hS=E^hS+\Fil^pS$, this yields the stated filtration formula. The scalar divided Frobenius satisfies $\vi_{S,h}(\Fil^pS)\subseteq pS$, so the compatibility axiom \eqref{eq:compatibility axiom} for $\vi_{h,\ms M}$ gives $\vi_{h,\ms M}(\Fil^pS\cdot\ms M)\subseteq p\ms M$. Combined with the hypothesis that $\vi_h(\Fil^h\ms M)$ generates $\ms M$, Nakayama's lemma implies the surjectivity of $\lambda_0$. Since $E^h\mf N\subseteq\mf M\subseteq\mf N$, $\mf M$ and $\mf N$ have the same rank, so $\lambda_0$ is a surjection of projective modules of the same rank, and is therefore an isomorphism. 
	\end{proof}
	To prove Proposition \ref{prop:equivalence-of-cat-bk-and-b}, we set up some notation used for the successive approximation. Put \[
	J_n=p^n\Fil^{p+n}S,\quad \ell_n:=p-1-h+n-\left\lfloor\frac{n}{p-1}\right\rfloor,\quad\text{and}\quad\mu_n=n+\ell_n.\]
	Then $\ell_n\geq1$, the sequence $\mu_n$ is strictly increasing,
	\begin{equation}\label{eq:essential-surjectivity-estimates}
		\vi_{h,\ms M}(J_n\ms M)\subseteq p^{\mu_n}\ms M,\quad\text{and}\quad
		p^{\mu_n}S\subseteq\mf S+J_{n+1}.
	\end{equation}
	When $h=1$, the first inclusion is proved in \cite[Claim 6.4.5]{kim2015relative} and the second shortly afterward. The argument is essentially the same for $h\leq p-2$.
	\begin{proof}[Proof of Proposition \ref{prop:equivalence-of-cat-bk-and-b}]
		Full faithfulness was proved above. For essential surjectivity, write $\mf S=\mf S_R$ and $S=S_R$. Choose $\mf N$ and $\mf M$ as in Lemma \ref{lem:breuil-auxiliary-injection}, and let $\beta_0:\mf M\to\Fil^h\ms M$ be the inclusion. We adapt the successive-approximation argument of \cite[Lem. 6.4.3]{kim2015relative}, keeping the projective module $\mf M$ fixed and varying its map into $\Fil^h\ms M$.
		
		We inductively construct $\mf S$-linear maps $\beta_n:\mf M\to\Fil^h\ms M$ whose normalized Frobenius linearizations
		\[
		\lambda_n:S\otimes_{\vi,\mf S}\mf M\longrightarrow\ms M,
		\quad s\otimes m\longmapsto s c_1^{-h}\vi_{h,\ms M}(\beta_n(m)),
		\]
		are isomorphisms. Write $\mf L_n=\lambda_n(\mf M^*)\subseteq\ms M$.  We further require that
		\begin{equation}\label{eq:essential-surjectivity-induction}
			\beta_{n+1}(\mf M)\subseteq\mf L_n,
			\quad\text{and}\quad
			(\beta_{n+1}-\beta_n)(\mf M)\subseteq J_n\ms M.
		\end{equation}
		The initial map $\lambda_0$ is the isomorphism of the lemma and $\beta_0:\mf M\to\Fil^h\ms M$ is the natural map $m\mapsto 1\otimes m$. Since $S=\mf S+\Fil^pS$, applying $\lambda_0$ to $S\otimes_{\mf S}\mf M^* = \mf M^* + \Fil^pS\otimes_{\mf S}\mf M^*$ gives the decomposition $\ms M=\mf L_0+\Fil^pS\cdot\ms M$.\footnote{The idea of the approximation is that if $\beta_0(\mf M) \subseteq \mf L_0$, then we could define $\Psi_{\mf M}:=\lambda_0^{-1}\circ\beta_0:\mf M\to\mf M^*$, which determines the quasi-inverse $(\mf M,\vi_{\mf M})$. Unfortunately, this is not guaranteed, so we construct the $\beta_n$ so that the formula $\beta(\mf M) \subseteq \mf L:=\lambda(\mf M^*)$ in the limit.} We now construct $\beta_1$ by hand. 
		
		The natural reduction map $\mf L_0\to\ms M/\Fil^pS\ms M$ is surjective. Since $\mf M$ is projective, the composite $\mf M\xrightarrow{\beta_0}\Fil^h\ms M\to\ms M/\Fil^pS\ms M$ lifts to $\beta_1:\mf M\to\mf L_0$, thus $(\beta_1-\beta_0)(\mf M)\subseteq\Fil^pS\ms M=J_0\ms M$. In particular, since $\Fil^pS\ms M\subseteq\Fil^h\ms M$, $\beta_1$ takes values in $\Fil^h\ms M$. Since $\vi_{h,\ms M}(\Fil^pS\ms M)\subseteq p\ms M$, the argument below shows that $\lambda_1$ is an isomorphism. 
		
		Suppose that $\beta_n$ and $\beta_{n+1}$ have been constructed, but we don't yet assume $\lambda_{n+1}$ is an isomorphism. Since $(\beta_{n+1}-\beta_n)(\mf M)\subseteq J_n\ms M\subseteq\Fil^h\ms M$, the map $\beta_{n+1}$ takes values in $\Fil^h\ms M$ as needed. For $m\in\mf M$, \eqref{eq:essential-surjectivity-estimates} gives
		\[
		(\lambda_{n+1}-\lambda_n)(1\otimes m)=c_1^{-h}\vi_{h,\ms M}\bigl((\beta_{n+1}-\beta_n)(m)\bigr)\in c_1^{-h}\vi_{h,\ms M}(J_n\ms M)\subseteq p^{\mu_n}\ms M,
		\]
		thus by $S$-linearity, $(\lambda_{n+1}-\lambda_n)(S\otimes_{\vi,\mf S}\mf M)\subseteq p^{\mu_n}\ms M$. Since $\lambda_n$ is an $S$-linear isomorphism, we may define
		\[
		\delta_n:=(\lambda_{n+1}-\lambda_n)\lambda_n^{-1}\in p^{\mu_n}\End_S(\ms M),\quad\text{and}\quad \vartheta_n:=\lambda_{n+1}\lambda_n^{-1}=1+\delta_n.
		\]
		As $\mu_n\geq1$ and $\ms M$ is $p$-adically complete, $\vartheta_n$ is an automorphism of $\ms M$. Hence $\lambda_{n+1}=\vartheta_n\lambda_n$ is an isomorphism and $\mf L_{n+1}=\vartheta_n(\mf L_n)$. Applying $\lambda_{n+1}$ to the inclusion $p^{\mu_n}S\subseteq\mf S+J_{n+1}$ tensored with $(-)\otimes_{\vi,\mf S}\mf M$ gives $p^{\mu_n}\ms M\subseteq\mf L_{n+1}+J_{n+1}\ms M$. Now consider the quotient
		\[
		Q_n:=\bigl(\mf L_{n+1}+J_{n+1}\ms M\bigr)/J_{n+1}\ms M .
		\]
		The natural map $\pi_n:\mf L_{n+1}\to Q_n$ is surjective, and since $\mf M$ is projective the composite
		\[\gamma_n:\mf M\xrightarrow{\beta_{n+1}}\Fil^h\ms M\xrightarrow{\delta_n}p^{\mu_n}\ms M\subseteq\mf L_{n+1}+J_{n+1}\ms M\twoheadrightarrow Q_n\] 
		lifts to an $\mf S$-linear map $\alpha_n:\mf M\to\mf L_{n+1}$. Set $\beta_{n+2}:=\vartheta_n\beta_{n+1}-\alpha_n$. Then $\beta_{n+2}(\mf M)\subseteq\mf L_{n+1}$, and $(\beta_{n+2}-\beta_{n+1})(\mf M)\subseteq J_{n+1}\ms M$, since $\beta_{n+2}-\beta_{n+1}=\delta_n\beta_{n+1}-\alpha_n$, which vanishes after quotienting by $J_{n+1}\ms M$. This is precisely \eqref{eq:essential-surjectivity-induction} at the next stage, which completes the inductive step.
		
		The maps $\beta_n$ converge $p$-adically to an $\mf S$-linear map $\beta:\mf M\to\Fil^h\ms M$, with $\beta\equiv\beta_0$ modulo $\Fil^pS\cdot\ms M$, and the $\lambda_n$ converge to an isomorphism $\lambda:S\otimes_{\vi,\mf S}\mf M\xrightarrow{\sim}\ms M$, which is the linearization of $c_1^{-h}\vi_{h,\ms M}\circ\beta$. Indeed, the differences $\beta_{n+1}-\beta_n$ lie in $p^n\Fil^pS\cdot\ms M$. Since $\beta_{n+1}(\mf M)\subseteq\mf L_{n}:=\lambda_n(\mf M^*)$, $\lambda_n^{-1}\beta_{n+1}$ takes values in $\mf M^*$. The $p$-adic topology on $S$ induces the $(p,E)$-adic topology on $\mf S$, so $\mf S$ is closed in $S$, and hence $\mf M^*$ is closed in $S\otimes_{\mf S}\mf M^*$. The maps $\lambda_n^{-1}\beta_{n+1}$ therefore converge to an $\mf S$-linear map
		\[
		\Psi:=\lambda^{-1}\beta:\mf M\longrightarrow\mf M^*.
		\]
		We next show that $\Psi$ is injective with cokernel annihilated by $E^h$. Since $\Fil^h\ms M = S\beta_0(\mf M)+\Fil^pS\ms M$ and $\beta\equiv\beta_0\bmod{\Fil^pS\ms M}$, we have \begin{equation}\label{eq:fil^h-decomposition}
			\Fil^h\ms M = S\beta(\mf M) + \Fil^pS\ms M
		\end{equation}
		as well. Use bars to denote reduction modulo $\Fil^pS$. Since $S/\Fil^pS = \mf S/E^p$, if $X$ is any subset of $\ms M$, the $S$ and $\mf S$-spans of $\overline{X}$ in $\overline{\ms M}$ agree. Taking
		$X=\beta(\mf M)$, \eqref{eq:fil^h-decomposition} gives
		$\overline{\Fil^h\ms M}=\overline{\beta}(\mf M)$. Thus the inclusion $E^h\ms M\subseteq\Fil^h\ms M$ of Lemma \ref{lem:breuil-auxiliary-injection} mod $\Fil^pS$ gives $E^h\overline{\ms M}\subseteq\overline{\beta}(\mf M)$. Since $\mf M^*$ is projective, thus in particular flat, we have 
		\[\overline{S\otimes_{\mf S}\mf M^*}\simeq (S/\Fil^pS)\otimes_{\mf S}\mf M^*\simeq\mf M^*/E^p\mf M^*,\]
		so the isomorphism $\lambda$ induces an $\mf S$-linear isomorphism 
		\[\overline{\lambda}:\mf M^*/E^p\mf M^*\xrightarrow{\sim}\overline{\ms M}.\]
		Since $\Psi\bmod{E^p} = \overline{\lambda}^{-1}\overline{\beta}$, we conclude 
		\begin{equation}\label{eq:im contains E^h}
			\im(\Psi\bmod{E^p}) = \overline{\lambda}^{-1}(\overline{\beta}(\mf M)) \supseteq \overline{\lambda}^{-1}(E^h\overline{\ms M}) = E^h\overline{\lambda}^{-1}(\overline{\ms M}) = E^h(\mf M^*/E^p\mf M^*).
		\end{equation}
		Using projectivity of $\mf M^*$ again, we can fill in the dashed arrow in the diagram 
		\[\begin{tikzcd}
			\mf M\ar[rr,"\Psi\bmod{E^p}"]&&\im(\Psi\bmod{E^p})\\
			\mf M^*\ar[u,dashed,"\Upsilon"]\ar[r,"E^h"]&E^h\mf M^*\ar[r]&E^h(\mf M^*/E^p\mf M^*)\ar[u,phantom,sloped,"\subseteq"{scale = 1.2}]\ar[u,phantom,shift right = 5ex,"\eqref{eq:im contains E^h}"]
		\end{tikzcd}\]
		so that $\Psi\Upsilon=E^h+E^pT$ for some $T\in\operatorname{End}_{\mf S}(\mf M^*)$. Factoring out $E^h$ leaves behind $1+E^{p-h}T$, which is invertible since $E$ is in the Jacobson radical and $p-h>0$. Consequently
		\[
		\Phi:=\Upsilon (1 + E^{p-h}T)^{-1}:\mf M^*\longrightarrow\mf M
		\]
		satisfies $\Psi\Phi = E^h$. Since $\mf M$ and $\mf M^*$ are projective of the same rank and $\Psi[E^{-1}]$ is surjective, it is an isomorphism. Since $\mf S$ is $E$-torsion-free, $\Psi$ is injective, and hence also $\Phi\Psi=E^h$. It follows that $\Phi$ is injective and has cokernel annihilated by $E^h$. Thus $\mf M$ has the structure of a Breuil--Kisin module of height at most $h$. 
		
		We need to verify that the associated Breuil module $\underline{\ms M}(\mf M)$ is isomorphic to $(\ms M,\Fil^h\ms M,\vi_h)$. The underlying modules are isomorphic via $\lambda:S\otimes_{\mf S}\mf M^*\simeq\ms M$. The filtration is defined as
		\[\Fil^h\underline{\ms M}:=(1\otimes\Phi_{\mf M})^{-1}(\Fil^hS\otimes_{\mf S}\mf M),\]
		so we need to show that 
		\begin{equation}\label{eq:fil-h-verification}
			(1\otimes\Phi_{\mf M})^{-1}(\Fil^hS\otimes_{\mf S}\mf M) = \lambda^{-1}(\Fil^h\ms M).
		\end{equation} 
		For simplicity, write $P = (1\otimes\Phi_{\mf M})^{-1}(\Fil^hS\otimes_{\mf S}\mf M)$. The sum decomposition $\Fil^h\ms M = S\beta(\mf M) + \Fil^pS\ms M$ and definition of $\Psi$ as $\lambda^{-1}\beta$ imply that
		\begin{equation*}
			\lambda^{-1}(\Fil^h\ms M) =S\Psi(\mf M) + \Fil^pS\otimes_{\mf S}\mf M^*.
		\end{equation*}
		In particular, the $\supseteq$ containment of \eqref{eq:fil-h-verification} is immediate. For the $\subseteq$ direction, fix $x\in P$ so that $(1\otimes\Phi_{\mf M})x = E^hy + z$ with $y\in\mf M$ and $z\in\Fil^pS\otimes_{\mf S}\mf M$. Then $w:=x - \Psi y$ satisfies $\Phi(w) = z$, so $E^hw = \Psi z\in\Fil^pS\otimes_{\mf S}\mf M^*$, hence $w\in\Fil^{p-h}S\otimes_{\mf S}\mf M^* = E^{p-h}(S\otimes_{\mf S}\mf M^*)+\Fil^pS\otimes_{\mf S}\mf M^*$ (cf. \cite[Lem. 3.2.2]{liu2008lattices}). Write $w = E^{p-h}w' + w''$ as such. Then $(1\otimes\Phi_{\mf M})(E^{p-h}w')\in \Fil^pS\otimes_{\mf S}\mf M$, so $(1\otimes\Phi_{\mf M})(w')\in\Fil^hS\otimes_{\mf S}\mf M$. Hence 
		\[P\subseteq S\Psi(\mf M) + \Fil^pS\otimes_{\mf S}\mf M^* + E^{p-h}P.\]
		Iterating this argument $k$ many times until $k(p-h)\geq h$ so that $E^{k(p-h)}P\subseteq S\Psi(\mf M)$ gives the required containment. It remains to check that the divided Frobenii agree. By construction, $\vi_{h,\underline{\ms M}(\mf M)}$ is the composition of the lower horizontal maps in the diagram
		\[\begin{tikzcd}
			\Fil^h\ms M\ar[rr]\ar[d,"\lambda^{-1}"]&&\ms M\\
			S\Psi(\mf M) + \Fil^pS\otimes_{\mf S}\mf M^*\ar[r,shorten <=-1.5pt, shorten >= -3pt,"{1\otimes\Phi_{\mf M}}"]&\Fil^hS\otimes_{\mf S}\mf M\ar[r,"{\vi_{S,h}\otimes1}"]&S\otimes_{\mf S}\mf M^*\ar[u,"\lambda"]
		\end{tikzcd}\]
		and we need to verify that the top horizontal is precisely $\vi_h$. Temporarily denote it by $\vi_h'$, i.e. $\vi_h':=\lambda\vi_{h,\underline{\ms M}}\lambda^{-1}$. By \eqref{eq:fil^h-decomposition}, we verify the agreement with $\vi_h$ on $\beta(\mf M)$ and $\Fil^pS\ms M$. Fix $x\in\beta(\mf M)$, i.e. $x = \beta(m)$ for some $m\in\mf M$. Then $\lambda^{-1}x= \Psi(m)$ and $(1\otimes\Phi)(\Psi(m)) = E^h\otimes m$, so that applying $\vi_{S,h}\otimes 1$ gives $c_1^h(1\otimes m)$. Applying $\lambda$ gives $\vi_h'(x) = c_1^h\lambda(1\otimes m) = c_1^h(c_1^{-h}\vi_{h,\ms M}(\beta(m))) = \vi_h(x)$ as required. Finally, fix $f\in\Fil^pS$ and $m\in\ms M$. Then \eqref{eq:compatibility axiom} gives $\vi_h(fm) = c_1^{-h}\vi_{S,h}(f)\vi_h(E^hm)$. Since $E^h=\Psi\Phi$ and $\beta=\lambda\Psi$, we have $E^hm\in S\beta(\mf M)$, so
		$\vi_h(E^hm)=\vi_h'(E^hm)$ by semilinearity. As $\vi_h'$ also satisfies
		\eqref{eq:compatibility axiom}, $\vi_h(fm)=\vi_h'(fm)$, which completes the proof.
	\end{proof}
	\section{Relative Breuil modules and associated Galois representations}\label{sec:relative-breuil-modules-galois-rep}
	Our ultimate goal is to describe an equivalence of categories between semistable Galois representations (or equivalently, local systems) and an ``integral crystal'' category, namely relative Breuil modules. In this section we define the category of relative Breuil modules and construct the Breuil realization from prismatic $F$-crystals to relative Breuil modules.

	\subsection{Relative Breuil modules}\label{subsec:relative-breuil-modules}
	Let $(X,M_X)$ be a small affine or the log formal spectrum of a CDVR. In the small affine case, write $R$ for the ring of global sections, and use $\mc O_L$ for the CDVR case. Set $\mf S=\mf S_R$ or $\mf S_L$, and $S=S_R$ or $S_L$. We retain the notation
	\[
	\w^1_S:=S\otimes_{\mf S}\w^1_{\mf S/\Z_p}
	\]
	for the module of $p$-complete logarithmic differentials introduced in Section~\ref{subsec:log-crys-and-connection}. 
	\begin{definition}\label{def:relative-breuil-modules}
		The category $\Mod^{\vi,h,\nabla,\mathrm{proj}}(S)$ consists of tuples $(\ms M,\Fil^h\ms M,\vi_h,\nabla)$ where the triple $(\ms M,\Fil^h\ms M,\vi_h)$ is an object of $\Mod^{\vi,h,\mathrm{proj}}(S)$ and
		\[\nabla:\ms M\to\ms M\otimes_{S}\w^1_S\]
		is a quasi-nilpotent integrable connection such that
		\begin{enumerate}
			\item $\nabla$ satisfies \ti{Griffiths transversality} with respect to the filtration, i.e.
			\[
			(\Fil^1S)\nabla(\Fil^h\ms M)
			\subseteq
			\Fil^h\ms M\otimes_S\w^1_S;
			\]
			\item the divided Frobenius $\vi_h$ is \ti{horizontal} with respect to $\nabla$, meaning that the diagram
			\[\begin{tikzcd}
				\Fil^h\ms M\ar[r,"E(u)\nabla"]\ar[d,"\vi_h"]&\Fil^h\ms M\otimes_S\w^1_S\ar[d,"\vi_h\otimes\frac{d\vi_S}{p}"]\\
				\ms M\ar[r,"c_1\nabla"]&\ms M\otimes_S\w^1_S
			\end{tikzcd}\]
			commutes.
		\end{enumerate}
		Morphisms $(\ms M,\Fil^h\ms M,\vi_{h,\ms M},\nabla_{\ms M})\to(\ms N,\Fil^h\ms N,\vi_{h,\ms N},\nabla_{\ms N})$ are morphisms of the underlying triples in $\Mod^{\vi,h,\mathrm{proj}}(S)$ which commute with the connections.
	\end{definition}
	The category $\Mod^{\vi,h,\nabla,\mathrm{proj}}(S)$ is the category of projective Breuil modules with connection appearing in Theorem \ref{thrm:main-theorem}. In the CDVR case, Remark \ref{rem:quotient-pd-classical} identifies the quotient condition with $p$-torsion-freeness. The underlying data without connection thus satisfies the quasi-strong divisibility conditions of \cite[Def. 4.10]{moon2024strongly}; the comparison with strongly divisible lattices with connection is established in Appendix \ref{app:intrinsic-strongly-divisible}.
	
	\subsection{The Breuil realization functor}\label{subsec:functor-from-galois-rep-to-breuil}
	
	Let $(X,M_X)$ be a small affine with $X=\Spf R$ and framing $\square:R^0\to R$, where
	\[
	R^0=\mc O_K\bra T_1,\ldots,T_m,T_{m+1}^{\pm1},\ldots,T_d^{\pm1}\ket/(T_1\cdots T_m-\pi),
	\quad\text{for } 1\le m\le d.
	\]
	As in Section~\ref{subsec:bk-log-prisms}, the log structure is induced by $\N^d\to R$, $e_j\mapsto T_j$, and the framing lifts to the Breuil--Kisin ring $\mf S$, with $u=T_1\cdots T_m$ and $\vi(T_j)=T_j^p$. We also allow $(X,M_X)$ to be the log formal spectrum of a CDVR; in that case use the framed logarithmic coordinates $u,X_1,\ldots,X_b$ in the constructions below. Fix $(\mc E_\Prism,\vi_{\mc E_\Prism})\in\Vect^{\vi,h}((X,M_X)_\Prism)$. We wish to define a functor 
	\[\Vect^{\vi,h}((X,M_X)_\Prism)\to\Mod^{\vi,h,\nabla,\mathrm{proj}}(S).\]
	Let $(\mf M,\vi_{\mf M},\eps)$ be the Breuil--Kisin module with descent datum obtained from $(\mc E_\Prism,\vi_{\mc E_\Prism})$. Let $\jmath:\mf S\to S$ denote the inclusion, write $\vi=\jmath\vi_{\mf S}:\mf S\to S$, and put $c_1=\vi(E)/p\in S^\times$. Let $(\ms M,\Fil^h\ms M,\vi_h)$ be the Breuil module associated to $(\mf M,\vi_{\mf M})$. For any $0\leq r\leq h$, set
	\[
	\Fil^r\ms M:=(1\otimes\Phi_{\mf M})^{-1}(\Fil^rS\otimes_{\mf S}\mf M).
	\]
	Let $\mf S^{(1)}$ be the prismatic self-product, with coface maps
	$p_0,p_1:\mf S\to \mf S^{(1)}$. Recall that $S^{(1)}$ denotes the log crystalline self-product of the Breuil ring $S$, and there is a canonical Frobenius map $\vi^{(1)}:\mf S^{(1)}\longrightarrow S^{(1)}$ satisfying $\vi^{(1)}p_i=s_i\vi$ for $i = 0,1$. Base change of $\eps$ along this map is the crystalline HPD-stratification
	\[
	\eta:S^{(1)}\otimes_{s_0,S}\ms M\xrightarrow{\sim}
	S^{(1)}\otimes_{s_1,S}\ms M.
	\]
	Let $t_j$ run through the framed logarithmic coordinates. For a small
	semistable affine these are $T_1,\ldots,T_d$, with $u=T_1\cdots T_m$. For a CDVR use
	$u,X_1,\ldots,X_b$. As in Section~\ref{subsec:crystalline-realization}, its associated integrable quasi-nilpotent log connection is of the form
	\[
	\nabla(x)=\sum_jN_j(x)\otimes d\log t_j.
	\]
	The remainder of the subsection is devoted to the proof of the following statement. 
	\begin{proposition}\label{prop:griffiths-transversality}
		For $1\le r\le h$ one has
		\[
		\nabla(\Fil^r\ms M)\subseteq \Fil^{r-1}\ms M\otimes_S\w^1_S.
		\]
		Consequently,
		\[
		(\Fil^1S)\nabla(\Fil^h\ms M)
		\subseteq \Fil^h\ms M\otimes_S\w^1_S,
		\]
		and the diagram
		\[
		\begin{tikzcd}
			\Fil^h\ms M\ar[r,"E\nabla"]\ar[d,"\vi_h"']
			&\Fil^h\ms M\otimes_S\w^1_S
			\ar[d,"\vi_h\otimes d\vi/p"]\\
			\ms M\ar[r,"c_1\nabla"']&\ms M\otimes_S\w^1_S
		\end{tikzcd}
		\]
		commutes. Thus $\nabla$ satisfies conditions (1) and (2) of Definition~\ref{def:relative-breuil-modules}, and the tuple $(\ms M,\Fil^h\ms M,\vi_h,\nabla)$ associated to $(\mc E_\Prism,\vi_{\mc E_\Prism})$ is an object of $\Mod^{\vi,h,\nabla,\mathrm{proj}}(S)$, and we obtain a functor 
		\[\Vect^{\vi,h}((X,M_X)_\Prism)\to\Mod^{\vi,h,\nabla,\mathrm{proj}}(S).\]
	\end{proposition}
	We first prove the transversality statement in the CDVR case by comparing it with the classical theory of $D_{\mathrm{st}}$ as in \cite[\S4]{du2024log}. We deduce the small affine case by reducing to the Shilov points, where the CDVR case applies. Write $\ms M^\vi:=S\otimes_{\jmath,\mf S}\mf M$ and $\Phi:=1\otimes\Phi_{\mf M}:\ms M\to\ms M^\vi$, so that $\Fil^r\ms M=\Phi^{-1}(\Fil^rS\ms M^\vi)$. For $0\leq r\leq h$ we also set
	\[
	\Fil^r(\ms M[p^{-1}]):=\Phi^{-1}\bigl((\Fil^rS)[p^{-1}]\cdot\ms M^\vi\bigr)\subseteq\ms M[p^{-1}].
	\]
	\begin{remark}\label{rem:direct-transversality}
		Transversality can also be proved directly over $S$, without the comparison with $D_{\mathrm{st}}$ and without purity, by expanding the Breuil--Kisin descent datum $\eps$ to first order along the diagonal. We use this argument in forthcoming work generalizing the results of this paper. 
	\end{remark}
	\begin{lemma}\label{lem:breuil-fil-saturated}
		For $0\leq r\leq h$, the quotient $\ms M^\vi/\Fil^rS\ms M^\vi\simeq\mf M/E^r\mf M$ is $p$-torsion-free. Consequently $\Fil^r\ms M=\ms M\cap\Fil^r(\ms M[p^{-1}])$.
	\end{lemma}
	\begin{proof}
		The case $r=0$ is trivial, so suppose $r\geq1$. Since $r\leq h<p$, we have $S/\Fil^rS\simeq\mf S/E^r$, so $\ms M^\vi/\Fil^rS\ms M^\vi\simeq\mf M/E^r\mf M$. Since $\mf M$ is projective and $(E^r,p)$ is a regular sequence on $\mf S$ (Lemma \ref{lem:reg-sequence}), this quotient is $p$-torsion-free. Thus $\ms M^\vi\cap(\Fil^rS)[p^{-1}]\ms M^\vi=\Fil^rS\ms M^\vi$, and the second assertion follows by applying $\Phi^{-1}$.
	\end{proof}
	\subsubsection*{The CDVR case} Let $(X,M_X)$ be the log formal spectrum of a CDVR $\mc O_L$, with log coordinates $u,X_1,\ldots,X_b$, and let $\mc O_{L_0}$, $\widehat\w_{\mc O_{L_0}}=\bigoplus_i\mc O_{L_0}\,d\log X_i$, $D_{\mathrm{st}}$, $N_u$, and $q_{\pi_L}:S_L[p^{-1}]\to L$ be as in \cite[\S4.1--4.2]{du2024log}. We retain the assumption from Section~\ref{subsec:bk-log-prisms} that $L=L_0\otimes_{K_0}K$ and $E_L=E\in W(k)[u]$, as is the case for the Shilov points of a small affine. This is the only case needed for the small affine case below, and it is the setting of \cite{moon2024strongly}.
	\begin{lemma}\label{lem:griffiths-CDVR}
		In the CDVR case with $E_L=E$ as above, $\nabla(\Fil^r\ms M)\subseteq\Fil^{r-1}\ms M\otimes_S\w^1_S$ for $1\leq r\leq h$.
	\end{lemma}
	\begin{proof}
		We may assume $h\geq1$, as the statement is vacuous otherwise. Put $T:=T_{\mathrm{et}}(\mc E_\Prism)$ and $V:=T[p^{-1}]$. By \cite[Thm. 4.1]{du2024log}, $V$ is classically semistable. By Proposition \ref{prop:de-rham-nygaard-comparison}, the Hodge--Tate weights of $T$ lie in $[-h,0]$. The construction of \cite[\S4.2]{du2024log} uses the normalization of \cite{gao2020integral}: there $D_{\mathrm{st}}(V)=(\mc O\mathbb B_{\mathrm{st}}\otimes_{\Q_p}V)^{G_L}$ is covariant, the cyclotomic character has Hodge--Tate weight $-1$, and Breuil--Kisin modules of $E$-height $\leq r$ correspond to weights in $[0,r]$ \cite[Conv. 1.3.2]{gao2020integral}. Henceforth, we exclusively use our own convention on Hodge--Tate weights and translate the conventions of Gao and \cite{du2024log} to our own without further comment. 
		
		We apply the aforementioned construction to $T$ itself with $r=h$. It produces a Breuil--Kisin module $\mf M'$ of $E$-height $\leq h$, a $\vi$-compatible section $s$ (after inverting $p$) of $q:S_L\otimes_{\vi,\mf S_L}\mf M'\to M:=\mc O_{L_0}\otimes_{\vi,\mc O_{L_0}}\mf M'/u\mf M'$, an identification $M[p^{-1}]\simeq D_{\mathrm{st}}(V)$, and a descent datum $\eps'$ on $\mf M'$ which, by \cite[Prop. 4.7, Prop. 4.8]{du2024log}, makes $(\mf M',\eps')$ the Breuil--Kisin module with descent datum of a prismatic $F$-crystal $\mc E'_\Prism$ with $T_{\mathrm{et}}(\mc E'_\Prism)\simeq T$. Since the \'{e}tale realization is fully faithful (Definition \ref{def:prismatic-semistable}), we have $\mc E_\Prism\simeq\mc E'_\Prism$. Evaluating on the Breuil--Kisin prism and its self-product, we may therefore assume $(\mf M,\eps)=(\mf M',\eps')$.
		
		By \cite[Lem. 4.2]{du2024completed} (see also \cite[\S4.2]{du2024log}), $1\otimes s$ gives a Frobenius-compatible isomorphism \[\ms M[p^{-1}]\simeq\ms D:=S_L[p^{-1}]\otimes_{L_0}D_{\mathrm{st}}(V).\]
		By \cite[Prop. 4.6]{du2024log}, the base change of $\eps$ along $\vi^{(1)}$ is the stratification $\eps_{S_L}$ (denoted there by $f_{S_L}$) of \cite[(4.2)]{du2024log}. Extracting its first-order term shows that the connection $\nabla$ on $\ms M[p^{-1}]$ transported along the displayed isomorphism is precisely $N_u\otimes d\log u+\sum_iN_{X_i}\otimes d\log X_i$ on $\ms D$. Here $N_u$ and $N_{X_i}$ on $\ms D$ are the tensor products of the corresponding operators on $S_L$ and $D_{\mathrm{st}}(V)$ (up to the sign conventions of \cite[\S4.1, (4.2)]{du2024log}, which do not affect the statement). By \cite[Lem. 4.5]{du2024log}, the filtration $\Fil^\bullet\ms D$ given inductively by $N_u(x)\in\Fil^{i-1}\ms D$ and $q_{\pi_L}(x)\in\Fil^i(L\otimes_{L_0}D_{\mathrm{st}}(V))$ agrees with $\Fil^\bullet(\ms M[p^{-1}])$. It is transversal with respect to $N_u$ by construction and with respect to the $N_{X_i}$ by \cite[Lem. 4.4]{du2024log}, so
		\[
		\nabla\bigl(\Fil^r(\ms M[p^{-1}])\bigr)\subseteq\Fil^{r-1}(\ms M[p^{-1}])\otimes_S\w^1_S.
		\]
		Finally for $x\in\Fil^r\ms M$, since $\nabla$ is integral, each component of $\nabla x$ lies in $\ms M\cap\Fil^{r-1}(\ms M[p^{-1}])$ which is $\Fil^{r-1}\ms M$ by Lemma \ref{lem:breuil-fil-saturated}.
	\end{proof}
	
	\begin{remark}\label{rem:general-cdvr-transversality}
		The hypothesis $E_L=E$ in Lemma \ref{lem:griffiths-CDVR} is needed for \cite[Lem. 4.2]{moon2024strongly}. The result is still true for a general CDVR, but needs a separate argument; the direct proof mentioned in Remark \ref{rem:direct-transversality} suffices. Throughout this paper the CDVR case is only applied with $L=L_0\otimes_{K_0}K$ and $E_L=E$ (cf. Section~\ref{subsec:bk-log-prisms}).
	\end{remark}
	
	\subsubsection*{The small affine case} Now let $(X,M_X)$ be small affine, $X=\Spf R$, and for $1\leq j\leq m$ let $\iota_j:(\Delta_j,M_{\Delta_j})\to(X,M_X)$ be the Shilov points of Definition \ref{def:shilov-point-scheme}, with $\Delta_j=\Spf\mc O_{L_j}$. For a finite projective $S_R$-module $\ms M$ with HPD-stratification $\eta$ and associated connection $\nabla$, put $\ms M_j:=S_{L_j}\otimes_{S_R}\ms M$ and $\nabla_j(s\otimes m):=s\otimes\nabla m+(1\otimes m)\otimes ds$. Here, we view the first summand in $\ms M_j\otimes_{S_{L_j}}\w^1_{S_{L_j}}$ using the isomorphism $S_{L_j}\otimes_{S_R}\w^1_{S_R}\simeq\w^1_{S_{L_j}}$ of Section~\ref{subsec:log-crys-and-connection}.
	
	\begin{lemma}\label{lem:connection-shilov-base-change}
		Let
		\[
		\eta:S_R^{(1)}\otimes_{s_0,S_R}\ms M
		\xrightarrow{\sim}
		S_R^{(1)}\otimes_{s_1,S_R}\ms M
		\]
		be an HPD-stratification with associated connection $\nabla$. Then the base-changed HPD-stratification
		\[
		\eta_j:S_{L_j}^{(1)}\otimes_{s_0,S_{L_j}}\ms M_j
		\xrightarrow{\sim}
		S_{L_j}^{(1)}\otimes_{s_1,S_{L_j}}\ms M_j
		\]
		has associated connection $\nabla_j$.
	\end{lemma}
	This is essentially the same argument as \cite[Prop. 23]{tsuji2020crystalline}, but we provide a proof customized to our notation for the convenience of the reader.
	\begin{proof}
		Set $S:=S_R$, $S':=S_{L_j}$. Write $\ms M':=\ms M_j$, $s_0',s_1':S'\to S'^{(1)}$ for the two projections, $\eta':=\eta_j$, $\nabla' = \nabla_j$, and $J\subseteq S^{(1)}$ and $J'\subseteq S'^{(1)}$ for the diagonal PD-ideals. Under the canonical identification $J'/J'^{[2]}\simeq\w^1_{S'}$, the connection associated to $\eta'$ is given by $\eta' - 1 \bmod{J'^{[2]}}$. Fix $m\in\ms M$ and $f'\in S'$. Since
		\[
		1\otimes(f'\otimes m)=s_0'(f')\otimes(1\otimes m),
		\]
		the $s_0'$-linearity of $\eta'$ gives
		\[
		\eta'\bigl(1\otimes(f'\otimes m)\bigr)
		=s_0'(f')\,\eta'\bigl(1\otimes(1\otimes m)\bigr).
		\]
		By the definition of the connection attached to $\eta$, after base change to $S'$ we have
		\[
		\eta'\bigl(1\otimes(1\otimes m)\bigr)
		\equiv 1\otimes(1\otimes m)+1\otimes\nabla m
		\pmod{J'^{[2]}}.
		\]
		The second summand already has coefficients in $J'/J'^{[2]}$, so in that summand we may replace $s_0'(f')$ by $s_1'(f')$. If
		\[
		df':=s_0'(f')-s_1'(f')\pmod{J'^{[2]}}
		\]
		is viewed as an element of $\w^1_{S'}$, it follows that
		\[
		\eta'\bigl(1\otimes(f'\otimes m)\bigr)
		\equiv 1\otimes(f'\otimes m)
		+f'\otimes\nabla m+(1\otimes m)\otimes df'
		\pmod{J'^{[2]}}.
		\]
		Thus the connection associated to $\eta'$ is
		\[
		f'\otimes m\longmapsto f'\otimes\nabla m+(1\otimes m)\otimes df',
		\]
		which is precisely $\nabla'$.
	\end{proof}
	
	\begin{lemma}\label{lem:shilov-detection}
		Let $\mf M$ be a finite projective $\mf S_R$-module, put $\ms M^\vi:=S_R\otimes_{\mf S_R}\mf M$ and $\ms M^\vi_j:=S_{L_j}\otimes_{\mf S_R}\mf M$, and let $0\leq r\leq h$. Then the natural map
		\[
		\ms M^\vi/\Fil^rS_R\,\ms M^\vi\longrightarrow\prod_{j=1}^m\ms M^\vi_j/\Fil^rS_{L_j}\,\ms M^\vi_j
		\]
		is injective.
	\end{lemma}
	\begin{proof}
		The rings $S_R/\Fil^rS_R$ and $S_{L_j}/\Fil^rS_{L_j}$ have finite filtrations by the images of $\Fil^nS$, $0\leq n\leq r$, with graded pieces $R\cdot\gamma_n(E)$ and $\mc O_{L_j}\cdot\gamma_n(E)$ for $n<r$, compatibly with the Shilov maps (see the proof of Lemma \ref{lem:breuil-ring-shilov-injective}). Since $\mf M$ is projective, tensoring with $\mf M$ preserves these filtrations, their graded pieces and the injectivity of $R\to\prod_j\mc O_{L_j}$ (proved in Lemma \ref{lem:breuil-ring-shilov-injective}). The map in question is therefore injective on each graded piece of a finite filtration, hence injective.
	\end{proof}
	
	\begin{proof}[Proof of Proposition \ref{prop:griffiths-transversality}]
		For a CDVR, the first assertion is Lemma \ref{lem:griffiths-CDVR}. Let $(X,M_X)$ be small affine, and fix a Shilov point $j$. The restriction $\iota_j^*\mc E_\Prism$ is an effective prismatic $F$-crystal of height at most $h$ on $(\Delta_j,M_{\Delta_j})_\Prism$. Thus its associated Breuil module is $\ms M_j=S_{L_j}\otimes_{S_R}\ms M$, with $\ms M_j^\vi=S_{L_j}\otimes_{S_R}\ms M^\vi$ and $\Phi_j=1\otimes\Phi$, and its HPD-stratification is the base change $\eta_j$ of $\eta$. By Lemma \ref{lem:connection-shilov-base-change}, the associated connection is $\nabla_j$.
		
		Let $1\leq r\leq h$ and $x\in\Fil^r\ms M$, and write $\nabla x=\sum_{i=1}^dx^{(i)}\otimes d\log T_i$ with $x^{(i)}\in\ms M$. Let $x_j$ and $x_j^{(i)}$ denote the images of $x$ and $x^{(i)}$ along $\ms M\to\ms M_j$, so that $\nabla_j(x_j)=\sum_ix_j^{(i)}\otimes d\log T_i$. Since $\Phi_j(x_j)$ is the image of $\Phi(x)\in\Fil^rS_R\,\ms M^\vi$ and $S_R\to S_{L_j}$ preserves the PD-filtrations, $x_j$ lies in $\Fil^r\ms M_j$. Applying Lemma \ref{lem:griffiths-CDVR} to $\iota_j^*\mc E_\Prism$ gives $\nabla_j(x_j)\in\Fil^{r-1}\ms M_j\otimes_{S_{L_j}}\w^1_{S_{L_j}}$. Since $(d\log T_i)_i$ is a basis of $\w^1_{S_{L_j}}$, it follows that $x_j^{(i)}\in\Fil^{r-1}\ms M_j$, i.e. $\Phi_j(x_j^{(i)})\in\Fil^{r-1}S_{L_j}\,\ms M^\vi_j$, for every $j$ and $i$. Since $\Phi_j(x_j^{(i)})$ is the image of $\Phi(x^{(i)})$ in $\ms M_j^\vi$, Lemma \ref{lem:shilov-detection} gives $\Phi(x^{(i)})\in\Fil^{r-1}S_R\,\ms M^\vi$, i.e. $x^{(i)}\in\Fil^{r-1}\ms M$. We deduce Griffiths transversality: $
		\nabla(\Fil^r\ms M)\subseteq\Fil^{r-1}\ms M\otimes_S\w^1_S$. In both cases, multiplicativity gives $(\Fil^1S)\Fil^{h-1}\ms M\subseteq \Fil^h\ms M$, which proves the second display for $h\ge1$; for $h=0$ it is trivial.
		
		It remains to show that the diagram commutes. Let $J\subseteq S^{(1)}$ be the PD-ideal of the diagonal, and let $U_i\in(S^{(1)})^\times$ be the units with $s_0(t_i)=U_is_1(t_i)$ from Section~\ref{subsec:log-crys-and-connection}. Put $\sigma_i:=U_i-1\in J$, and write $\bar\sigma_i$ for its class modulo $J^{[2]}$. By \eqref{eq:taylor-formula-descent}, we have
		\begin{equation*}
			\eta(1\otimes x)\equiv 1\otimes x+\sum_i\bar\sigma_i\otimes N_i(x)\bmod{J^{[2]}},\quad\text{for }x\in\ms M.
		\end{equation*}
		Let $\vi_{S^{(1)}}$ be the Frobenius on $S^{(1)}$. Since $\vi(t_i)=t_i^p$, we have $\vi_{S^{(1)}}(U_i)=U_i^p$, and hence
		\[
		\vi_{S^{(1)}}(\sigma_i)=(1+\sigma_i)^p-1\equiv p\sigma_i\bmod{J^{[2]}}.
		\]
		Write $\Phi_{\ms M}:\vi_S^*\ms M\to\ms M$ for the linearization of $\vi_{\ms M}$, where $\vi_S^*\ms M:=S\otimes_{\vi,S}\ms M$, and let
		\[
		\vi_{S^{(1)}}^*\eta:S^{(1)}\otimes_{s_0,S}\vi_S^*\ms M\xrightarrow{\sim}S^{(1)}\otimes_{s_1,S}\vi_S^*\ms M
		\]
		be the Frobenius pullback of $\eta$. The base change of \eqref{eq:frob-desc-comp} along $\vi^{(1)}$ reads
		\[
		\eta\circ(1\otimes\Phi_{\ms M})=(1\otimes\Phi_{\ms M})\circ\vi_{S^{(1)}}^*\eta.
		\]
		We evaluate both sides on $1\otimes(1\otimes x)$ for $x\in\ms M$. The left-hand side is
		\[
		\eta(1\otimes\vi_{\ms M}(x))\equiv1\otimes\vi_{\ms M}(x)+\sum_i\bar\sigma_i\otimes N_i(\vi_{\ms M}(x))\bmod{J^{[2]}},
		\]
		while the right-hand side is
		\begin{align*}
			(1\otimes\Phi_{\ms M})\bigl((\vi_{S^{(1)}}^*\eta)(1\otimes(1\otimes x))\bigr)
			&\equiv(1\otimes\Phi_{\ms M})\Bigl(1\otimes(1\otimes x)+\sum_i\vi_{S^{(1)}}(\sigma_i)\otimes(1\otimes N_i(x))\Bigr)\\
			&\equiv1\otimes\vi_{\ms M}(x)+\sum_i\bar\sigma_i\otimes p\,\vi_{\ms M}(N_i(x))\bmod{J^{[2]}}.
		\end{align*}
		Since $J/J^{[2]}$ is free over $S$ with basis $(\bar\sigma_i)_i$, comparing coefficients gives $N_i\vi_{\ms M}=p\vi_{\ms M}N_i$ for every $i$. For $x\in \Fil^h\ms M$, transversality gives $EN_i(x)\in \Fil^h\ms M$. In $\ms M[p^{-1}]$,
		\[\vi_h(EN_i(x))=p^{-h}\vi_{\ms M}(EN_i(x))=p^{1-h}c_1\vi_{\ms M}(N_i(x))=c_1N_i(p^{-h}\vi_{\ms M}(x))=c_1N_i(\vi_h(x)).\]
		Both sides are integral and $\ms M$ is $p$-torsion-free, so this is an
		identity in $\ms M$. Finally,
		$(d\vi/p)(d\log t_i)=d\log t_i$, so the component identities give the diagram in the statement.
	\end{proof}

	\begin{definition}
		The \ti{Breuil realization functor} is given by
		\[\mathbb M_{\mathrm{Breuil}}:\Vect^{\vi,h}((X,M_X)_\Prism)\to\Mod^{\vi,h,\nabla,\mathrm{proj}}(S)\]
		mapping a prismatic $F$-crystal $(\mc E,\vi_{\mc E})$ to the quadruple
		\[(\ms M,\Fil^h\ms M,\vi_h,\nabla)\]
		which is an object of the target category by Proposition \ref{prop:griffiths-transversality} and Section~\ref{subsec:from-bk-to-breuil}. The construction is functorial: morphisms preserve the filtration and divided Frobenius, and compatibility with descent makes them horizontal.
	\end{definition}
	
	\subsection{Base change to Shilov points}\label{subsec:breuil-shilov-base-change}
	For each $1\leq j\leq m$, write $\iota_j:(\Delta_j,M_{\Delta_j})\to(X,M_X)$ for the inclusion of each Shilov point (cf. notation of Section~\ref{subsec:prismatic-semistability-and-purity}). Fix $(\ms M,\Fil^h\ms M,\vi_h,\nabla)\in\Mod^{\vi,h,\nabla,\mathrm{proj}}(S_R)$, and let
	\[
	(S_R,(p),M_{\Spf S_R})\longrightarrow
	(S_{L_j},(p),M_{\Spf S_{L_j}})
	\]
	be the induced morphism of Breuil log prisms. Write
	\[
	\begin{aligned}
		\ms M_j&:=S_{L_j}\otimes_{S_R}\ms M,\\
		\Fil^h\ms M_j&:=S_{L_j}\widehat{\otimes}_{S_R}\Fil^h\ms M,\\
		\vi_{h,j}(s\otimes m)&:=\vi(s)\otimes\vi_h(m),\\
		\nabla_j(s\otimes m)&:=s\otimes\nabla m+(1\otimes m)\otimes ds.
	\end{aligned}
	\]
	Here the third formula is taken for $m\in\Fil^h\ms M$ and extends continuously to the completed tensor product. Lemma \ref{lem:completed-filtered-base-change} identifies $\Fil^h\ms M_j$ with a closed, $p$-saturated submodule of $\ms M_j$. We view the first summand of $\nabla_j$ in $\ms M_j\otimes_{S_{L_j}}\w^1_{S_{L_j}}$ via the isomorphism of logarithmic differentials of Section~\ref{subsec:log-crys-and-connection}; by Lemma \ref{lem:connection-shilov-base-change}, $\nabla_j$ is the connection of the base-changed HPD-stratification.
	\begin{lemma}\label{lem:base-change-for-breuil-modules}
		The quadruple $(\ms M_j,\Fil^h\ms M_j,\vi_{h,j},\nabla_j)$ is an object of $\Mod^{\vi,h,\nabla,\mathrm{proj}}(S_{L_j})$.
	\end{lemma}
	\begin{proof}
		The module $\ms M_j$ is finite projective. Put $Q=\ms M/\Fil^h\ms M$. Lemma \ref{lem:completed-filtered-base-change} gives
		\[
		\ms M_j/\Fil^h\ms M_j\simeq S_{L_j}\widehat\otimes_{S_R}Q
		\simeq\mf S_{L_j}\otimes_{\mf S_R}Q.
		\]
		Tensoring a finite projective resolution of $Q$ along the flat map $\mf S_R\to\mf S_{L_j}$ proves the required projective-dimension bound. Lemma \ref{lem:breuil-shilov-base-change}, together with closedness of $\Fil^h\ms M_j$, gives $(\Fil^hS_{L_j})\ms M_j\subseteq\Fil^h\ms M_j$.
		
		The image generation of $\vi_{h,j}(\Fil^h\ms M_j)$ is easily checked on a finite set of generators, and the compatibility axiom for $\vi_{h,j}$ with $\Fil^hS\ms M$ can be checked on simple tensors and extends by continuity. Integrability follows from the base-change formula for the connection, and quasi-nilpotence follows by pulling back the HPD-stratification, whose associated connection is $\nabla_j$ by Lemma \ref{lem:connection-shilov-base-change}. Griffiths transversality and Frobenius horizontality can also be checked on elementary tensors by the corresponding identities for $\ms M$ and the scalar Breuil rings; for transversality, this also uses the density of the image of $S_{L_j}\otimes_{S_R}\Fil^1S_R$ in $\Fil^1S_{L_j}$. 
	\end{proof}
	We write the resulting functor $(\ms M,\Fil^h\ms M,\vi_h,\nabla)\mapsto(\ms M_j,\Fil^h\ms M_j,\vi_{h,j},\nabla_j)$ as
	\[\iota_j^*:\Mod^{\vi,h,\nabla,\mathrm{proj}}(S_R)\to\Mod^{\vi,h,\nabla,\mathrm{proj}}(S_{L_j}).\]
	Pullback along $\iota_j$ defines functors on prismatic crystals and on the corresponding Breuil realizations; we denote both functors by $\iota_j^*$.
	\begin{lemma}\label{lem:breuil-realization-commutes-with-base-change}
		The Breuil realization functor commutes with base change along Shilov points, i.e. the diagram
		\[\begin{tikzcd}
			\Vect^{\vi,h}((X,M_X)_\Prism)\ar[r,"\mathbb M_{\mathrm{Breuil}}"]\ar[d,swap,"\iota_j^*"]&\ar[d,"\iota_j^*"]\Mod^{\vi,h,\nabla,\mathrm{proj}}(S_R)\\
			\Vect^{\vi,h}((\Delta_j,M_{\Delta_j})_\Prism)\ar[r,"\mathbb M_{\mathrm{Breuil}}"]&\Mod^{\vi,h,\nabla,\mathrm{proj}}(S_{L_j})
		\end{tikzcd}\]
		commutes.
	\end{lemma}
	\begin{proof}
		This follows from Lemmas \ref{lem:kisin-fil-flat-base-change}, \ref{lem:base-change-for-breuil-modules}, and \ref{lem:connection-shilov-base-change}; compatibility with Frobenius is immediate from the base-change formula.
	\end{proof}
	\begin{definition}
		Let $(\ms M,\Fil^h\ms M,\vi_h,\nabla)\in\Mod^{\vi,h,\nabla,\mathrm{proj}}(S)$. Set $\ms D(\ms M):=\ms M$, $\vi_{\ms D(\ms M)}:=c_1^{-h}\vi_h(E(u)^h-)$, and $\eta_{\ms D(\ms M)}:=\eta$ where $\eta:s_0^*\ms M\to s_1^*\ms M$ is the HPD-stratification associated to the integrable connection $\nabla$. The triple
		\[(\ms D(\ms M),\vi_{\ms D(\ms M)},\eta_{\ms D(\ms M)})\]
		defines an object of $\Vect^{\vi}((X_1,M_{X_1})_{\mathrm{CRIS}})$. Write $\ms M$ for the object of $\Mod^{\vi,h,\nabla,\mathrm{proj}}(S)$ and $\ms D(\ms M)$ for the resulting triple as described. We denote the resulting functor $\Mod^{\vi,h,\nabla,\mathrm{proj}}(S)\to\Vect^\vi((X_1,M_{X_1})_{\mathrm{CRIS}})$ by $\ms D$.
	\end{definition}
	\begin{proposition}\label{prop:breuil-vs-crystalline-realization}
		On $\Vect^{\vi,h}((X,M_X)_\Prism)$, there is a natural isomorphism of functors
		\[
		\ms D\circ\mathbb M_{\mathrm{Breuil}}
		\xrightarrow{\sim}
		D_{\mathrm{cris}}
		\]
		with values in $\Vect^\vi((X_1,M_{X_1})_{\mathrm{CRIS}})$. Consequently, there is a natural isomorphism
		\[
		\bigl(\ms D\circ\mathbb M_{\mathrm{Breuil}}\bigr)[p^{-1}]
		\xrightarrow{\sim}
		D_{\mathrm{isoc}}
		\]
		with values in $\Vect^\vi_\Q((X_1,M_{X_1})_{\mathrm{CRIS}})$.
	\end{proposition}
	\begin{proof}
		Fix an effective prismatic $F$-crystal $\mc E_\Prism$ of height at most $h$, and write
		\[
		\mathbb M_{\mathrm{Breuil}}(\mc E_\Prism)
		=
		(\ms M,\Fil^h\ms M,\vi_h,\nabla).
		\]
		The integral crystalline realization $D_{\mathrm{cris}}(\mc E_\Prism)$ is the $F$-crystal determined by the triple $(\ms M,\vi_{\ms M},\eta)$, where $\eta:S^{(1)}\otimes_{s_0,S}\ms M\xrightarrow{\sim}S^{(1)}\otimes_{s_1,S}\ms M$ is obtained by evaluating $\mc E_\Prism$ on the two projections. By construction of the Breuil realization, the connection $\nabla$ corresponds to this same HPD-stratification $\eta$. It remains to compare the integral Frobenii. By the definition of the divided Frobenius on $\mathbb M_{\mathrm{Breuil}}(\mc E_\Prism)$, for $m\in\ms M$ one has
		\[
		\vi_h(E(u)^hm)
		=
		p^{-h}\vi_{\ms M}(E(u)^hm)
		=
		p^{-h}\vi(E(u))^h\vi_{\ms M}(m)
		=
		c_1^h\vi_{\ms M}(m).
		\]
		Therefore the Frobenius $c_1^{-h}\vi_h(E(u)^h-)$ defining $\ms D(\ms M)$ is precisely $\vi_{\ms M}$. This proves the first isomorphism as an isomorphism of $F$-crystals. The second follows by inverting $p$ and using the natural identification $D_{\mathrm{cris}}(\mc E_\Prism)[p^{-1}]\simeq D_{\mathrm{isoc}}(\mc E_\Prism)$.
	\end{proof}

	\section{Functors to Galois representations}\label{sec:functors-to-gal-reps}
	Let $(X,M_X)$ be a small affine or the log formal spectrum of a CDVR. We write
	\[
	(\mf S,(E),M_{\Spf\mf S}),\quad
	(S,(p),M_{\Spf S}),\quad
	(\Ainf,(E),M_{\Spf\Ainf}),\quad\text{and}\quad
	(\Acris,(p),M_{\Spf\Acris})
	\]
	for the associated Breuil--Kisin, Breuil, $\Ainf$, and $\Acris$ log prisms, respectively. Here $E$ denotes $E(u)$ in the small affine case and $E_L(u)$ in the CDVR case. We drop the subscripts and arguments to treat these two cases simultaneously, but will include them when necessary. Correspondingly, we write $T_{\mf S}$ when a discussion applies to both the small affine and CDVR cases, and reserve $T_{\mf S_R}$ for discussions specific to the small affine case. Results in the CDVR case are essentially known by \cite{moon2024strongly} and \cite{du2024log}, so the novelty applies to the small affine case. We include the CDVR case in our consideration to maintain notational consistency, as well as to make it clear that we can apply our results along the Shilov points which will be necessary to use purity.
	\subsection{The \texorpdfstring{$T_{\mf S}$}{T-S} functor}
	Let $(\mf M,\vi_{\mf M})\in\Mod^{\vi,h}(\mf S_R)$. Endow the module $W(\overline{R}^\flat)\otimes_{\mf S}\mf M$ with the $\vi$-action $\vi(a\otimes m) := \vi(a)\otimes\vi_{\mf M}(m)$. We define
	\[T_{\mf S}(\mf M):=(W(\overline{R}^\flat[(\pi^\flat)^{-1}])\otimes_{\mf S}\mf M)^{\vi = 1}.\]
	We also extend the $\vi_h:\Fil^h\mf M^*\to\mf M^*$ map semilinearly to $\vi_h:W(\overline{R}^\flat)\otimes_{\mf S_R}\Fil^h\mf M^*\to W(\overline{R}^\flat)\otimes_{\mf S_R}\mf M^*$ via $\vi_h(a\otimes m) = \vi(a)\otimes\vi_h(m)$, and set
	\[T_{\mf S}^h(\mf M):=(W(\overline{R}^\flat)\otimes_{\mf S_R}\Fil^h\mf M^*)^{\vi_h = 1}.\]
	We have $G_{R_\infty}$-actions on $T_{\mf S}(\mf M)$ and $T_{\mf S}^h(\mf M)$ given by $g\cdot (a\otimes m):= g(a)\otimes m$ for $g\in G_{R_\infty}$. This is well defined because $G_{R_\infty}$ fixes the image of $\mf S_R$ in $W(\overline{R}^\flat)$.
	\begin{lemma}\label{lem:tsh-and-ts-h}
		Let $\mf M\in\Mod^{\vi,h,\mathrm{proj}}(\mf S_R)$, and set
		\[
		\mc M:=\mc O_{\mc E_R}\otimes_{\mf S_R}\mf M.
		\]
		There are natural $G_{R_\infty}$-equivariant isomorphisms
		\[
		T_{\mf S_R}^h(\mf M)(-h)
		\xrightarrow{\sim}
		T_{\mf S_R}(\mf M)
		\xrightarrow{\sim}
		T_{\mc O_{\mc E_R}}(\mc M).
		\]
		The analogous statement holds over a CDVR $\mc O_L$, with
		$\mf S_R$, $\mc O_{\mc E_R}$, and $G_{R_\infty}$ replaced by
		$\mf S_L$, $\mc O_{\mc E_L}$, and $G_{L_\infty}$, respectively.
	\end{lemma}
	\begin{proof}
		For the second isomorphism, Theorem \ref{thrm:semistable-etale-phi-modules} gives a $\vi$-equivariant isomorphism $\widehat{\mc O}_{\mc E_R}^{\mathrm{unr}}\otimes_{\mc O_{\mc E_R}}\mc M\simeq \widehat{\mc O}_{\mc E_R}^{\mathrm{unr}}\otimes_{\Z_p}T_{\mc O_{\mc E_R}}(\mc M)$; extend scalars to $W(\overline R^\flat[(\pi^\flat)^{-1}])$ and use $W(\overline R^\flat[(\pi^\flat)^{-1}])^{\vi=1}=\Z_p$. We prove
		the first. The CDVR case is just the argument below on a single local factor, so we only address the small affine case explicitly. Retain the notation
		\[
		A=W(\overline R^\flat),\quad
		B=W\bigl(\overline R^\flat[(\pi^\flat)^{-1}]\bigr),\quad
		C=\prod_{\mf P\in\mc P}
		W(\mc O_{\overline{L(\mf p)}}^\flat),\quad\text{and}\quad
		D=\prod_{\mf P\in\mc P}
		W(\overline{L(\mf p)}^\flat)
		\]
		introduced before Lemma \ref{lem:period-module-intersection}. Since $\Fil^h\mf M^*$ is finite projective over $\mf S_R$ and
		$E^h\mf M^*\subseteq \Fil^h\mf M^*$, we have that
		\begin{equation}\label{eq:filtered-module-over-laurent-witt}
			B\otimes_{\mf S_R}\Fil^h\mf M^*
			=
			B\otimes_{\mf S_R}\mf M^*.
		\end{equation}
		The linearized Frobenius induces a Frobenius-equivariant isomorphism $
		1\otimes\Phi_{\mf M}:
		B\otimes_{\mf S_R}\mf M^*
		\xrightarrow{\sim}
		B\otimes_{\mf S_R}\mf M$. We may therefore identify $T_{\mf S_R}(\mf M)$ with $
		\left(B\otimes_{\mf S_R}\mf M^*\right)^{\vi=1}$. As in the proof of \cite[Lem. 6.11]{li2023comparison}, choose
		$\mf t\in W(\mc O_{\overline K}^\flat)$, nonzero modulo $p$, satisfying $
		\vi(\mf t)=a_0^{-1}E(u)\mf t$, and put $\beta:=\vi(\mf t)$. In particular, $\vi(\beta) = \vi(a_0^{-1}E(u))\beta$. The element $\beta$ is a unit in $B$. Indeed, reduction modulo $p$
		gives $\overline{\mf t}^{\,p-1}
		=
		\overline{a_0}^{-1}u^e$. Since $u=\pi^\flat$ is invertible in $\overline R^\flat[(\pi^\flat)^{-1}]$, both $\overline{\mf t}$ and $\overline\beta=\overline{\mf t}^{\,p}$ are units there. 
		
		Now fix $x\in B\otimes_{\mf S_R}\Fil^h\mf M^*$. Then by definition of $\vi_h$, we have
		\[
		\vi_h(x)=x
		\quad\Longleftrightarrow\quad
		\vi(x)
		=
		\left(\frac{\vi(\beta)}{\beta}\right)^h x
		\quad\Longleftrightarrow\quad
		\vi\left(\frac{x}{\beta^h}\right)
		=
		\frac{x}{\beta^h}.
		\]
		Hence, dividing by $\beta^h$ defines an injective map
		\begin{equation}\label{eq:filtered-to-laurent-fixed-vectors}
			T_{\mf S_R}^h(\mf M)
			\longrightarrow
			\left(B\otimes_{\mf S_R}\mf M^*\right)^{\vi=1}(h).
		\end{equation}
		We claim this is surjective. Fix 
		$y\in
		\left(B\otimes_{\mf S_R}\mf M^*\right)^{\vi=1}$ and set $x = \beta^hy$. By \eqref{eq:filtered-module-over-laurent-witt},
		$x\in B\otimes_{\mf S_R}\Fil^h\mf M^*$, and the preceding calculation shows that $\vi_h(x)=x$. For $\mf P\in\mc P$, put
		\[
		\mf M_{\mf p}
		:=
		\mf S_{L(\mf p)}\otimes_{\mf S_R}\mf M,
		\quad\text{and}\quad
		\Fil^h\mf M_{\mf p}^*:=\mf S_{L(\mf p)}\otimes_{\mf S_R}\Fil^h\mf M^*.
		\]
		Then \cite[Lem. 6.11(1)]{li2023comparison}, whose proof applies verbatim in the imperfect residue field case, is the isomorphism
		\[
		\left(
		W(\mc O_{\overline{L(\mf p)}}^\flat)\otimes_{\mf S_{L(\mf p)}}
		\Fil^h\mf M^*_{\mf p}
		\right)^{\vi_h=1}
		\xrightarrow{\ \sim\ }
		\left(
		W(\overline{L(\mf p)}^\flat)\otimes_{\mf S_{L(\mf p)}}
		\mf M_{\mf p}^*
		\right)^{\vi=1}(h),
		\quad
		z\longmapsto\frac{z}{\beta^h}.
		\]
		In particular, the image of $\beta^hy=x$ in the $\mf P$-factor of
		$D\otimes_{\mf S_R}\Fil^h\mf M^*$ belongs to $
		W(\mc O_{\overline{L(\mf p)}}^\flat)\otimes_{\mf S_{L(\mf p)}}
		\Fil^h\mf M^*_{\mf p}$.
		Hence
		\[
		x\in
		\left(B\otimes_{\mf S_R}\Fil^h\mf M^*\right)
		\cap
		\left(C\otimes_{\mf S_R}\Fil^h\mf M^*\right)
		\subseteq D\otimes_{\mf S_R}\Fil^h\mf M^*.
		\]
		Lemma \ref{lem:period-module-intersection} then implies $x\in A\otimes_{\mf S_R}\Fil^h\mf M^*$. Since $\vi_h(x)=x$, we have $x\in T_{\mf S_R}^h(\mf M)$, and its
		image under \eqref{eq:filtered-to-laurent-fixed-vectors} is $y$, proving that \eqref{eq:filtered-to-laurent-fixed-vectors} is an isomorphism.
		
		It remains to check the Tate twist. As in
		\cite[Lem. 6.11]{li2023comparison}, we set $\mf c=
		\prod_{n\geq1}
		\vi^n\left(\frac{a_0^{-1}E(u)}{p}\right)$, which is a unit in $\Acris$. After scaling $\mf t$ by an element of $\Z_p^\times$, we have that $
		t=\log[\epsilon]=\mf c\beta$. Every $g\in G_{R_\infty}$ fixes $u=[\pi^\flat]$ and the coefficients of $E(u)$, and its action commutes with Frobenius. Thus $g(\mf c)=\mf c$ and $
		\frac{g(\beta)}{\beta}
		=
		\frac{g(t)}{t}
		=
		\chi_{\mathrm{cyc}}(g)$. It follows that $x\mapsto x/\beta^h$ is $G_{R_\infty}$-equivariant after twisting the target by $(h)$, and thus
		\[
		T_{\mf S_R}^h(\mf M)
		\xrightarrow{\sim}
		T_{\mf S_R}(\mf M)(h),
		\]
		which proves the first asserted isomorphism after twisting by $(-h)$.
	\end{proof}
	\begin{lemma}\label{lem:fil-exact-sequence-kisin-level}
		Let $\mf M_i\in\Mod^{\vi,h}(\mf S)$ for $i= 1,2,3$ and
		\[0\to\mf M_1\to\mf M_2\to\mf M_3\to 0\]
		be a short exact sequence in $\Mod^{\vi,h}(\mf S)$. Suppose that $\mf M_3$ lies in $\Mod^{\vi,h,\mathrm{proj}}(\mf S)$ or $\Mod^{\vi,h,\mathrm{tor}}(\mf S)$. Then the sequence
		\begin{equation}\label{eq:fil-exact-seq-tensor-ainf}
			0\to\Ainf\widehat\otimes_{\mf S}\Fil^h\mf M_1^*\to\Ainf\widehat\otimes_{\mf S}\Fil^h\mf M_2^*\to\Ainf\widehat\otimes_{\mf S}\Fil^h\mf M_3^*\to0
		\end{equation}
		is exact.
	\end{lemma}
	\begin{proof}
		The sequence $0\to\Fil^h\mf M_1^*\to\Fil^h\mf M_2^*\to\Fil^h\mf M_3^*\to0$ is exact by \cite[Lem. 6.9]{li2023comparison}, which is an immediate consequence of the isomorphism $\Fil^h\mf M_i^*\simeq\mf M_i$. Thus exactness of \eqref{eq:fil-exact-seq-tensor-ainf} before completion follows from the vanishing of $\Tor_1^{\mf S}(\Fil^h\mf M_3^*,\Ainf)$, which is clear when $\mf M_3$ is projective, and follows in the second case by d\'{e}vissage because $\Ainf$ is $p$-torsion-free. Completion preserves exactness, since the sequence splits in the first case and its last term is killed by a power of $p$ in the second (\cite[Tag 0BNG]{stacks-project}).
	\end{proof}
	\subsection{The \texorpdfstring{$T_{\mathrm{cris}}$}{T-cris} functor}
	Let $\ms M\in{}'\Mod^{\vi,h}(S)$. We extend the divided Frobenius $\vi_h:\Fil^h\ms M\to \ms M$ to
	\[\vi_h:\Acris\widehat\otimes_{S}\Fil^h\ms M\to\Acris\widehat\otimes_{S}\ms M:a\otimes m\mapsto \vi(a)\otimes\vi_h(m).\]
	We use the same notation as there should be no confusion in context. Set
	\[T_{\mathrm{cris}}(\ms M):=(\Acris\widehat\otimes_{S}\Fil^h\ms M)^{\vi_h = 1} = \{x\in\Acris\widehat\otimes_{S}\Fil^h\ms M\st\vi_h(x) = x\},\]
	where $x$ on the right-hand side denotes the image of $x$ in $\Acris\widehat\otimes_S\ms M$; we use the same convention for $T_{\mf S}^h$.
	\begin{lemma}\label{lem:tor-vanishing-breuil-mod-p}
		The complex $\Ainf\otimes_{\mf S}^{\mathbf L}(S/p)$ is concentrated in degree zero, i.e. $\Tor_i^{\mf S}(\Ainf,S/p) = 0$ for any $i\geq 1$.
	\end{lemma}
	\begin{proof}
		We briefly recall the argument that $S/p$ is free over $\mf S/(p,E^p)$. Since $
		E^p=p!\gamma_p(E)=0$ in $S/p$, the map $\mf S/p\to S/p$ factors through $\mf S/(p,E^p)$. As a module over $\mf S/(p,E^p)$, the ring $S/p$ has basis $\prod_{i\geq1}\gamma_{p^i}(E)^{a_i}$ for $0\leq a_i<p$ and all but finitely many $a_i$ vanish. Indeed, if
		$n=\sum_{i\geq0}a_ip^i$ is the base-$p$ expansion of $n$, then
		the divided-power multiplication identities give $\gamma_n(E) = u_nE^{a_0}\prod_{i\geq1}\gamma_{p^i}(E)^{a_i}$ where $u_n\in\F_p^\times$. This gives the stated basis.
		
		Now $(p,E^p)$ is a regular sequence on both $\mf S$ and $\Ainf$ (Lemma \ref{lem:reg-sequence}). Thus the Koszul complex $K_{\mf S}(p,E^p)$ is a finite free
		resolution of $\mf S/(p,E^p)$, while
		\[
		\Ainf\otimes_{\mf S}K_{\mf S}(p,E^p)
		=
		K_{\Ainf}(p,E^p)
		\]
		is exact in positive degrees. Here we use that a regular sequence
		is Koszul-regular; see \cite[Tag 062F]{stacks-project}. It follows that
		\[
		\Ainf\otimes_{\mf S}^{\mathbf L}\mf S/(p,E^p)
		\simeq
		\Ainf/(p,E^p),
		\]
		and thus
		\[
		\Ainf\otimes_{\mf S}^{\mathbf L}(S/p)
		\simeq
		\Ainf/(p,E^p)\otimes_{\mf S/(p,E^p)}^{\mathbf L}(S/p),
		\]
		where the final derived tensor product is underived because $S/p$
		is free over $\mf S/(p,E^p)$.
	\end{proof}
	\begin{lemma}\label{lem:fil-exact-sequence-breuil-lvl}
		Let $\ms M_i\in{}'\Mod^{\vi,h}(S)$, $i=1,2,3$, and suppose $\ms M_3$ fits into a short exact sequence
		\[0\to\ms M_1\to\ms M_2\to\ms M_3\to 0\]
		in ${}'\Mod^{\vi,h}(S)$ where $\ms M_1,\ms M_2\in\Mod^{\vi,h,\mathrm{proj}}(S)$ and $\ms M_3\in\Mod^{\vi,h,\mathrm{tor}}(S)$ is killed by $p^n$. Then $\Tor_1^S(\Fil^h\ms M_3,\Acris) = 0$. In particular, the sequence
		\[
		0\to\Acris\widehat\otimes_S\Fil^h\ms M_1\to\Acris\widehat\otimes_S\Fil^h\ms M_2\to\Acris\widehat\otimes_S\Fil^h\ms M_3\to 0
		\]
		is exact.
	\end{lemma}
	\begin{proof}
		Set $F_i=\Fil^h\ms M_i$, and $Q_i=\ms M_i/F_i$. By definition, we have short exact sequences on both the underlying modules and their $F_i$-submodules. The snake lemma therefore gives
		\[
		0\longrightarrow Q_1\longrightarrow Q_2\longrightarrow Q_3\longrightarrow0.
		\]
		For $i=1,2$, the definition gives a finite projective $\mf S$-resolution of $Q_i$ of length at most one. Since $E$ is regular on $\Ainf$, Lemma \ref{lem:quotient-pd-tor} gives $\Tor_j^{\mf S}(\Ainf,Q_i)=0$ for $i = 1,2$ and every $j\geq 1$. The quotient sequence therefore gives $\Tor_j^{\mf S}(\Ainf,Q_3)=0$ for $j\geq 2$. On the other hand, $\Tor_1^{\mf S}(\Ainf,\ms M_3)=0$ by Lemma \ref{lem:tor-vanishing-breuil-mod-p} and d\'{e}vissage through the defining torsion filtration. Applying Tor to $0\to F_3\to\ms M_3\to Q_3\to0$ now proves
		\begin{equation}\label{eq:tor-vanishing-fil-h-ainf}
			\Tor_1^{\mf S}(\Ainf,F_3)=0.
		\end{equation}
		For clarity, the comparison with Tor over $S$ uses the finite-level form of the completed period-ring base change in Lemma \ref{lem:period-completed-base-change}. Write $S_n=S/p^n$. Lemma \ref{lem:tor-vanishing-breuil-mod-p}, induction on $n$, and Lemma \ref{lem:period-completed-base-change} give
		\[
		\Ainf\otimes_{\mf S}^{\mathbf L}S_n\simeq\Ainf\otimes_{\mf S}S_n\simeq\Acris/p^n.
		\]
		Since $\Acris$ is $p$-torsion-free, also $\Acris\otimes_S^{\mathbf L}S_n\simeq\Acris/p^n$. The module $F_3$ is killed by $p^n$, so associativity gives
		\[
		\Acris\otimes_S^{\mathbf L}F_3
		\simeq(\Acris/p^n)\otimes_{S_n}^{\mathbf L}F_3
		\simeq\Ainf\otimes_{\mf S}^{\mathbf L}F_3.
		\]
		Together with \eqref{eq:tor-vanishing-fil-h-ainf}, this proves the asserted Tor vanishing. Tensoring $F_\bullet$ with $\Acris$ gives the short exact sequence
		\[0\to\Acris\otimes_S F_1\to\Acris\otimes_S F_2\to\Acris\otimes_S F_3\to 0.\]
		The third term is killed by $p^n$, hence completion preserves the exactness (\cite[Tag 0BNG]{stacks-project}), i.e.
		\[
		0\longrightarrow
		\Acris\widehat\otimes_SF_1
		\longrightarrow
		\Acris\widehat\otimes_SF_2
		\longrightarrow
		\Acris\widehat\otimes_SF_3
		\longrightarrow0,
		\]
		is exact as needed.
	\end{proof}
	The following lemma is a technical input to the subsequent proposition.
	\begin{lemma}\label{lem:artin-schreier-witt}
		Set $B:=W(\overline{R}^\flat[(\pi^\flat)^{-1}])$. Let $\mc N$ be a finite $B$-module and let $\Phi:\mc N\to\mc N$ be a $\vi_B$-semilinear map whose linearization is an isomorphism. Suppose that either
		\begin{enumerate}[label=(\alph*),font=\upshape]
			\item $\mc N$ is finite projective over $B$; or
			\item $\mc N$ is killed by a power of $p$ and admits a finite filtration by $\Phi$-stable submodules whose successive quotients are killed by $p$ and finite projective over $B/(p)$.
		\end{enumerate}
		Then $\Phi-1:\mc N\longrightarrow\mc N$ is surjective.
	\end{lemma}
	\begin{proof}
		Write $\overline B:=B/p=\overline{R}^\flat[(\pi^\flat)^{-1}]$. We first treat the case where $p\mc N=0$ and $\mc N$ is finite projective over $\overline B$. For any $y\in\mc N$, the solutions of
		\[
		\Phi(x)-x=y
		\]
		form a finite \'{e}tale cover of $\Spec(\overline B)$. Indeed, locally on $\Spec(\overline B)$, after choosing a basis of $\mc N$, the equation has the form
		\[
		A X^{[p]}-X=Y,
		\quad\text{for } A\in\operatorname{GL}_d(\overline B).
		\]
		The corresponding algebra is finite because $A$ is invertible, and it is \'{e}tale because its Jacobian matrix is $-I_d$. Now $\overline B$ is the tilt of $\widehat{\overline R}[p^{-1}]$, so by \cite[Thm. 5.25, Thm. 7.9(iii)]{scholze2012perfectoid} and \cite[Prop.~5.4.54]{gabber2003almost}, its finite \'{e}tale covers correspond to those of $\overline R[p^{-1}]$, which split by construction of $\overline R$. Hence the displayed equation has a solution in $\mc N$. Surjectivity is stable under extensions of $\vi$-modules, proving case (b). Case (a) follows by successive approximation, since $\mc N$ is $p$-adically complete. 
	\end{proof}
	The following is the direct analogue of \cite[Lem. 6.11, Prop. 6.12]{li2023comparison}. For part (a), we reduce to the statement of \ti{loc. cit.} using the ring-theoretic and module-theoretic purity statements in Lemmas \ref{lem:purity} and \ref{lem:period-module-intersection}; for part (b), the argument is essentially that of \ti{loc. cit.}, but we write it out in more detail, since \cite{li2023comparison} only treats torsion modules, where one can reduce to the case killed by $p$. This also clarifies the lifting step in the projective case.
	\begin{proposition}\label{prop:exactness-of-ts-functors}
		Let $\mf M$ belong to $\Mod^{\vi,h,\mathrm{proj}}(\mf S)$ or $\Mod^{\vi,h,\mathrm{tor}}(\mf S)$, let $\ms M\in{}'\Mod^{\vi,h}(S)$ be its associated Breuil module, and let $\mc M = \mc O_{\mc E_R}\otimes_{\mf S}\mf M$ be the associated \'{e}tale $\vi$-module. The following hold:
		\begin{enumerate}[label=(\alph*),font=\upshape]
			\item The sequence
			\[0\to T_{\mf S}^h(\mf M)\to\Ainf\widehat\otimes_{\mf S}\Fil^h\mf M^*\xrightarrow{\vi_h-1}\Ainf\widehat\otimes_{\mf S}\mf M^*\to 0\]
			is exact.
			\item The sequence
			\[0\to T_{\mathrm{cris}}(\ms M)\to\Acris\widehat\otimes_S\Fil^h\ms M\xrightarrow{\vi_h-1}\Acris\widehat\otimes_S\ms M\to 0\]
			is exact.
		\end{enumerate}
	\end{proposition}
	\begin{proof}
		(a) The CDVR case is \cite[Lem. 6.11(2)]{li2023comparison}, so we work over a small affine. We use the notation of the proof of Lemma \ref{lem:tsh-and-ts-h}, and write $\delta_\Lambda:=\vi_{h,\Lambda}-1$ for $\Lambda\in\{A,B,C,D,W(\mc O^\flat_{\overline{L(\mf p)}}),W(\overline{L(\mf p)}^\flat)\}$. We will sometimes drop the $\Lambda$-subscript if it is clear from context.
		Now \cite[Lem. 6.11(2)]{li2023comparison} gives the surjectivity of each
		\[\delta:W(\mc O^\flat_{\overline{L(\mf p)}})\otimes_{\mf S_{L(\mf p)}}\Fil^h\mf M^*_{\mf p}\to W(\mc O^\flat_{\overline{L(\mf p)}})\otimes_{\mf S_{L(\mf p)}}\mf M^*_{\mf p}.\] Moreover, the integrality argument in the proof of the same lemma, applied to each Shilov factor, gives
		\[
		\ker\!\left(
		\delta_D:D\otimes_{\mf S_R}\Fil^h\mf M^*
		\longrightarrow D\otimes_{\mf S_R}\mf M^*
		\right)
		\subseteq C\otimes_{\mf S_R}\Fil^h\mf M^*.
		\]
		For a torsion object these two conclusions follow by d\'{e}vissage from the case killed by $p$: the defining Frobenius-stable filtration remains exact after each of the displayed base changes, its successive quotients are finite projective in characteristic $p$, and surjectivity of $\delta_C$ together with the asserted kernel containment is preserved under extensions. Thus the preceding assertions hold for both projective and torsion $\mf M$.
		Since $E$ is invertible in $B$, we have
		\[
		B\otimes_{\mf S_R}\Fil^h\mf M^*
		=B\otimes_{\mf S_R}\mf M^*
		\simeq B\otimes_{\mc O_{\mc E_R}}\mc M.
		\]
		Under this identification,
		\[
		\vi_h(b\otimes m)
		=
		\vi_B(b)\otimes\frac{\vi_{\mc M}(m)}{\vi((a_0^{-1}E(u))^h)}.
		\]
		This is the Frobenius of $B\otimes_{\mc O_{\mc E_R}}\mc M$ multiplied by $\vi(a_0^{-1}E(u))^{-h}$. Since $a_0$ and $E(u)$ are units in $B$, its linearization is an isomorphism. If $\mf M$ is projective, then $B\otimes_{\mf S_R}\mf M^*$ is finite projective over $B$. If $\mf M$ is torsion, then it admits a Frobenius-stable filtration with successive quotients finite projective over $\mf S_R/(p)$, and after base change the successive quotients are finite projective over $B/(p)$. Lemma \ref{lem:artin-schreier-witt} therefore shows in either case that $\delta_B$ is surjective. Now take $y\in A\otimes_{\mf S_R}\mf M^*$. Choose $x_B\in B\otimes_{\mf S_R}\Fil^h\mf M^*$ and $x_C\in C\otimes_{\mf S_R}\Fil^h\mf M^*$ with $\delta_B(x_B)=\delta_C(x_C)=y$. Then $z:=x_C-x_B$ lies in $\ker(\delta_D)$, hence in $C\otimes_{\mf S_R}\Fil^h\mf M^*$. Therefore $x_B=x_C-z$ lies in both $B\otimes_{\mf S_R}\Fil^h\mf M^*$ and $C\otimes_{\mf S_R}\Fil^h\mf M^*$. The module $\Fil^h\mf M^*$ is finite projective when $\mf M$ is projective, and it has a finite filtration with finite projective $\mf S_R/(p)$-module quotients when $\mf M$ is torsion, since $\Fil^h\mf M^*\simeq\mf M$. Thus Lemma \ref{lem:period-module-intersection} gives
		\[
		\left(B\otimes_{\mf S_R}\Fil^h\mf M^*\right)
		\cap
		\left(C\otimes_{\mf S_R}\Fil^h\mf M^*\right)
		=
		A\otimes_{\mf S_R}\Fil^h\mf M^*.
		\]
		Thus $x_B$ belongs to the source of $\delta_A$ and satisfies $\delta_A(x_B)=y$, proving surjectivity.
		
		(b) It remains to prove the surjectivity of $\vi_{h,\ms M}-1$. We follow the last paragraph of the proof of \cite[Prop. 6.12]{li2023comparison}. Put
		\[
		P:=\Ainf\widehat\otimes_{\mf S}\Fil^h\mf M^*
		\quad\text{and}\quad
		P_0:=\Ainf\widehat\otimes_{\mf S}\mf M^*,
		\]
		as well as 
		\[
		Q:=\Acris\widehat\otimes_S\Fil^h\ms M
		\quad\text{and}\quad
		Q_0:=\Acris\widehat\otimes_S\ms M.
		\]
		Let $\theta:P\to Q$ (resp. $\theta_0:P_0\to Q_0$) denote the maps induced by the natural map $\Fil^h\mf M^*\to\Fil^h\ms M$ (resp. $\mf M^*\to\ms M$). Recall the elements $\mf c\in\Acris^\times$ from the proof of Lemma \ref{lem:tsh-and-ts-h}, and $c = c_1/\vi(a_0)$ from Remark \ref{rem:divided-frob-factor}. We have that $\vi\left(\frac{a_0^{-1}E}{p}\right) = \frac{\vi(E)}{p\vi(a_0)} = c$, hence
		\[\vi(\mf c) = \vi\left(\prod_{n\geq 1}\vi^n\left(\frac{a_0^{-1}E}{p}\right)\right)=\prod_{n\geq 2}\vi^n\left(\frac{a_0^{-1}E}{p}\right) = c^{-1}\mf c.\]
		Therefore (using Remark \ref{rem:divided-frob-factor}),
		\[\vi_{h,\ms M}(\mf c^h\theta(x)) = \vi(\mf c)^hc^h\theta_0(\vi_{h,\mf M}(x)) = \mf c^h\theta_0(\vi_{h,\mf M}(x))\]
		and hence $\rho:=\mf c^h\theta:P\to Q$ (resp. $\rho_0:=\mf c^h\theta_0:P_0\to Q_0$) are compatible with divided Frobenii, i.e. $\vi_{h,\ms M}\circ\rho = \rho_0\circ\vi_{h,\mf M}$. In particular, setting $\delta_{\mf M}:=\vi_{h,\mf M}-1$ and $\delta_{\ms M}:=\vi_{h,\ms M}-1$, we have
		\[
		\delta_{\ms M}\circ\rho
		=
		\rho_0\circ\delta_{\mf M}.
		\]
		Since $\Acris = \Ainf + \Fil^p\Acris$, Lemma \ref{lem:period-completed-base-change} gives
		\begin{equation}\label{eq:acris-source-decomposition}
			Q_0=\rho_0(P_0)+\Fil^p\Acris\cdot Q_0.
		\end{equation}
		Note that multiplication by the unit $\mf c^h$ does not change the image modulo $\Fil^p\Acris$. Fix $z\in\Fil^p\Acris\cdot Q_0$. By Lemma
		\ref{lem:period-completed-base-change}, $
		\Fil^p\Acris\simeq\Acris\widehat\otimes_S\Fil^pS$, and furthermore $\Fil^pS\cdot\ms M\subseteq\Fil^h\ms M$. Thus, the multiplication map factors as
		\[
		\Acris\widehat\otimes_S(\Fil^pS\cdot\ms M)
		\longrightarrow
		Q
		\longrightarrow
		Q_0,
		\]
		and its image in $Q_0$ is exactly
		$\Fil^p\Acris\cdot Q_0$, since $\ms M$ is finitely generated. Thus $z$ admits a lift
		$\widetilde z\in Q$. Explicitly, for a simple tensor of the form $
		z=a\gamma_j(E([\pi^\flat]))\otimes m$ with $a\in\Acris$, $j\geq p$ and $m\in\ms M$, we can take $\widetilde z=a\otimes\gamma_j(E(u))m\in Q$. Now note that $\vi_h(\gamma_j(E))=\frac{p^{j-h}c_1^j}{j!}$, and that $j-h-v_p(j!)\geq p-1-h$ for $j\geq p$. Set $\lambda:=p-1-h\geq1$; by \eqref{eq:compatibility axiom}, the lift satisfies $\vi_h(\widetilde z)\in p^\lambda Q_0$.
		
		Fix $y\in Q_0$, and put $e_0:=y$. Suppose that we have constructed $x_0,\dots,x_{r-1}\in Q$ so that $x_i\in p^{i\lambda}Q$ and 
		\[e_r:= y - \delta_{\ms M}\left(\sum_{i=0}^{r-1}x_i\right)\in p^{r\lambda}Q_0.\]
		Write $e_r=p^{r\lambda}y_r$ with $y_r\in Q_0$. In view of \eqref{eq:acris-source-decomposition}, we may write $y_r = \rho_0(v_r) + z_r$ with $v_r\in P_0$ and $z_r\in\Fil^p\Acris\cdot Q_0$. By part (a), we may choose $\widetilde{v}_r\in P$ with $\delta_{\mf M}(\widetilde v_r) = v_r$, and by the argument above, we may choose a lift $\widetilde z_r\in Q$ of $z_r$ with $\vi_h(\widetilde z_r)\in p^\lambda Q_0$. Set 
		\[x_r:= p^{r\lambda}(\rho(\widetilde v_r)-\widetilde z_r)\in p^{r\lambda}Q.\]
		Then 
		\begin{align*}
			\delta_{\ms M}(x_r) &= p^{r\lambda}(\rho_0(\delta_{\mf M}(\widetilde v_r)) - (\vi_h(\widetilde z_r) - z_r))\\
			&=p^{r\lambda}(\rho_0(v_r) + z_r-\vi_h(\widetilde z_r)) \\
			&= p^{r\lambda}(y_r-\vi_h(\widetilde{z}_r))\\
			&= e_r - p^{(r+1)\lambda}w_r
		\end{align*}
		for some $w_r\in Q_0$. In particular, $e_{r+1}=e_r-\delta_{\ms M}(x_r)\in p^{(r+1)\lambda}Q_0$, which establishes the inductive step. If $\mf M$ is torsion, then the construction terminates. Otherwise the series $x:=\sum_{r\geq0}x_r$ converges in the $p$-adically complete module $Q$, and $e_r\to0$ in $Q_0$. We deduce that $\delta_{\ms M}(x)=y$; in the projective case, this follows by $p$-adic continuity, and of course in the torsion case, the sum is finite and $e_r = 0$ for $r\gg 0$ and we obtain the same result. 
	\end{proof}
	\begin{corollary}\label{cor:exactness-of-realization-functors}
		The following exactness statements hold.
		\begin{enumerate}[label=(\alph*),font=\upshape]
			\item Let
			\[
			0\longrightarrow\mf M_1\longrightarrow\mf M_2\longrightarrow\mf M_3\longrightarrow0
			\]
			be a short exact sequence of Breuil--Kisin modules such that each $\mf M_i$ is projective or torsion. Then
			\[
			0\longrightarrow T_{\mf S}^h(\mf M_1)
			\longrightarrow T_{\mf S}^h(\mf M_2)
			\longrightarrow T_{\mf S}^h(\mf M_3)
			\longrightarrow0
			\]
			is exact.
			\item Let
			\[
			0\longrightarrow\mf M_1\longrightarrow\mf M_2\longrightarrow\mf M_3\longrightarrow0
			\]
			be a short exact sequence of Breuil--Kisin modules
			such that $\mf M_1$ and $\mf M_2$ are projective and
			$\mf M_3$ is torsion. Let
			\[
			0\longrightarrow\ms M_1\longrightarrow\ms M_2\longrightarrow\ms M_3\longrightarrow0
			\]
			be the associated short exact sequence of Breuil
			modules. Then
			\[
			0\longrightarrow T_{\mathrm{cris}}(\ms M_1)
			\longrightarrow T_{\mathrm{cris}}(\ms M_2)
			\longrightarrow T_{\mathrm{cris}}(\ms M_3)
			\longrightarrow0
			\]
			is exact.
		\end{enumerate}
	\end{corollary}
	\begin{proof}
		For part (a), Lemma \ref{lem:fil-exact-sequence-kisin-level} gives an exact sequence
		\[
		0\to\Ainf\widehat\otimes_{\mf S}\Fil^h\mf M_1^*
		\to\Ainf\widehat\otimes_{\mf S}\Fil^h\mf M_2^*
		\to\Ainf\widehat\otimes_{\mf S}\Fil^h\mf M_3^*\to0.
		\]
		The corresponding sequence formed from the unfiltered modules $\Ainf\widehat\otimes_{\mf S}\mf M_i^*$ is also exact. Indeed, Frobenius on $\mf S$ is flat by Proposition \ref{prop:bk-log-prims-basic-properties}(a), and the possible obstruction before completion is
		\[
		\Tor_1^{\mf S}(\mf M_3^*,\Ainf).
		\]
		This vanishes when $\mf M_3$ is projective, and in the torsion case it vanishes by d\'{e}vissage from the $p$-torsion case because $\Ainf$ is $p$-torsion-free. The maps $\vi_h-1$ therefore give a morphism between these two short exact sequences. By Proposition \ref{prop:exactness-of-ts-functors}(a), all three vertical maps are surjective. The snake lemma now gives the asserted short exact sequence of their kernels, which are the $T_{\mf S}^h(\mf M_i)$.
		
		For part (b), Lemma \ref{lem:fil-exact-sequence-breuil-lvl} gives an exact sequence
		\[
		0\to\Acris\widehat\otimes_S\Fil^h\ms M_1
		\to\Acris\widehat\otimes_S\Fil^h\ms M_2
		\to\Acris\widehat\otimes_S\Fil^h\ms M_3\to0.
		\]
		The corresponding sequence $0\to\Acris\widehat\otimes_S\ms M_1\to\Acris\widehat\otimes_S\ms M_2\to\Acris\widehat\otimes_S\ms M_3\to0$ is exact as well. Indeed, the torsion Breuil module $\ms M_3$ admits a finite filtration whose successive quotients are finite projective over $S/p$, and $\Acris$ is $p$-torsion-free, so $\Tor_1^S(\Acris,\ms M_3)=0$ by d\'{e}vissage. We again obtain a morphism between two short exact sequences whose vertical maps are the maps $\vi_h-1$. These maps are surjective by Proposition \ref{prop:exactness-of-ts-functors}(b), so the snake lemma identifies the resulting short exact sequence of kernels with the asserted sequence of $T_{\mathrm{cris}}$-modules.
	\end{proof}
	\subsection{The comparison in the torsion case}
	We show that the functors to Galois representations in the previous sections are isomorphic when applied to corresponding Breuil--Kisin and Breuil modules via Proposition \ref{prop:equivalence-of-cat-bk-and-b}. This will imply, via comparison to \'{e}tale $\vi$-modules, that the $\Z_p$-module $T_{\mathrm{cris}}(\ms M)$ is finite free.
	Recall the element $\mf c=
	\prod_{n\geq 1}
	\vi^n\left(\frac{a_0^{-1}E(u)}{p}\right)
	\in\Acris^\times$ from the proof of Lemma \ref{lem:tsh-and-ts-h}, as well as $c := \vi(a_0)^{-1}c_1$ from Remark \ref{rem:divided-frob-factor}: we have $\vi(\mf c)=c^{-1}\mf c$. Let $\mf M$ be projective or torsion and let $\ms M\in{}'\Mod^{\vi,h}(S)$ be its associated Breuil module. On $\Fil^h\mf M^*$ one has $\vi_{h,\ms M}(x)
	=
	c^h\vi_{h,\mf M^*}(x)$ (by Remark \ref{rem:divided-frob-factor}). Thus the map
	\begin{equation}\label{eq:rho-comparison-morphism}
		\rho:\Ainf\widehat\otimes_{\mf S}\Fil^h\mf M^*
		\longrightarrow
		\Acris\widehat\otimes_S\Fil^h\ms M,
		\quad x\longmapsto\mf c^h x
	\end{equation}
	is $\vi_h$-compatible. Since $\mf c$ is $G_{R_\infty}$-invariant, $\rho$ is $G_{R_\infty}$-equivariant. The main goal of this section is to show the following.
	\begin{theorem}\label{thrm:comparison-of-galois-reps}
		Let $\mf M\in\Mod^{\vi,h,\mathrm{proj}}(\mf S)$ and $\ms M\in\Mod^{\vi,h,\mathrm{proj}}(S)$ be the associated Breuil module via Proposition \ref{prop:equivalence-of-cat-bk-and-b}. Then the map induced by \eqref{eq:rho-comparison-morphism}
		\[\rho:T_{\mf S}^h(\mf M)\to T_{\mathrm{cris}}(\ms M)\]
		is a $G_{R_\infty}$-equivariant isomorphism.
	\end{theorem}
	We deduce this theorem from the $p$-torsion case.
	\begin{proposition}\label{prop:mod-p-isomorphism}
		Let $\mf M\in\Mod^{\vi,h,\mathrm{tor}}(\mf S)$ be a $p$-torsion object, and let $\ms M\in\Mod^{\vi,h,\mathrm{tor}}(S)$ be the associated Breuil module. Then the map induced by \eqref{eq:rho-comparison-morphism}
		\[\rho:T_{\mf S}^h(\mf M)\to T_{\mathrm{cris}}(\ms M)\]
		is a $G_{R_\infty}$-equivariant isomorphism.
	\end{proposition}
	\begin{proof}
		Recall that $\mf S_{1} = \mf S/p$, $S_1= S/p$, and we use the notation $\Ainfp := \Ainf/p$, and $\Acrisp := \Acris/p$ below. Set $J :=\im(\Fil^p\Acris\to\Acrisp)$. Since $\Acris = \Ainf + \Fil^p\Acris$, the natural map $\Ainfp\to\Acrisp/J$ induces an isomorphism
		\begin{equation}\label{eq:filp-quotient-ainf-acris}
			\Ainf/(p,u^{ep})\simeq\Acris/(p,\Fil^p)\simeq\Acrisp/J.
		\end{equation}
		For simplicity, write 
		\[P_0:=\Ainfp\otimes_{\mf S_1}\mf M^*,\quad\text{and}\quad P:=\im(\Ainfp\otimes_{\mf S_1}\Fil^h\mf M^*\to P_0)\]
		as well as 
		\[Q_0:=\Acrisp\otimes_{S_1}\ms M,\quad\text{and}\quad Q:=\im(\Acrisp\otimes_{S_1}\Fil^h\ms M\to Q_0).\]
		Note that these are the mod $p$ reductions of the analogous modules appearing in the proof of Proposition \ref{prop:exactness-of-ts-functors}(b). The maps defining $P$ and $Q$ are injective. Indeed, $\Ainfp\otimes_{\mf S_1}\Psi_{\mf M}$ is injective because $\Phi_{\mf M}\circ\Psi_{\mf M}=E^h$ and $E$ is a non-zero-divisor on $\Ainfp$, which gives the claim for $P$ and shows that $\Tor_1^{\mf S_1}(\Ainfp,\ms M/\Fil^h\ms M)=0$. The latter is $\Tor_1^{S_1}(\Acrisp,\ms M/\Fil^h\ms M)$ by Lemmas \ref{lem:tor-vanishing-breuil-mod-p} and \ref{lem:period-completed-base-change}, which gives the claim for $Q$. In particular, $T_{\mf S}^h(\mf M) = P^{\vi_h=1}$ and $T_{\mathrm{cris}}(\ms M) = Q^{\vi_h = 1}$. We also consider their reductions by the image of $\Fil^p$; set
		\[\overline{P}:=\im(P\to P_0/u^{ep}P_0) = P/(P\cap u^{ep}P_0)\]
		and 
		\[\overline{Q}:=\im(Q\to Q_0/JQ_0).\] 
		The natural map $\Fil^h\mf M^*\to\Fil^h\ms M$ induces a map $\theta:P\to Q$, and in turn $\bar{\theta}:\overline{P}\to\overline{Q}$. By Lemma \ref{lem:kisin-fil-flat-base-change}(b), \begin{equation}\label{eq:breuil-kisin-filtration}
			\Fil^h\ms M = \Fil^h\mf M^*+(\Fil^pS)\ms M
		\end{equation}
		inside $\ms M$, where we write $\Fil^h\mf M^*$ for its image in $\Fil^h\ms M$. Extending along $\mf S_1\to\Ainfp$ and reducing by $J$ gives $\overline{\theta}:\overline{P}\to\overline{Q}$; in view of \eqref{eq:filp-quotient-ainf-acris}, we have that $\overline{\theta}$ is an isomorphism. We must modify $\theta$ slightly so that it commutes with divided Frobenii: as explained above, $\rho=\mf c^h\theta$ does, and since $\mf c$ is a unit, the induced map $\overline{\rho}:\overline{P}\to\overline{Q}$ is still an isomorphism. The computations below show that $\vi_h(u^{ep}P_0)\subseteq u^{ep}P_0$ and $\vi_h(JQ_0)=0$, so $\vi_h$ induces maps $\overline{P}\to P_0/u^{ep}P_0$ and $\overline{Q}\to Q_0/JQ_0$, and we write $\overline{P}^{\vi_h=1}$ and $\overline{Q}^{\vi_h=1}$ for the elements $\overline x$ with $\vi_h(\overline x)=\overline x$ in these quotients. We obtain a commutative diagram
		\[
		\begin{tikzcd}
			P^{\vi_h=1}\ar[r,"\rho"]\ar[d]
			&Q^{\vi_h=1}\ar[d]\\
			\overline{P}^{\vi_h=1}\ar[r,"\overline{\rho}","\sim"']&\overline{Q}^{\vi_h = 1}
		\end{tikzcd}
		\]
		where the vertical arrows are the natural reduction maps. We show that both vertical arrows are bijective, implying that $\rho$ is bijective.
		
		For the left vertical arrow, note that $u^{eh}P_0\subseteq P$. If $r\geq p$ and $y\in P_0$, semilinearity gives
		\begin{equation}\label{eq:phi-h-contraction-estimate}
			\vi_h(u^{er}y)
			=
			u^{ep(r-h)}\vi_h(u^{eh}y).
		\end{equation}
		Thus $\vi_h$ carries $u^{er}P_0$ into $u^{er'}P_0$, where $r'=p(r-h)$. Starting with $r_0=p$ and defining $r_{n+1}=p(r_n-h)$, the assumption $h\leq p-2$ implies that $r_n\to\infty$.
		
		For injectivity, suppose $x\in P^{\vi_h=1}$ maps to zero in $\overline P$. Then $x\in u^{ep}P_0$, and repeated application of \eqref{eq:phi-h-contraction-estimate}, together with $x=\vi_h(x)$, gives $x\in u^{er_n}P_0$ for every $n$. Since $P_0$ is $u$-adically separated, $x=0$. For surjectivity, take $\overline x\in\overline P^{\vi_h=1}$ and choose a lift $x_0\in P$. Inductively set $x_{n+1}=\vi_h(x_n)$. We have $x_1-x_0=\vi_h(x_0)-x_0\in u^{ep}P_0$, and thus \eqref{eq:phi-h-contraction-estimate} gives $
		x_{n+1}-x_n\in u^{er_n}P_0$ for every $n\geq 0$. Hence $(x_n)$ converges $u$-adically to an element $x\in P$ (recall $u^{eh}P_0\subseteq P$) with $\vi_h(x)=x$, lifting $\overline x$. Thus the left vertical map is bijective.
		
		Next we treat the right vertical map. Since $\overline{\mf c}$ is a unit, extending \eqref{eq:breuil-kisin-filtration} along $\mf S_1\to\Ainfp$ gives
		\[
		Q = \rho(P) + JQ_0
		\]
		and we have $\vi_h(JQ_0) = 0$. Indeed, for $i\geq p$ we have $i-h-v_p(i!)\geq p-1-h\geq 1$, so $\vi_h(\gamma_i(E))$ vanishes modulo $p$. Now suppose  $y\in Q^{\vi_h=1}$ maps to zero in $\overline{Q}$. Then $y\in JQ_0$, and $y = \vi_h(y) = 0$, giving injectivity. The commutativity of the diagram immediately gives that the right vertical is surjective, and putting this all together, we obtain that $\rho$ is an isomorphism.
	\end{proof}
	
	\subsection{Passage from torsion to projective modules}
	\begin{proof}[Proof of Theorem \ref{thrm:comparison-of-galois-reps}]
		Fix $\mf M\in\Mod^{\vi,h,\mathrm{proj}}(\mf S)$, and let $\ms M\in\Mod^{\vi,h,\mathrm{proj}}(S)$ be the associated Breuil module.
		
		The modules $\Ainf\widehat\otimes_{\mf S}\mf M^*$, $\Ainf\widehat\otimes_{\mf S}\Fil^h\mf M^*$, and $\Acris\widehat\otimes_S\ms M$ are $p$-complete, since they are finite projective over $p$-complete rings. Put $Q=\ms M/\Fil^h\ms M$. By Lemmas \ref{lem:projective-quotient} and \ref{lem:quotient-pd-tor}, $\Tor_1^{\mf S}(\Ainf,Q)=0$, and $\Ainf\widehat\otimes_{\mf S}Q$ is $p$-torsion-free and $p$-complete. Here we use regularity of $(p,E)$ on $\Ainf$.
		
		Using the completed period-ring base change of Lemma \ref{lem:period-completed-base-change}, the resulting exact sequence is
		\[
		0\longrightarrow\Acris\widehat\otimes_S\Fil^h\ms M
		\longrightarrow\Acris\widehat\otimes_S\ms M
		\longrightarrow\Ainf\widehat\otimes_{\mf S}Q\longrightarrow0.
		\]
		Its rightmost term is $p$-torsion-free, so reduction modulo $p^n$ is exact on the left for every $n$. Taking inverse limits shows that the leftmost term is $p$-complete, since the middle and rightmost terms are $p$-complete. Finally, the fixed submodules defining $T_{\mf S}^h(\mf M)$ and $T_{\mathrm{cris}}(\ms M)$ are $p$-complete: their defining maps $\vi_h-1$ have $p$-torsion-free targets, so these kernels are $p$-saturated, and limits of compatible elements remain in the kernels.
		
		Consider the short exact sequences
		\[
		0\to\mf M\xrightarrow{p}\mf M\to\mf M/p\to0
		\quad\text{and}\quad
		0\to\ms M\xrightarrow{p}\ms M\to\ms M/p\to0.
		\]
		The second is the Breuil-module sequence associated to the first by Lemma \ref{lem:im-of-phi-h-generates}. Corollary \ref{cor:exactness-of-realization-functors} gives a commutative diagram
		\[\begin{tikzcd}
			0\ar[r]&T_{\mf S}^h(\mf M)\ar[r,"\times p"]\ar[d,"\rho"]&T_{\mf S}^h(\mf M)\ar[r]\ar[d,"\rho"]&T_{\mf S}^h(\mf M/p)\ar[r]\ar[d,"\rho"]&0\\
			0\ar[r]&T_{\mathrm{cris}}(\ms M)\ar[r,"\times p"]&T_{\mathrm{cris}}(\ms M)\ar[r]&T_{\mathrm{cris}}(\ms M/p)\ar[r]&0.
		\end{tikzcd}\]
		The right vertical map is an isomorphism by Proposition \ref{prop:mod-p-isomorphism}. Exactness of the rows therefore shows that the middle vertical map induces an isomorphism
		\[
		T_{\mf S}^h(\mf M)/p
		\xrightarrow{\sim}
		T_{\mathrm{cris}}(\ms M)/p.
		\]
		Both modules are $p$-adically complete and separated, as shown above, and exactness of the rows shows that they are $p$-torsion-free. It follows that the middle vertical map is an isomorphism: injectivity follows by repeatedly dividing an element of its kernel by $p$ and using $p$-adic separatedness, while surjectivity follows by successively lifting a preimage modulo $p^n$ and using $p$-adic completeness. Thus
		\[
		\rho:T_{\mf S}^h(\mf M)\xrightarrow{\sim}T_{\mathrm{cris}}(\ms M),
		\]
		as required.
	\end{proof}
	
	\subsection{Extending the Galois actions}\label{subsec:comparison-galois-actions}
	So far, the $T_{\mf S}$ and $T_{\mathrm{cris}}$ functors are defined on $\Mod^{\vi,h}(\mf S)$ and ${}'\Mod^{\vi,h}(S)$. The resulting $\Z_p$-modules $T_{\mf S}(\mf M)$ and $T_{\mathrm{cris}}(\ms M)$ have $G_{R_\infty}$-actions. We extend the Galois actions to the categories $\DD_{\mf S}^{\mathrm{vb},h}$ and $\Mod^{\vi,h,\nabla,\mathrm{proj}}(S)$ following \cite[\textsection 2.9.2, \textsection 2.9.4]{hokaj2024fontaine}. We state our results for the small affine case, but the same results and proofs hold for the CDVR case as well.
	
	Fix an effective prismatic $F$-crystal of height at most $h$, $(\mc E_\Prism,\vi_{\mc E_\Prism})\in\Vect^{\vi,h}((X,M_X)_\Prism)$. Let $(\mf M,\vi_{\mf M},\eps)$ denote the associated Breuil--Kisin module with descent datum. Recall our notation from Section~\ref{subsec:ainf-and-acris-prisms}. For each $g\in G_R$, let $\iota:\mf S\to\Ainf$ be the inclusion map from Section~\ref{subsec:ainf-and-acris-prisms}, and let $\iota_g = g\circ\iota$ with the usual $G_R$-action on $\Ainf(\overline{R})$. In particular, $\iota_g(T_i) = g([T_i^\flat])$. Set $M:=\Ainf\otimes_{\iota,\mf S}\mf M$ and $M_g:=\Ainf\otimes_{\iota_g,\mf S}\mf M$ and equip them with the semilinear Frobenii $\vi_{\Ainf}\otimes\vi_{\mf M}$. There is a $g$-linear isomorphism 
	\[\tau_g:M\to M_g,\quad a\otimes m\mapsto g(a)\otimes m.\]
	Note that this is well-defined: 
	\[g(a\iota(s))\otimes m = g(a)\iota_g(s)\otimes m = g(a)\otimes sm.\]
	The two maps $\iota,\iota_g:\mf S\to\Ainf$ induce morphisms of log prisms, and therefore determine a map $\kappa_g:\mf S^{(1)}\to\Ainf$. Pulling back the descent datum $\eps$ along $\kappa_g$ yields an $\Ainf$-linear isomorphism $\lambda_g:M\to M_g$. We define the $G_R$-action on $M$ by $g\cdot x:=\lambda_g^{-1}(\tau_g(x))$ for $x\in M$. 
	\begin{lemma}\label{lem:galois-action-well-defined}
		The maps $r_g:=\lambda_g^{-1}\tau_g$ define a semilinear $G_R$-action on $M$ which commutes with Frobenius and is continuous for the $(p,[\pi^\flat])$-adic topology.
	\end{lemma}
	\begin{proof}
		Given any pair of maps $a,b:\mf S\to\Ainf$ inducing morphisms of log prisms, write $\kappa_{a,b}:\mf S^{(1)}\to\Ainf$ for the induced map and $\lambda_{a,b}:M_a\to M_b$ the pullback of the descent datum along $\kappa_{a,b}$. The cocycle condition implies  $\lambda_{a,a} = \id$ and $\lambda_{b,c}\lambda_{a,b} = \lambda_{a,c}$, and for any $g\in G_R$, we have 
		\[
		\tau_g\circ\lambda_{a,b}^{-1}
		=
		\lambda_{a_g,b_g}^{-1}\circ \tau_g.
		\]
		The two occurrences of $\tau_g$ are the evident $g$-linear maps
		between the corresponding base changes, and $a_g:=g\circ a$ and
		$b_g:=g\circ b$. Consequently,
		\[
		r_g\circ r_{g'}
		=\lambda_{\iota,\iota_g}^{-1}\tau_g
		\lambda_{\iota,\iota_{g'}}^{-1}\tau_{g'}=\lambda_{\iota,\iota_g}^{-1}
		\lambda_{\iota_g,\iota_{gg'}}^{-1}\tau_{gg'}
		=\lambda_{\iota,\iota_{gg'}}^{-1}\tau_{gg'}
		=r_{gg'}.
		\]
		The identity $r_1=\id$ follows in the same way. Continuity follows
		from continuity of the action on $\Ainf$ and of the maps obtained by
		pulling back the descent datum. Finally, Frobenius compatibility of
		$\eps$, together with the fact that Frobenius and the $G_R$-action on
		$\Ainf$ commute, shows that every $r_g$ commutes with Frobenius.
	\end{proof}
	We now construct the action on the Breuil realization intrinsically. Let
	$(\ms M,\Fil^h\ms M,\vi_h,\nabla)$ be an object of
	$\Mod^{\vi,h,\nabla,\mathrm{proj}}(S)$. The map
	$\iota:\mf S\to\Ainf$ extends uniquely across the divided-power
	completion to a map $\iota:S\to\Acris$, which we use to form the
	completed tensor products below. In the small affine case, write
	\[
	\nabla(m)=\sum_{j=1}^dN_j(m)\otimes d\log T_j.
	\]
	(The CDVR case is identical, with the coordinates
	$u,X_1,\ldots,X_b$.) For $g\in G_R$, put
	\[
	\ell_j(g):=\log\left(\frac{g([T_j^\flat])}{[T_j^\flat]}\right)
	\in\Fil^1\Acris.
	\]
	The ratio is the Teichm\"uller lift of the compatible system of
	$p$-power roots of unity $g(T_j^\flat)/T_j^\flat$; in particular it
	is a unit even when $T_j$ is not, and its logarithm converges in the
	divided-power ideal of $\Acris$. We have the identities
	\[
	\ell_j(g'g)=\ell_j(g')+g'(\ell_j(g))\quad\text{and}\quad
	\vi(\ell_j(g))=p\ell_j(g).
	\]
	For $J=(j_1,\ldots,j_d)\in\N^d$, write $|J|:=\sum_{k=1}^dj_k$, $J! = \prod_{k=1}^dj_k!$, $N^J:=\prod_{k=1}^dN_k^{j_k}$, and $\gamma_J(\ell(g)):=\prod_{k=1}^d\gamma_{j_k}(\ell_k(g))$. Define
	\begin{equation}\label{eq:galois-action-taylor-formula}
		g(a\otimes m):=\sum_{J\in\N^d}g(a)\gamma_J(\ell(g))\otimes N^J(m).
	\end{equation}
	\begin{lemma}\label{lem:galois-action-commutes-fil-frob}
		The series \eqref{eq:galois-action-taylor-formula} converges and
		defines a continuous semilinear $G_R$-action on
		$\Acris\widehat\otimes_S\ms M$. It preserves the submodule
		\[
		\Acris\widehat\otimes_S\Fil^h\ms M
		\subseteq
		\Acris\widehat\otimes_S\ms M
		\]
		and commutes with $\vi_h$. Consequently, it induces a $G_R$-action
		on $T_{\mathrm{cris}}(\ms M)$ extending its natural
		$G_{R_\infty}$-action.
	\end{lemma}
	\begin{proof}
		We first show that $\ell_j(g)\in E\Acris$ and that $\gamma_n(\ell_j(g))\to0$ $p$-adically as $n\to\infty$, uniformly in $g$. Put $\mu:=[\epsilon]-1$ and $\nu:=\vi^{-1}(\mu)$. Then $\xi:=\mu/\nu=\sum_{i=0}^{p-1}[\epsilon^{1/p}]^i$ generates $\ker(\theta)$, as does $E$, so $\mu\in E\Ainf$. Since $\xi\equiv\nu^{p-1}\bmod{p}$, we have
		\[
		\mu^{p-1}=\xi^{p-1}\nu^{p-1}\equiv\xi^p=p!\,\gamma_p(\xi)\equiv0\bmod{p\Acris}.
		\]
		The element $x:=\mu^{p-1}/p$ lies in $\Fil^1\Acris$, since $\Acris/\Fil^1\Acris$ is $p$-torsion-free, and thus $x^p=p!\,\gamma_p(x)\in p\Acris$. Writing $n=(p-1)q+r$ with $0\leq r<p-1$, we have $v_p(n!)\leq q$, and hence
		\[
		\gamma_n(\mu)=\frac{p^q}{n!}x^q\mu^r\in p^{\lfloor q/p\rfloor}\Acris.
		\]
		Similarly, $v_p(k)\leq\lfloor(k-1)/(p-1)\rfloor$ for $k\geq1$, so the series $C:=\sum_{k\geq1}(-1)^{k-1}\mu^{k-1}/k$ converges in $\Acris$. Since $t=\log[\epsilon]=\mu C$, it follows that $t\in E\Acris$ and that $\gamma_n(t)=C^n\gamma_n(\mu)\to0$. Finally, $g(T_j^\flat)=\epsilon^{a_j(g)}T_j^\flat$ for some $a_j(g)\in\Z_p$, so $\ell_j(g)=a_j(g)t$, and the claim follows. In particular, the series \eqref{eq:galois-action-taylor-formula} converges.
		
		Next, we compare \eqref{eq:galois-action-taylor-formula} with \eqref{eq:taylor-formula-descent}. Let $\eta$ be the HPD-stratification corresponding to $\nabla$ under Proposition \ref{prop:crystals-vs-hpd-vs-connection}, and let $\kappa_{\iota_g,\iota}:S^{(1)}\to\Acris$ be the map induced by the pair $(\iota_g,\iota)$, so that $\kappa_{\iota_g,\iota}(U_j)=g([T_j^\flat])/[T_j^\flat]=\exp(\ell_j(g))$. Let $A_{i,n}$ be the integers defined by $N_j^n=\sum_{i=0}^nA_{i,n}\prod_{k=0}^{i-1}(N_j-k)$. They satisfy the recursion of \cite[Lem. 8.1]{li2023comparison}, so \cite[Lem. 8.2]{li2023comparison} gives $\gamma_i(e^{\ell}-1)=\sum_{n\geq i}A_{i,n}\gamma_n(\ell)$ for $\ell=\ell_j(g)$. As $\gamma_n(\ell_j(g))\to0$, we may exchange the order of summation, one coordinate at a time, to obtain
		\begin{equation}\label{eq:taylor-log-vs-factorial}
			\sum_{J\in\N^d}\gamma_J(\ell(g))\otimes N^J(m)
			=\sum_{J\in\N^d}\gamma_J(\kappa_{\iota_g,\iota}(U)-1)\otimes N^{(J)}(m)
			=(\kappa_{\iota_g,\iota}^*\eta)(1\otimes m).
		\end{equation}
		Since $\kappa_{\iota_g,\iota}^*\eta:\Acris\widehat\otimes_{\iota_g,S}\ms M\to\Acris\widehat\otimes_{\iota,S}\ms M$ is $\Acris$-linear, it carries $1\otimes sm$ to $\iota_g(s)$ times the image of $1\otimes m$. Thus \eqref{eq:galois-action-taylor-formula} respects the tensor
		relations and is $g$-semilinear. Integrability gives $[N_j,N_k]=0$. We compute
		\begin{align*}
			g'\bigl(g(a\otimes m)\bigr)
			&=\sum_{I,J}(g'g)(a)
			g'\bigl(\gamma_I(\ell(g))\bigr)\gamma_J(\ell(g'))
			\otimes N^JN^I(m)\\
			&=\sum_{I,J}(g'g)(a)
			\gamma_I(g'\ell(g))\gamma_J(\ell(g'))
			\otimes N^{I+J}(m)\\
			&=\sum_{K}(g'g)(a)
			\gamma_K(g'\ell(g)+\ell(g'))
			\otimes N^K(m)\\
			&=\sum_K(g'g)(a)\gamma_K(\ell(g'g))
			\otimes N^K(m)=(g'g)(a\otimes m).
		\end{align*}
		The third equality follows from the divided-power binomial identity and the commutativity of the $N_j$. The rearrangement is permitted since $\gamma_n(\ell_j(g))\to0$ and $\gamma_n(\ell_j(g'))\to0$. Since $\ell(1)=0$, the identity element acts trivially. The same convergence estimate on a finite set of generators, together with continuity of the coefficient action and of $g\mapsto\ell(g)$, gives continuity of the $G_R$-action above.
		
		We show that $G_R$ preserves $\Acris\widehat\otimes_S\Fil^h\ms M$. This submodule is $p$-saturated and closed in $\Acris\widehat\otimes_S\ms M$ (see the proof of Theorem \ref{thrm:comparison-of-galois-reps}), so it suffices to consider each term of the Taylor series. Write $\ell_j(g)=Eb_j(g)$ with $b_j(g)\in\Acris$ and put $b(g)^J=\prod_{k=1}^db_k(g)^{j_k}$. The divided-power identities give
		\[
		\gamma_J(\ell(g))
		=b(g)^J\frac{|J|!}{J!}\gamma_{|J|}(E).
		\]
		For $|J|\geq h$, the scalar $\gamma_{|J|}(E)$ belongs to
		$\Fil^hS$, so for $m\in\Fil^h\ms M$ the $J$-term of the Taylor series of $g(a\otimes m)$ reads
		\[
		g(a)\frac{|J|!}{J!}b(g)^J\otimes
		\gamma_{|J|}(E)N^J(m)
		\]
		in $\Acris\widehat\otimes_S\Fil^h\ms M$, because $(\Fil^hS)\ms M\subseteq \Fil^h\ms M$. For $k=|J|<h$, we show that $E^kN^J(\Fil^h\ms M)\subseteq \Fil^h\ms M$ by Griffiths transversality and induction. Let $D_j$ denote the derivation of $S$ underlying $N_j$. If $m\in\ms M$ satisfies $E^km\in \Fil^h\ms M$, then
		\[
		E^{k+1}N_j(m)
		=EN_j(E^km)-kD_j(E)E^km\in\Fil^h\ms M.
		\]
		By Griffiths transversality $EN_j(\Fil^h\ms M)\subseteq\Fil^h\ms M$. Since $k<h\leq p-2$, $J!$ is a unit in $S$, and the $J$-term above
		is now
		\[
		g(a)\frac{b(g)^J}{J!}\otimes E^kN^J(m)\in\Acris\widehat\otimes_S\Fil^h\ms M
		\]
		as needed.
		
		For Frobenius compatibility, put
		$\vi_{\ms M}=c_1^{-h}\vi_h(E^h-):\ms M\to\ms M$.
		The horizontality condition of Definition
		\ref{def:relative-breuil-modules} implies
		\[
		N_j\vi_{\ms M}=p\vi_{\ms M}N_j.
		\]
		Indeed, it gives $c_1N_j(\vi_h(E^hm))=\vi_h(EN_j(E^hm))$ for $m\in\ms M$, and the terms in which $N_j$ differentiates $c_1^{-h}$ and $E^h$ cancel because $D_j(c_1)=\vi(D_j(E))$. Hence $p^{|J|}\vi_{\ms M}N^J=N^J\vi_{\ms M}$, and since $\vi(\ell_j(g))=p\ell_j(g)$, we have
		\begin{align*}
			(\vi_{\Acris}\otimes\vi_{\ms M})\bigl(g(a\otimes m)\bigr)
			&=\sum_{J}g(\vi(a))\,p^{|J|}\gamma_J(\ell(g))\otimes\vi_{\ms M}(N^J(m))\\
			&=\sum_{J}g(\vi(a))\,\gamma_J(\ell(g))\otimes N^J(\vi_{\ms M}(m))
			=g\bigl(\vi(a)\otimes\vi_{\ms M}(m)\bigr),
		\end{align*}
		so $\vi_{\Acris}\otimes\vi_{\ms M}$ commutes with the action of $G_R$.
		On $\Acris\widehat\otimes_S\Fil^h\ms M$ we have
		\[
		\vi_{\Acris}\otimes\vi_{\ms M}=p^h\vi_h,
		\]
		since $\vi_{\ms M}(m)=c_1^{-h}\vi_h(E^hm)=p^h\vi_h(m)$ for $m\in\Fil^h\ms M$.
		As $\Acris\widehat\otimes_S\ms M$ is $p$-torsion-free, we may
		cancel $p^h$ and obtain $\vi_hg=g\vi_h$. Thus $T_{\mathrm{cris}}(\ms M)$ is $G_R$-stable. For $g\in G_{R_\infty}$ all the $\ell_j(g)$ vanish, so the action restricts to the previously defined coefficient-wise action.
	\end{proof}
	\begin{lemma}\label{lem:intrinsic-taylor-equals-descent}
		Suppose that $(\ms M,\Fil^h\ms M,\vi_h,\nabla)$ is the Breuil realization of a prismatic $F$-crystal, and let $\eps$ be the corresponding Breuil--Kisin descent datum. Then the intrinsic action \eqref{eq:galois-action-taylor-formula} agrees with the action obtained by evaluating the crystalline descent datum induced by $\eps$ at the pair of maps $\iota_g,\iota:S\to\Acris$.
	\end{lemma}
	\begin{proof}
		The HPD-stratification of $\ms M$ is the base change of $\eps$ from
		the Breuil--Kisin log prism to the Breuil log prism, and it corresponds to $\nabla$ under the
		equivalence of Proposition \ref{prop:crystals-vs-hpd-vs-connection}. By the cocycle condition, $\lambda_g^{-1}$ is the pullback of $\eps$ along the map attached to the pair $(\iota_g,\iota)$. The evaluation of the HPD-stratification at
		$(\iota_g,\iota)$ is computed by \eqref{eq:taylor-log-vs-factorial}, which is the series in
		\eqref{eq:galois-action-taylor-formula} for $a=1$. Both actions are $g$-semilinear, so they agree.
	\end{proof}
	Thus the $G_R$-representation attached to a relative Breuil module is defined purely from the Breuil data $(\ms M,\Fil^h\ms M,\vi_h,\nabla)$; the preceding lemma identifies it with crystalline descent when the module comes from
	a prismatic $F$-crystal.
	\begin{proposition}\label{prop:tcris-mcris-tate-twist}
		Let $(\mc E_\Prism,\vi_{\mc E_\Prism})\in\Vect^{\vi,h}((X,M_X)_\Prism)$. There is a natural $G_R$-equivariant isomorphism
		\[
		T_{\mathrm{cris}}\bigl(\mathbb M_{\mathrm{Breuil}}(\mc E_\Prism)\bigr)
		\xrightarrow{\sim}
		T_{\mathrm{et}}(\mc E_\Prism)(h).
		\]
	\end{proposition}
	\begin{proof}
		Let $(\mf M,\vi_{\mf M},\eps)$ be the Breuil--Kisin module with
		descent datum obtained by evaluating $\mc E_\Prism$ on the
		Breuil--Kisin log prism, and set
		$\ms M:=\mathbb M_{\mathrm{Breuil}}(\mc E_\Prism)$. Theorem
		\ref{thrm:comparison-of-galois-reps} and Lemma
		\ref{lem:tsh-and-ts-h} give natural isomorphisms
		\[
		T_{\mathrm{cris}}(\ms M)
		\xleftarrow[\rho]{\sim}
		T_{\mf S}^{h}(\mf M)
		\xrightarrow[\vartheta]{\sim}
		T_{\mf S}(\mf M)(h)
		\xrightarrow{\sim}
		T_{\mathrm{et}}(\mc E_\Prism)(h)
		\]
		of $G_{R_\infty}$-representations. Here
		$\rho(x)=\mf c^hx$, $\vartheta(x)=x/\beta^h$, and
		$t=\mf c\beta$. We prove directly that the resulting composite is equivariant for the full group $G_R$. There is no $G_R$-equivariance for the middle term. 
		
		For $\iota_?\in\{\iota,\iota_g\}$, the unscaled
		base-change maps
		\[
		\theta_?:
		\Ainf\widehat\otimes_{\iota_?,\mf S_R}\mf M^*
		\longrightarrow
		\Acris\widehat\otimes_{\iota_?,S_R}\ms M
		\]
		and their restrictions to the $\Fil^h$-submodules are compatible
		with the descent maps attached to $\eps$. Indeed, the
		stratification on $\ms M$ is obtained from $\eps$ by base change
		from the Breuil--Kisin prism to the Breuil prism, and Lemma
		\ref{lem:intrinsic-taylor-equals-descent} identifies the resulting
		action with the intrinsic Taylor action above. Write $r_g$ for the action of $g\in G_R$ on $\Ainf\otimes_{\mf S_R}\mf M^*$ given by the Frobenius pullback of $\eps$ (cf. Lemma \ref{lem:galois-action-well-defined}), and $\theta$ for the map $\theta_?$ with $\iota_?=\iota$. Thus $\theta(r_g(x))=g\cdot\theta(x)$. Moreover, $\theta$ is injective, since $\Ainf\to\Acris$ is injective and $\mf M^*$ is projective.
		
		Fix $g\in G_R$ and $x\in T_{\mf S}^h(\mf M)$. Since $T_{\mathrm{cris}}(\ms M)$ is $G_R$-stable and $\rho$ is an isomorphism, there is a unique $x'\in T_{\mf S}^h(\mf M)$ with $\rho(x')=g\cdot\rho(x)$. As $\rho=\mf c^h\theta$, this means
		\[
		\mf c^h\theta(x')=g(\mf c)^h\theta(r_g(x)).
		\]
		From $t=\mf c\beta$ and $g(t)=\chi_{\mathrm{cyc}}(g)t$, we have $g(\mf c)g(\beta)=\chi_{\mathrm{cyc}}(g)\mf c\beta$. Multiplying the display by $g(\beta)^h$, cancelling the unit $\mf c^h$, and using the injectivity of $\theta$, we obtain
		\[
		g(\beta)^hx'=\chi_{\mathrm{cyc}}(g)^h\beta^hr_g(x)
		\]
		in $\Ainf\otimes_{\mf S_R}\mf M^*$. Since $\beta$ and $g(\beta)$ are units in $W(\overline R^\flat[(\pi^\flat)^{-1}])$, dividing by $\beta^hg(\beta)^h$ gives
		\[
		\vartheta(x')
		=\frac{x'}{\beta^h}
		=\chi_{\mathrm{cyc}}(g)^h\frac{r_g(x)}{g(\beta)^h}
		=\chi_{\mathrm{cyc}}(g)^hr_g\!\left(\frac{x}{\beta^h}\right)
		=g\cdot\vartheta(x),
		\]
		where the last action is the one on the Tate twist $T_{\mf S}(\mf M)(h)$. Hence $\vartheta\circ\rho^{-1}$ is $G_R$-equivariant. The identification of $T_{\mf S}(\mf M)$ with
		$T_{\mathrm{et}}(\mc E_\Prism)$ uses ordinary Frobenius and the
		descent datum $\eps$, and is therefore $G_R$-equivariant.
		Consequently the composite above is $G_R$-equivariant, giving
		the required natural isomorphism
		\[
		T_{\mathrm{cris}}
		\bigl(\mathbb M_{\mathrm{Breuil}}(\mc E_\Prism)\bigr)
		\xrightarrow{\sim}
		T_{\mathrm{et}}(\mc E_\Prism)(h)
		\]
		as desired.
	\end{proof}

	\begin{lemma}\label{lem:tcris-shilov-base-change}
		Let $\ms M\in\Mod^{\vi,h,\nabla,\mathrm{proj}}(S_R)$, and set $\ms M_j:=S_{L_j}\otimes_{S_R}\ms M$. There is a natural $G_{L_j}$-equivariant isomorphism
		\[
		T_{\mathrm{cris}}(\ms M)|_{G_{L_j}}
		\xrightarrow{\sim}
		T_{\mathrm{cris}}(\ms M_j).
		\]
	\end{lemma}
	\begin{proof}
		Choose an extension $\overline\iota_j^\sharp:\overline R\to\mc O_{\overline{L_j}}$ of the ring map $\iota_j^\sharp:R\to\mc O_{L_j}$. We take the images of $\pi^\flat$ and the $T_i^\flat$ as the compatible systems of $p$-power roots for $L_j$. Then $\overline\iota_j^\sharp$ induces compatible maps of the $\Ainf$ and $\Acris$ period rings and a homomorphism $G_{L_j}\to G_R$. Together with the base-change map $\Fil^h\ms M\to\Fil^h\ms M_j$, the map on $\Acris$-period rings defines a natural map
		\[
		b_j:T_{\mathrm{cris}}(\ms M)|_{G_{L_j}}
		\longrightarrow
		T_{\mathrm{cris}}(\ms M_j).
		\]
		It is $G_{L_j}$-equivariant: by Lemma \ref{lem:connection-shilov-base-change}, the HPD-stratification, and hence the Taylor formula defining the action on the target, is the base change of the one defining the action on the source.
		
		It remains to prove that $b_j$ is an isomorphism. Let $\mf M\in\Mod^{\vi,h,\mathrm{proj}}(\mf S_R)$ be the Breuil--Kisin module corresponding to the underlying Breuil module of $\ms M$, and set $\mf M_j:=\mf S_{L_j}\otimes_{\mf S_R}\mf M$. Naturality of the comparison morphism in Theorem \ref{thrm:comparison-of-galois-reps} gives a commutative diagram
		\[
		\begin{tikzcd}
			T_{\mf S_R}^h(\mf M)
			\ar[r]
			\ar[d,"\sim"']
			&
			T_{\mf S_{L_j}}^h(\mf M_j)
			\ar[d,"\sim"]
			\\
			T_{\mathrm{cris}}(\ms M)
			\ar[r,"b_j"]
			&
			T_{\mathrm{cris}}(\ms M_j).
		\end{tikzcd}
		\]
		The top horizontal map is an isomorphism. Indeed, after twisting by $(-h)$, Lemma \ref{lem:tsh-and-ts-h} identifies it with the natural base-change map
		\[
		T_{\mc O_{\mc E_R}}
		\bigl(\mc O_{\mc E_R}\otimes_{\mf S_R}\mf M\bigr)
		\longrightarrow
		T_{\mc O_{\mc E_{L_j}}}
		\bigl(\mc O_{\mc E_{L_j}}\otimes_{\mf S_{L_j}}\mf M_j\bigr),
		\]
		which is an isomorphism by \eqref{eq:etale-phi-base-change}. Since the vertical maps are isomorphisms, the commutative diagram shows that $b_j$ is an isomorphism.
	\end{proof}
	
	\begin{proposition}\label{prop:t-cris-is-sst}
		Let $\ms M\in\Mod^{\vi,h,\nabla,\mathrm{proj}}(S_R)$. Then $T_{\mathrm{cris}}(\ms M)$ is a prismatic semistable $\Z_p$-representation with Hodge--Tate weights in $[0,h]$.
	\end{proposition}
	\begin{proof}
		Let $(\mc E,\vi_{\mc E})$ be the Laurent $F$-crystal associated to $T_{\mathrm{cris}}(\ms M)$ by Theorem \ref{thrm:prism-crys-equals-loc-systm}. For each Shilov point $\iota_j:\Delta_j\to X$, set
		\[
		\ms M_j:=S_{L_j}\otimes_{S_R}\ms M.
		\]
		Lemma \ref{lem:tcris-shilov-base-change} gives a $G_{L_j}$-equivariant identification
		\[
		T_{\mathrm{cris}}(\ms M)|_{G_{L_j}}
		\simeq T_{\mathrm{cris}}(\ms M_j).
		\]
		By Corollary \ref{cor:equiv-in-imperfect-case}, the representation on the right is semistable with Hodge--Tate weights in $[0,h]$. In particular, $(\iota_j)_\Prism^*(\mc E)$ extends to an analytic prismatic $F$-crystal for every $j$. Theorem \ref{thrm:purity} now implies that $(\mc E,\vi_{\mc E})$ extends to an analytic prismatic $F$-crystal, and therefore that $T_{\mathrm{cris}}(\ms M)$ is prismatic semistable.
		
		It remains to verify the global Hodge--Tate range. By Proposition \ref{prop:de-rham-nygaard-comparison}, $D_{\mathrm{dR}}(T_{\mathrm{cris}}(\ms M))$ is a filtered vector bundle with locally free graded pieces, and its formation is compatible with Shilov base change. Hence, for every $i\in\Z$ and every $j$, we have
		\[
		L_j\otimes_{R[p^{-1}]}
		\operatorname{gr}^{-i}D_{\mathrm{dR}}(T_{\mathrm{cris}}(\ms M))
		\simeq
		\operatorname{gr}^{-i}D_{\mathrm{dR}}
		\bigl(T_{\mathrm{cris}}(\ms M)|_{G_{L_j}}\bigr).
		\]
		The right-hand side vanishes for $i\notin[0,h]$ by the local classification. Since $R[p^{-1}]\to\prod_jL_j$ is injective and the graded pieces on the left are finite projective, they also vanish before base change. Thus the Hodge--Tate weights of $T_{\mathrm{cris}}(\ms M)$ lie in $[0,h]$.
	\end{proof}
	\section{Proof of the main theorem}\label{sec:proof-of-main-theorem}
	\subsection{Construction of the quasi-inverse}
	Let $(X,M_X)$ be a small affine or log formal spectrum of a CDVR, and fix an integer $h\geq 0$ so that $eh<p-1$. 
	\begin{lemma}\label{lem:negative-twist-effective}
		Let $(\mc E_\Prism,\vi_{\mc E_\Prism})\in\Vect^{\mathrm{an},\vi}((X,M_X)_\Prism)$, and suppose that $T_{\mathrm{et}}(\mc E_\Prism)$ has Hodge--Tate weights in $[0,h]$. Then $\mc E_\Prism\{-h\}$ is a genuine effective prismatic $F$-crystal of height at most $h$.
	\end{lemma}
	\begin{proof}
		Put $\mc F_\Prism:=\mc E_\Prism\{-h\}$, and let $(\mf N,\vi_{\mf N},\eps_{\mf N})$ be its evaluation on the Breuil--Kisin log prism. For each $1\leq j\leq m$, let $(\mf N_j,\vi_{\mf N_j},\eps_{\mf N_j})$ denote its base change along $\mf S_R\to\mf S_{L_j}$. Write $\iota_j:(\Delta_j,M_{\Delta_j})\to(X,M_X)$ for the inclusion of each Shilov point, and set $
		\mc F_j:=\iota_j^*\mc F_\Prism$.
		By the compatibility of $T_{\mathrm{et}}$ with twists (Section~\ref{subsec:prismatic-semistability-and-purity}), $
		T_{\mathrm{et}}(\mc F_j)
		\simeq
		T_{\mathrm{et}}(\mc E_\Prism)|_{G_{L_j}}(-h)$
		whose Hodge--Tate weights lie in $[-h,0]$. As in the proof of Lemma \ref{lem:griffiths-CDVR}, the construction of \cite[\textsection 4.2, Prop. 4.8]{du2024log} produces a prismatic $F$-crystal $\mc F_j'$ with $T_{\mathrm{et}}(\mc F_j')\simeq T_{\mathrm{et}}(\mc F_j)$ whose evaluation on the Breuil--Kisin log prism has height at most $h$ (cf. \cite[Prop. 2.12(3)]{coupek2026exactness} in the perfect residue field case).\footnote{In \cite[\textsection 4.2]{du2024log}, the height bound is assumed to be at least $1$. If $h=0$, apply the case $h=1$ to $\mc F_j$ and $\mc F_j\{-1\}$, whose \'{e}tale realizations have weights in $[-1,0]$. The twist multiplies the image of the linearized Frobenius by $E$, so we obtain $\im\Phi_{\mf N_j}\subseteq\mf N_j$ and $E\mf N_j\subseteq E\im\Phi_{\mf N_j}$, i.e. $\im\Phi_{\mf N_j}=\mf N_j$.} Since the \'{e}tale realization is fully faithful, $\mc F_j\simeq\mc F_j'$. Hence each $\mf N_j$ has height at most $h$, i.e.
		\begin{equation}\label{eq:local-height-negative-twist}
			E^h\mf N_j
			\subseteq
			\Phi_{\mf N_j}(\mf N_j^*)
			\subseteq
			\mf N_j.
		\end{equation}
		This same argument solves the general CDVR case. Inverting $p$ in equation \eqref{eq:kisin-ring-purity} and tensoring with $\mf N[p^{-1}]$, we obtain (by \cite[Lem. 3.1]{du2024completed})
		\begin{equation}\label{eq:p-inverted-intersection}
			\mf N[p^{-1}] = (\mc O_{\mc E_R}[p^{-1}]\otimes_{\mf S_R[p^{-1}]}\mf N[p^{-1}])\cap\prod_{j=1}^m\mf N_j[p^{-1}].
		\end{equation}
		Now take $x\in\mf N^*$, and put $y = \Phi_{\mf N}(x)$. By definition of $\Phi_{\mf N}$, $y\in\mf N[E^{-1}]$, so in particular $y$ is in the first factor of the right-hand side of \eqref{eq:p-inverted-intersection}. By \eqref{eq:local-height-negative-twist}, $y$ also belongs to the second factor, hence $y\in\mf N[p^{-1}]\cap\mf N[E^{-1}] = \mf N$ (Definition \ref{def:bk-descent-data}). Thus $\Phi_{\mf N}(\mf N^*)\subseteq\mf N$, meaning $\mc F_\Prism$ is effective. Now let $y\in\mf N$, and set $z := \Phi^{-1}_{\mf N}(E^hy)\in\mf N^*[E^{-1}]$; \eqref{eq:local-height-negative-twist} implies $z_j\in\mf N_j^*$ for each $1\leq j\leq m$. Replacing $\mf N[p^{-1}]$ with $\mf N^*[p^{-1}]$ in \eqref{eq:p-inverted-intersection}, we find that $z\in\mf N^*[p^{-1}]$. We have that
		\[\mf N^* = \mf N^*[p^{-1}]\cap\mf N^*[E^{-1}]\]
		by faithful flatness of the Frobenius and because $\sqrt{(p,E)} = \sqrt{(p,\vi(E))}$ since $\vi(E)\equiv E^p\bmod{p}$. Hence $z\in\mf N^*$, and thus $E^hy = \Phi_{\mf N}(z)\in\Phi_{\mf N}(\mf N^*)$, proving the inclusion $E^h\mf N\subseteq\Phi_{\mf N}(\mf N^*)$. Therefore $\mc F_\Prism$ has height at most $h$ (Lemma \ref{lem:descent-lemma-module-version}), and thus by Proposition \ref{prop:small-ram-implies-projective}, $\mc F_\Prism = \mc E_\Prism\{-h\}$ is a genuine prismatic $F$-crystal of height at most $h$.
	\end{proof}
	Let $\mathbb M_{\mathrm{Breuil}}':\Rep_{\Z_p,[0,h]}^{\mathrm{st}}(G_R)\to\Mod^{\vi,h,\nabla,\mathrm{proj}}(S_R)$ be the functor defined as follows. For a prismatic semistable representation $T$ with Hodge--Tate weights in $[0,h]$, let $\mc E_\Prism$ be the analytic prismatic $F$-crystal whose \'{e}tale realization is $T$ (unique up to unique isomorphism, as $T_{\mathrm{et}}$ is fully faithful), and set
	\[\mathbb M_{\mathrm{Breuil}}'(T) =  \mathbb M_{\mathrm{Breuil}}(\mc E_\Prism\{-h\}).\]
	This is well-defined by the previous lemma. Similarly, we may define $\mathbb M'_{\mathrm{Breuil}}$ in the CDVR setting.
	\begin{remark}
		Let $(\Delta,M_\Delta)$ be the log formal spectrum of a CDVR, and write $\mc O_L:=\Gamma(\Delta,\mc O_{\Delta})$. By Lemma \ref{lem:negative-twist-effective}, Proposition \ref{prop:tcris-mcris-tate-twist}, and Corollary \ref{cor:equiv-in-imperfect-case}, we have a commutative triangle of equivalences
		\[\begin{tikzcd}
			&\Vect^{\vi,h}((\Delta,M_\Delta)_\Prism)\ar[dr,"T_{\mathrm{et}}(-)(h)"]\ar[dl,swap,"\mathbb M_{\mathrm{Breuil}}"]&\\
			\Mod^{\vi,h,\nabla,\mathrm{proj}}(S_L)\ar[rr,"T_{\mathrm{cris}}"]&&\Rep_{\Z_p,[0,h]}^{\mathrm{st}}(G_L).
		\end{tikzcd}\]
		In particular, $\mathbb M_{\mathrm{Breuil}}'$ is quasi-inverse to $T_{\mathrm{cris}}$.
	\end{remark}
	\subsection{The counit comparison}
	\begin{proposition}\label{prop:counit-comparison}
		Let $\ms M\in\Mod^{\vi,h,\nabla,\mathrm{proj}}(S_R)$, and let $\mc E_\Prism$ be the analytic prismatic $F$-crystal whose \'{e}tale realization gives $T_{\mathrm{cris}}(\ms M)$ (Proposition \ref{prop:t-cris-is-sst}). Then  
		\[\ms M\simeq\mathbb M_{\mathrm{Breuil}}(\mc E_\Prism\{-h\}).\]
	\end{proposition}
	\begin{proof}
		Set $\mc F_\Prism:=\mc E_\Prism\{-h\}$. By Proposition \ref{prop:t-cris-is-sst} and Lemma \ref{lem:negative-twist-effective}, $\mc F_\Prism$ is a genuine effective prismatic $F$-crystal of height at most $h$, so we may set $\ms N:=\mathbb M_{\mathrm{Breuil}}(\mc F_\Prism)$. Proposition \ref{prop:tcris-mcris-tate-twist} and the compatibility of $T_{\mathrm{et}}$ with twists (Section~\ref{subsec:prismatic-semistability-and-purity}) give a natural isomorphism
		\[
		\theta:
		T_{\mathrm{cris}}(\ms M)
		\xrightarrow{\sim}
		T_{\mathrm{et}}(\mc E_\Prism)
		\xrightarrow{\sim}
		T_{\mathrm{et}}(\mc F_\Prism)(h)
		\xrightarrow{\sim}
		T_{\mathrm{cris}}(\ms N).
		\]
		Forgetting the connections, let $\mf M$ and $\mf N$ be the
		Breuil--Kisin modules corresponding to $\ms M$ and $\ms N$ under
		Proposition \ref{prop:equivalence-of-cat-bk-and-b}. By construction
		of $\mathbb M_{\mathrm{Breuil}}$, the module $\mf N$ is the evaluation
		of $\mc F_\Prism$ on the Breuil--Kisin log prism. Put
		\[
		\mc M:=\mc O_{\mc E_R}\otimes_{\mf S_R}\mf M,
		\quad\text{and}\quad
		\mc N:=\mc O_{\mc E_R}\otimes_{\mf S_R}\mf N.
		\]
		Theorem \ref{thrm:comparison-of-galois-reps} and Lemma
		\ref{lem:tsh-and-ts-h} give natural identifications
		\[
		T_{\mc O_{\mc E_R}}(\mc M)
		\simeq
		T_{\mathrm{cris}}(\ms M)(-h)|_{G_{R_\infty}},
		\quad\text{and}\quad
		T_{\mc O_{\mc E_R}}(\mc N)
		\simeq
		T_{\mathrm{cris}}(\ms N)(-h)|_{G_{R_\infty}}.
		\]
		Hence $\theta(-h)|_{G_{R_\infty}}$ induces an isomorphism between
		the two \'{e}tale realizations. By Theorem
		\ref{thrm:semistable-etale-phi-modules}, there is a unique
		isomorphism of \'{e}tale $\vi$-modules $\alpha:\mc M\xrightarrow{\sim}\mc N$
		whose \'{e}tale realization is $\theta(-h)|_{G_{R_\infty}}$.
		
		For every Shilov point, set
		\[
		\ms M_j:=S_{L_j}\otimes_{S_R}\ms M,
		\quad\text{and}\quad
		\ms N_j:=S_{L_j}\otimes_{S_R}\ms N,
		\]
		as well as
		\[
		\mf M_j:=\mf S_{L_j}\otimes_{\mf S_R}\mf M,
		\quad\text{and}\quad
		\mf N_j:=\mf S_{L_j}\otimes_{\mf S_R}\mf N.
		\]
		Let $\theta_j:T_{\mathrm{cris}}(\ms M_j)\xrightarrow{\sim}T_{\mathrm{cris}}(\ms N_j)$ be the restriction of $\theta$ along $G_{L_j}\to G_R$, where we identify $T_{\mathrm{cris}}(\ms M_j)\simeq T_{\mathrm{cris}}(\ms M)|_{G_{L_j}}$ and $T_{\mathrm{cris}}(\ms N_j)\simeq T_{\mathrm{cris}}(\ms N)|_{G_{L_j}}$. Since
		$T_{\mathrm{cris}}$ is fully faithful over $S_{L_j}$ by Corollary \ref{cor:equiv-in-imperfect-case}, there are unique isomorphisms $f_j:\ms M_j\xrightarrow{\sim}\ms N_j$ satisfying $T_{\mathrm{cris}}(f_j)=\theta_j$. Under Proposition
		\ref{prop:equivalence-of-cat-bk-and-b}, the underlying morphism of
		Breuil modules corresponds to an isomorphism $\beta_j:\mf M_j\xrightarrow{\sim}\mf N_j$. Let
		\[
		\alpha_j:
		\mc O_{\mc E_{L_j}}\otimes_{\mc O_{\mc E_R}}\mc M
		\longrightarrow
		\mc O_{\mc E_{L_j}}\otimes_{\mc O_{\mc E_R}}\mc N
		\]
		be the base change of $\alpha$. We claim that $
		\alpha_j
		=
		\mc O_{\mc E_{L_j}}\otimes_{\mf S_{L_j}}\beta_j$. Indeed, by functoriality of the base-change isomorphism
		\eqref{eq:etale-phi-base-change}, the \'{e}tale realization of $\alpha_j$ is the restriction of $\theta(-h)$ along $G_{\widetilde L_{j,\infty}}\to G_{R_\infty}$. On the other hand, by the naturality of Theorem \ref{thrm:comparison-of-galois-reps} and Lemma \ref{lem:tsh-and-ts-h}, the \'{e}tale realization of
		$\mc O_{\mc E_{L_j}}\otimes\beta_j$ is $\theta_j(-h)|_{G_{\widetilde L_{j,\infty}}}$. The local \'{e}tale $\vi$-module realization is faithful, so the two morphisms of \'{e}tale $\vi$-modules are equal, proving the claim.
		
		We now use purity to descend to the $\mf S_R$-level. If $x\in\mf M$, then $\alpha(x)\in\mc N$, while for every $j$ its image in the $j$-th local factor is $\alpha_j(x)= \beta_j(x)\in\mf N_j$. Therefore
		$\alpha(x)\in\mf N$ by Lemma \ref{lem:kisin-module-purity} applied to $\mf N$. Hence $\alpha(\mf M)\subseteq\mf N.$ Applying the same argument to $\alpha^{-1}$ gives the reverse inclusion. Thus $\alpha$ restricts to an isomorphism of Breuil--Kisin modules $\beta:\mf M\xrightarrow{\sim}\mf N$. Applying the functor to Breuil modules, we obtain an isomorphism $f:\ms M\xrightarrow{\sim}\ms N$ (preserving the filtration and divided Frobenius). Its base change
		to $S_{L_j}$ is $f_j$: indeed, the corresponding maps of
		Breuil--Kisin modules become equal to $\alpha_j$ after extending
		scalars to $\mc O_{\mc E_{L_j}}$, and
		$\mf N_j\to\mc O_{\mc E_{L_j}}\otimes_{\mf S_{L_j}}\mf N_j$ is
		injective. It remains to check that $f$ commutes with the connections. Consider the $S_R$-linear map
		\[
		\nabla_{\ms N}\circ f
		-
		(f\otimes 1)\circ\nabla_{\ms M}:
		\ms M\longrightarrow\ms N\otimes_{S_R}\w^1_{S_R}.
		\]
		Under the natural isomorphism $S_{L_j}\otimes_{S_R}\w^1_{S_R}\simeq\w^1_{S_{L_j}}$ recorded in Section~\ref{subsec:log-crys-and-connection}, its base change to $S_{L_j}$ is the corresponding difference for $f_j$, and hence vanishes. Its source and target are finite projective $S_R$-modules. Since $
		S_R\to\prod_{j=1}^m S_{L_j}$
		is injective (Lemma \ref{lem:breuil-ring-shilov-injective}), it already vanishes over $S_R$. Thus $f$ defines an isomorphism
		\[
		\ms M
		\xrightarrow{\sim}
		\mathbb M_{\mathrm{Breuil}}(\mc E_\Prism\{-h\})
		\]
		in $\Mod^{\vi,h,\nabla,\mathrm{proj}}(S_R)$ as needed.
		Every step in the construction is functorial in $\ms M$: the isomorphism $\theta$ is natural, $\alpha$ is its unique lift under the equivalence of Theorem \ref{thrm:semistable-etale-phi-modules}, and $\beta$ and $f$ are obtained from $\alpha$ by restriction and scalar extension. Thus the displayed isomorphism is natural in $\ms M$.
	\end{proof}
	\begin{proof}[Proof of Theorem \ref{thrm:main-theorem}]
		Let $T\in\Rep_{\Z_p,[0,h]}^{\mathrm{st}}(G_R)$, and let $\mc E_\Prism$ be the analytic prismatic $F$-crystal whose \'{e}tale realization is $T$. Proposition \ref{prop:tcris-mcris-tate-twist} and the compatibility of $T_{\mathrm{et}}$ with twists (Section~\ref{subsec:prismatic-semistability-and-purity}) give a natural isomorphism
		\[
		T_{\mathrm{cris}}\bigl(\mathbb M_{\mathrm{Breuil}}'(T)\bigr)
		\simeq
		T_{\mathrm{et}}(\mc E_\Prism\{-h\})(h)
		\simeq T.
		\]
		Conversely, Propositions \ref{prop:t-cris-is-sst} and \ref{prop:counit-comparison}, respectively, associate to every $\ms M\in\Mod^{\vi,h,\nabla,\mathrm{proj}}(S_R)$ an analytic prismatic $F$-crystal $\mc E_\Prism$ whose \'{e}tale realization is $T_{\mathrm{cris}}(\ms M)$ and give a natural isomorphism
		\[
		\mathbb M_{\mathrm{Breuil}}'\bigl(T_{\mathrm{cris}}(\ms M)\bigr)
		=
		\mathbb M_{\mathrm{Breuil}}(\mc E_\Prism\{-h\})
		\simeq\ms M.
		\]
		Thus $T_{\mathrm{cris}}$ and $\mathbb M_{\mathrm{Breuil}}'$ are quasi-inverse equivalences.
	\end{proof}
	
	\appendix
	
	\section{\texorpdfstring{\'{E}tale $\vi$-modules}{Etale Frobenius modules} and Galois representations}\label{sec:etale-phi-modules}
	We adapt \cite[Prop. 7.3]{kim2015relative} to our setting of a semistable base ring.
	\subsection{The perfectoid tower and tilting}
	Fix a semistable base ring $R$ with framing $\square:R^0\to R$. Also fix an algebraic closure $\overline{K}$ of $K$, let $\overline{R}$ be as in Section~\ref{sec:log-prismatic-crystalline-preliminaries}, with $\overline K\subseteq\overline R[p^{-1}]$, and fix a compatible system of $p$-power roots $\pi^{1/p^n}\in\overline{K}$. Let $
	R_{\pi,\infty}^{\mathrm{nc}}:=\bigcup_{n\geq 0}R[\pi^{1/p^n}]\subseteq\overline{R}$, let $\mc O_{K_\infty}$ be the
	$p$-adic completion of $\bigcup_n\mc O_K[\pi^{1/p^n}]$, and put
	$K_\infty:=\mc O_{K_\infty}[p^{-1}]$. After choosing the compatible roots of $\pi$, there is a canonical identification
	\begin{equation}\label{eq:tilted-kummer-base}
		\mc O_{K_\infty}^{\flat}
		\simeq \bigl(k[u^{1/p^\infty}]\bigr)^{\wedge}_{(u)},
		\quad \pi^\flat\to u.
	\end{equation}
	Define $
	E_R^+:=\mf S_R/p$, and $E_R:=E_R^+[u^{-1}]$, as well as their completed perfections $\widetilde E_{R_\infty}^+ :=\bigl((E_R^+)^{\perf}\bigr)^{\wedge}_{(u)}$ and $\widetilde E_{R_\infty}:=\widetilde E_{R_\infty}^+[u^{-1}]$.
	We have that $(\widetilde E_{R_\infty},\widetilde E_{R_\infty}^+)$ is a perfectoid $(K_\infty^\flat,\mc O_{K_\infty}^\flat)$-algebra via \eqref{eq:tilted-kummer-base}. When $R = R^0$, this is clear from the explicit description of 
	$\widetilde E_{R_\infty}^+$ as the $u$-adic completion of
	\[
	\varinjlim_{n\geq 0}
	k[T_1^{1/p^n},\dots,T_m^{1/p^n},
	T_{m+1}^{\pm1/p^n},\dots,T_d^{\pm1/p^n},
	u^{1/p^n}]/(T_1^{1/p^n}\cdots T_m^{1/p^n}-u^{1/p^n}\mid n\geq0),
	\]
	and the assertion for $R$ follows by the completed \'{e}tale base change defining $\mf S_R$. Choose compatible systems of $p$-power roots
	$T_i^{1/p^n}\in\overline R$ for $1\leq i\leq d$ compatibly
	with the chosen roots of $\pi$ in the sense that $
	\prod_{i=1}^m T_i^{1/p^n}=\pi^{1/p^n}$
	for every $n\geq0$. Define
	\[
	R_\infty^{\mathrm{nc}}
	:=
	R_{\pi,\infty}^{\mathrm{nc}}
	[T_1^{1/p^\infty},\dots,T_d^{1/p^\infty}]
	\subseteq\overline R
	\quad\text{and}\quad
	R_\infty:=\widehat{R_\infty^{\mathrm{nc}}}.
	\]
	\begin{lemma}\label{lem:kummer-tower}
		For $n\geq0$, the ring
		\[
		R_n:=R[X_1,\dots,X_d]/(X_1^{p^n}-T_1,\dots,X_d^{p^n}-T_d)
		\]
		is a normal domain. The $R$-algebra map $R_n\to\overline R$ sending $X_i$ to $T_i^{1/p^n}$ is injective, and it remains injective modulo $\pi^a$ for every $a\geq1$. In particular, $R_\infty^{\mathrm{nc}}=\bigcup_{n\geq0}R_n$ as subrings of $\overline R$, and the induced map $R_\infty\to\widehat{\overline R}$ is injective.
	\end{lemma}
	\begin{proof}
		Put $\pi_n:=\pi^{1/p^n}$ and $\mc O_{K_n}:=\mc O_K[\pi_n]$, a discrete valuation ring with uniformizer $\pi_n$. Sending $\pi_n$ to $X_1\cdots X_m$ identifies
		\[
		R^0[X_1,\dots,X_d]/(X_1^{p^n}-T_1,\dots,X_d^{p^n}-T_d)
		\simeq
		\mc O_{K_n}\bra X_1,\dots,X_m,X_{m+1}^{\pm1},\dots,X_d^{\pm1}\ket/(X_1\cdots X_m-\pi_n).
		\]
		This is the ring $R^0$ for $K_n:=\mc O_{K_n}[p^{-1}]$ in place of $K$. Since $R_n$ is $p$-completely \'{e}tale over it, $R_n$ is regular. The map $\Spec R_n/\pi\to\Spec R/\pi$ is a homeomorphism, since $R_n/\pi$ is obtained from $R/\pi$ by adjoining $p$-power roots in characteristic $p$. As $R$ is connected and both $R$ and $R_n$ are $\pi$-adically complete, $R_n$ is connected. Thus $R_n$ is a normal domain.
		
		The kernel of $R_n\to\overline R$ meets $R$ trivially, so it vanishes because $R_n$ is a domain integral over $R$. Now let $x\in R_n$ be such that $x=\pi^ay$ with $y\in\overline R$ and $a\geq 0$. Then $y$ lies in $\operatorname{Frac}(R_n)$ and is integral over $R$, so $y\in R_n$ by normality, so $R_n\to\overline{R}$ is injective modulo $\pi^a$. The image of $R_n$ contains $\pi_n=\prod_{i=1}^mT_i^{1/p^n}$, which gives $R_\infty^{\mathrm{nc}}=\bigcup_nR_n$. Thus $R_\infty^{\mathrm{nc}}/\pi^a\to\overline R/\pi^a$ is injective for every $a$, so the last claim follows by taking inverse limits over $a$.
	\end{proof}
	The extension $R\to R_\infty^{\mathrm{nc}}$ is integral and
	becomes ind-\'{e}tale after inverting $p$.
	If $\xi_K$ is a generator of the kernel of
	$\theta:W(\mc O_{K_\infty}^\flat)\to\mc O_{K_\infty}$, then we have
	\[
	R_\infty
	\simeq W(\widetilde E_{R_\infty}^+)/(\xi_K)
	\simeq
	W(\widetilde E_{R_\infty}^+)
	\widehat\otimes_{W(\mc O_{K_\infty}^\flat),\theta}\mc O_{K_\infty}
	\]
	(cf. \cite[Rem. 5.19]{scholze2012perfectoid}). Indeed, both $R_\infty/\pi$ and $\widetilde E_{R_\infty}^+/u$ are obtained from $R/\pi\simeq E_R^+/u$ by adjoining the compatible $p$-power roots of $u$ and the $T_i$ (cf. \cite[\textsection 7.1]{kim2015relative}).
	We therefore obtain an injection of affinoid perfectoid Huber pairs $
	(R_\infty[p^{-1}],R_\infty)
	\hookrightarrow
	(\widehat{\overline{R}}[p^{-1}],\widehat{\overline{R}})$ whose tilt is $
	(\widetilde E_{R_\infty},
	\widetilde E_{R_\infty}^+)
	\hookrightarrow
	(\overline{R}^\flat[(\pi^\flat)^{-1}],\overline{R}^\flat)$ sending $u\to\pi^\flat$.
	After choosing compatible geometric points this gives a continuous map
	$G_{R_\infty}\to G_R$, where $G_{R_\infty}:=\pi_1^{\et}(\Spec R_\infty[p^{-1}])$.
	We summarize this as follows.
	\begin{proposition}
		\label{prop:perfectoid-tower}
		The pair $(R_\infty[p^{-1}],R_\infty)$ is an affinoid perfectoid $K_\infty$-algebra.  Its tilt is canonically
		\[
		(R_\infty[p^{-1}],R_\infty)^\flat
		\simeq
		(\widetilde E_{R_\infty},\widetilde E_{R_\infty}^+).
		\]
		In particular, there is a tilting equivalence
		\[
		\Fet(R_\infty[p^{-1}])\simeq \Fet(\widetilde E_{R_\infty})
		\]
		and hence
		\[G_{\widetilde E_{R_\infty}}\simeq G_{R_\infty}. \]
	\end{proposition}
	\begin{proof}
		Perfectoidness and the identification of the tilt were proved above.  The
		equivalence of finite \'{e}tale sites is \cite[Thm. 5.25, Thm. 7.9(iii)]{scholze2012perfectoid}.
	\end{proof}
	Recall that $\mc O_{\mc E_R}:=\mf S_R[E^{-1}]^\wedge_p$.
	\begin{lemma}[cf. {\cite[Eq. (7.2.3)]{kim2015relative}}]
		\label{lem:finite-etale-perfection}
		The natural map
		\[
		\mc O_{\mc E_R}/p=(\mf S_R/p)[u^{-1}]
		\longrightarrow
		\widetilde E_{R_\infty}
		\]
		induces an equivalence on finite \'{e}tale sites.
	\end{lemma}
	\begin{proof}
		Put $A:=\mf S_R/p$. The map
		\[
		A[u^{-1}]\longrightarrow (A[u^{-1}])^{\perf}
		=A^{\perf}[u^{-1}]
		\]
		is a universal homeomorphism, and hence induces an equivalence on
		finite \'{e}tale sites by topological invariance of the \'{e}tale
		site. It remains to pass from $A^{\perf}[u^{-1}]$ to its $u$-adic completion $
		\widetilde E_{R_\infty}
		=
		\left(A^{\perf}\right)^{\wedge}_{(u)}[u^{-1}]$. Since $A$ is $u$-adically complete, it is henselian along $(u)$.
		Moreover, writing $A^{\perf}=\varinjlim_{\vi}A$, the pair
		$(A^{\perf},(u))$ is the filtered colimit, along Frobenius, of
		the henselian pairs $(A,(u^{p^n}))$. Indeed, each ideal
		$(u^{p^n})$ defines the same adic topology as $(u)$, and
		henselian pairs are preserved under filtered colimits. Thus
		$A^{\perf}$ is henselian along $(u)$. The
		Elkik--Gabber--Ramero approximation theorem
		\cite[Prop.~5.4.54]{gabber2003almost}, applied to
		$(A^{\perf},(u))$, therefore gives an equivalence
		\[
		\Fet\bigl(A^{\perf}[u^{-1}]\bigr)
		\xrightarrow{\sim}
		\Fet\bigl((A^{\perf})^{\wedge}_{(u)}[u^{-1}]\bigr).
		\]
		Composing the two equivalences proves the assertion.
	\end{proof}
	\begin{corollary}
		\label{cor:fet-comparison}
		There are natural equivalences
		\[
		\Fet(\mc O_{\mc E_R})
		\simeq
		\Fet(\mc O_{\mc E_R}/p)
		\simeq
		\Fet(\widetilde E_{R_\infty})
		\simeq
		\Fet(R_\infty[p^{-1}]).
		\]
		Consequently, after choosing compatible separable closures, one has a canonical identification
		\[
		\pi_1^{\et}(\Spec \mc O_{\mc E_R})
		\simeq
		G_{R_\infty}:=\pi_1^{\et}(\Spec R_\infty[p^{-1}]).
		\]
	\end{corollary}
	\begin{proof}
		The first equivalence follows from \cite[Tag \texttt{09ZL}]{stacks-project} as the pair $(\mc O_{\mc E_R},(p))$ is henselian. The rest follows from Lemma \ref{lem:finite-etale-perfection} and Proposition \ref{prop:perfectoid-tower}.
	\end{proof}
	The inclusion $E_R\hookrightarrow\widetilde E_{R_\infty}$ admits a unique lift $\mc O_{\mc E_R}\hookrightarrow W(\widetilde E_{R_\infty})$ with compatible Frobenius lifts (cf. \cite[\textsection 7.2]{kim2015relative}). Also, the map $\mf S_R\to W(\overline{R}^\flat):u\mapsto[\pi^\flat]$ uniquely extends to $\mc O_{\mc E_R}\to W(\overline{R}^\flat[(\pi^\flat)^{-1}])$.
	Let $\mc O_{\mc E_R}^{\mathrm{unr}}$ be the filtered union of the finite \'{e}tale $\mc O_{\mc E_R}$-algebras embedded in $W(\overline R^\flat[(\pi^\flat)^{-1}])$ using a compatible geometric base point. The embeddings are the unique Frobenius-compatible lifts of the corresponding residue-ring embeddings; see the construction in the proof of \cite[Lem. 7.2.7]{kim2015relative}. Write $\widehat{\mc O}_{\mc E_R}^{\mathrm{unr}}$ for the $p$-adic completion of $\mc O_{\mc E_R}^{\mathrm{unr}}$. The residue-ring inclusion makes this completion a $p$-saturated subring of $W(\overline R^\flat[(\pi^\flat)^{-1}])$. Define $\mf S_R^{\mathrm{unr}}$ to be the integral closure of $\mf S_R$ in $\widehat{\mc O}_{\mc E_R}^{\mathrm{unr}}$, and let $\widehat{\mf S}_R^{\mathrm{unr}}$ be its $p$-adic closure. These lie in $W(\overline R^\flat)$, as in \cite[\textsection 7.2]{kim2015relative}. We have a diagram
	\[
	\begin{tikzcd}[column sep=huge, row sep=small]
		\widehat{\mc O}_{\mc E_R}^{\mathrm{unr}}\arrow[r,hook]
		&
		W\!\left(\overline{R}^{\flat}\!\left[(\pi^{\flat})^{-1}\right]\right)
		\\[-0.9em]
		\circlearrowleft
		&
		\circlearrowleft
		\\[-0.9em]
		\Aut(\mc O_{\mc E_R}^{\mathrm{unr}}/\mc O_{\mc E_R})
		\arrow[r, "\sim"]
		&
		G_{R_\infty}
	\end{tikzcd}
	\]
	where the lower horizontal isomorphism is Corollary \ref{cor:fet-comparison}. Moreover, the $G_{R_\infty}$-action on $\mc O_{\mc E_R}^{\mathrm{unr}}$ fixes $\mf S_R$ and, in turn, acts on $\mf S_R^{\mathrm{unr}}\subseteq\widehat{\mc O}_{\mc E_R}^{\mathrm{unr}}$.
	\begin{lemma}\label{lem:galois-fixed-points-of-completion}
		We have $\mc O_{\mc E_R}=(\widehat{\mc O}_{\mc E_R}^{\mathrm{unr}})^{G_{R_\infty}}$ and $\mf S_R=(\widehat{\mf S}_R^{\mathrm{unr}})^{G_{R_\infty}}$. The same holds modulo $p^n$.
	\end{lemma}
	\begin{proof}
		\cite[Lem. 7.2.6]{kim2015relative}.
	\end{proof}
	\begin{lemma}\label{lem:frob-lift-etale-phi-ring}
		There is a unique $G_{R_\infty}$-equivariant endomorphism $\vi:\widehat{\mc O}_{\mc E_R}^{\mathrm{unr}}\to\widehat{\mc O}_{\mc E_R}^{\mathrm{unr}}$ lifting the $p$-power map $\vi:\mc O_{\mc E_R}^{\mathrm{unr}}/(p)\to\mc O_{\mc E_R}^{\mathrm{unr}}/(p)$ and extending $\vi:\mc O_{\mc E_R}\to\mc O_{\mc E_R}$. Moreover, this map restricts to $\vi:\widehat{\mf S}_R^{\mathrm{unr}}\to\widehat{\mf S}_R^{\mathrm{unr}}$, and the inclusion $\widehat{\mc O}_{\mc E_R}^{\mathrm{unr}}\hookrightarrow W(\overline{R}^\flat[(\pi^\flat)^{-1}])$ is $\vi$-equivariant.
	\end{lemma}
	\begin{proof}
		\cite[Lem. 7.2.7]{kim2015relative}.
	\end{proof}
	\subsection{\texorpdfstring{\'{E}tale $\vi$-modules}{Etale Frobenius modules} and Galois representations}
	\begin{definition}\label{def:etale-phi-modules}
		Let $\Mod^{\vi,\et}(\mc O_{\mc E_R})$ denote the category of pairs $(\mc M,\vi_{\mc M})$ where $\mc M$ is a finite $\mc O_{\mc E_R}$-module and $
		\vi_{\mc M}:\mc M\longrightarrow \mc M$
		is a $\vi$-semilinear endomorphism whose linearization
		\[\Phi_{\mc M}:\vi^*\mc M:=\mc O_{\mc E_R}\otimes_{\vi,\mc O_{\mc E_R}}\mc M
		\longrightarrow
		\mc M,\quad f\otimes m\mapsto f\vi_{\mc M}(m)
		\]
		is an isomorphism. Let $\Mod^{\vi,\et,\mathrm{proj}}(\mc O_{\mc E_R})$ be the full subcategory where $\mc M$ is finite projective, and let $\Mod^{\vi,\et,\mathrm{tor}}(\mc O_{\mc E_R})$ be the full subcategory of $p$-power torsion objects.
	\end{definition}
	For $(\mc M,\vi_{\mc M})$ define
	\[
	T_{\mc O_{\mc E_R}}(\mc M):=
	\left(\widehat{\mc O}_{\mc E_R}^{\mathrm{unr}}\otimes_{\mc O_{\mc E_R}}\mc M\right)^{\vi=1}.
	\]
	For a continuous $\Z_p$-representation $T$ of $G_{R_\infty}$ define
	\[
	\mc M(T):=
	\left(\widehat{\mc O}_{\mc E_R}^{\mathrm{unr}}\otimes_{\Z_p}T\right)^{G_{R_\infty}}.
	\]
	The Frobenius on $\mc M(T)$ is induced from Frobenius on
	$\widehat{\mc O}_{\mc E_R}^{\mathrm{unr}}$.
	
	\begin{theorem}[Semistable relative \texorpdfstring{$\vi$}{phi}-module correspondence]
		\label{thrm:semistable-etale-phi-modules}
		The functors
		\[
		T_{\mc O_{\mc E_R}}:\Mod^{\vi,\et}(\mc O_{\mc E_R})
		\longrightarrow
		\Rep_{\Z_p}(G_{R_\infty})
		\]
		and
		\[
		\mc M:\Rep_{\Z_p}(G_{R_\infty})
		\longrightarrow
		\Mod^{\vi,\et}(\mc O_{\mc E_R})
		\]
		are exact quasi-inverse tensor equivalences.  They restrict to rank-preserving equivalences
		\[
		\Mod^{\vi,\et,\mathrm{proj}}(\mc O_{\mc E_R})
		\simeq
		\Rep_{\Z_p}^{\mathrm{free}}(G_{R_\infty})
		\]
		and equivalences between $p$-power torsion \'{e}tale $\vi$-modules and finite $\Z_p$-torsion representations of $G_{R_\infty}$.
	\end{theorem}
	\begin{proof}
		Recall that $E_R=\mc O_{\mc E_R}/p=(\mf S_R/p)[u^{-1}]$. The ring $\mf S_{R^0}/p$ is the $(T_1\cdots T_m)$-adic completion of
		$k[T_1,\dots,T_m,T_{m+1}^{\pm1},\dots,T_d^{\pm1}]$.
		It is regular, since completion preserves regularity for this excellent Noetherian ring. Regularity is preserved by the $u$-completely \'{e}tale extension to $\mf S_R/p$ and by localization at $u$. Hence $E_R$ is regular, and in particular normal. By Corollary
		\ref{cor:fet-comparison}, after choosing compatible geometric base points, we have
		\[
		\pi_1^{\et}(\Spec E_R)\simeq G_{R_\infty}.
		\]
		
		Objects annihilated by $p$ are automatically projective over $E_R$ (see \cite[\textsection 7.2]{kim2015relative}). For these, the required equivalence is the Artin--Schreier correspondence of
		\cite[Prop.~3.4]{bhatt2021prismatic}, applied to $E_R$, together with the preceding identification of fundamental groups. The general result follows by d\'{e}vissage through the powers of $p$ and passage to inverse limits. More precisely, this is the argument of \cite[Prop.~7.3]{kim2015relative}; its proof uses only the
		characteristic-$p$ correspondence, the fixed-point identities of Lemma \ref{lem:galois-fixed-points-of-completion}, and the compatible Frobenius of Lemma \ref{lem:frob-lift-etale-phi-ring}, all of which hold in the present setting. The same argument shows that the
		equivalence is exact and compatible with tensor products, and that it preserves ranks in the projective case.
	\end{proof}
	\subsection{Evaluation of Laurent \texorpdfstring{$F$}{F}-crystals}
	\begin{proposition}\label{prop:laurent-f-crystal-to-etale-phi-module}
		Let $(\mc E,\vi_{\mc E})$ be a Laurent $F$-crystal on $(X,M_X)_\Prism$, $T = \mc E(\Ainf)^{\vi = 1}$ the associated $G_R$-representation, and $(\mc M,\vi_{\mc M})$ the \'{e}tale $\vi$-module given by evaluation of $(\mc E,\vi_{\mc E})$ on the Breuil--Kisin log prism $(\mf S_R,(E),M_{\Spf \mf S_R})$. Then
		\[T_{\mc O_{\mc E_R}}(\mc M) \simeq T|_{G_{R_\infty}},\]
		where the right-hand side denotes the restriction of the $G_R$-representation $T$ along the inclusion $G_{R_\infty}\to G_R$.
	\end{proposition}
	\begin{proof}
		The natural map $\mf S_R\to W(\overline{R}^\flat):u\mapsto[\pi^\flat]$ naturally extends to $\mc O_{\mc E_R}\to W(\overline{R}^\flat[(\pi^\flat)^{-1}])$, and in turn to $\widehat{\mc O}_{\mc E_R}^{\mathrm{unr}}\to W(\overline{R}^\flat[(\pi^\flat)^{-1}])$. By definition of the Laurent crystal, we have
		\[
		\mc E\bigl(\Ainf(\overline{R})\bigr)
		\simeq
		W(\overline{R}^\flat[(\pi^\flat)^{-1}])\otimes_{\mc O_{\mc E_R}}\mc M.
		\]
		In particular, the associated $G_R$-representation is given by
		\[
		T
		\simeq
		\left(                      
		W(\overline{R}^\flat[(\pi^\flat)^{-1}])\otimes_{\mc O_{\mc E_R}}\mc M
		\right)^{\vi=1}.
		\]
		This is an isomorphism of $G_{R_\infty}$-representations, where $G_{R_\infty}$ acts on the right-hand side through $W(\overline{R}^\flat[(\pi^\flat)^{-1}])$, since it fixes the image of $\mf S_R$. By Theorem~\ref{thrm:semistable-etale-phi-modules}, there is a $\vi$- and $G_{R_\infty}$-equivariant isomorphism
		\[\widehat{\mc O}_{\mc E_R}^{\mathrm{unr}}\otimes_{\mc O_{\mc E_R}}\mc M\simeq \widehat{\mc O}_{\mc E_R}^{\mathrm{unr}}\otimes_{\Z_p}T_{\mc O_{\mc E_R}}(\mc M).\]
		Extending scalars to $W(\overline{R}^\flat[(\pi^\flat)^{-1}])$, taking $\vi$-invariants, and using $W(\overline{R}^\flat[(\pi^\flat)^{-1}])^{\vi=1}=\Z_p$, we obtain $T|_{G_{R_\infty}}\simeq T_{\mc O_{\mc E_R}}(\mc M)$.
	\end{proof}
	\subsection{Base change to Shilov points}
	We follow \cite[\textsection 7.4]{kim2015relative} almost \ti{verbatim}. Let $R$ be a semistable base ring as above, and let $\mf p_j$, $j=1,\dots,m$, be the minimal prime ideals of $R/p$ corresponding to the Shilov points of $\Spf R$. Recall that the morphisms $\iota_j:\Delta_j\to X$ induce ring maps $\iota_j^\sharp:R\to\mc O_{L_j}:=R_{\mf p_j}^\wedge$. Choose extensions $\overline{\iota}_j^\sharp:\overline{R}\to\mc O_{\overline{L_j}}$. Thus $\overline{\iota}_j^\sharp$ induces a continuous group homomorphism $G_{L_j}\to G_R$ and a continuous ring homomorphism $\overline{\iota}_j^\flat:\overline{R}^\flat\to\mc O_{\overline{L_j}}^\flat$. Let $\mf S_{L_j}$ and $\mc O_{\mc E_{L_j}}$ be as in Section~\ref{subsec:bk-log-prisms}. We define $\mf S_{L_j}^{\mathrm{unr}}$ and $\widehat{\mc O}_{\mc E_{L_j}}^{\mathrm{unr}}$ analogously to the semistable case (cf. \cite[\textsection 3]{moon2024strongly}). Thus $\mf S_R^{\mathrm{unr}}\subseteq W(\overline{R}^\flat)$ and $\mf S_{L_j}^{\mathrm{unr}}\subseteq W(\mc O_{\overline{L_j}}^\flat)$, and $W(\overline{\iota}_j^\flat):W(\overline{R}^\flat)\to W(\mc O_{\overline{L_j}}^\flat)$ carries $\mf S_R$ to $\mf S_{L_j}$ and $\widehat{\mf S}_R^{\mathrm{unr}}$ to $\widehat{\mf S}_{L_j}^{\mathrm{unr}}$, and commutes with Frobenius. We also obtain a map $\widehat{\mc O}_{\mc E_R}^{\mathrm{unr}}\to\widehat{\mc O}_{\mc E_{L_j}}^{\mathrm{unr}}$ commuting with Frobenius. Both maps are equivariant along the homomorphism $G_{\widetilde L_{j,\infty}}\to G_{R_\infty}$ defined below.
	
	Choose the compatible $p$-power roots used in the construction of $R_\infty$ so that $\overline{\iota}_j^\sharp$ carries them to compatible roots in $\overline{L_j}$. For each $i=1,\dots,d$ and $j = 1,\dots,m$, let $T_i\in \mc O_{L_j}$ denote the image of $T_i\in R$ under $\iota_j^\sharp$. Set \[
	\widetilde L_{j,\infty}^{\mathrm{nc}}
	:=
	\bigcup_{n\geq0}
	L_j(\pi^{1/p^n},T_1^{1/p^n},\dots,T_d^{1/p^n}),
	\quad\text{and}\quad
	\widetilde L_{j,\infty}
	:=
	(\widetilde L_{j,\infty}^{\mathrm{nc}})^\wedge.
	\]
	Then $\overline{\iota}_j^\sharp$ extends continuously to a map $R_\infty\longrightarrow
	\mc O_{\widetilde L_{j,\infty}}$
	and in turn induces a continuous homomorphism $
	G_{\widetilde L_{j,\infty}}\longrightarrow G_{R_\infty}$.
	Given a projective \'{e}tale $(\vi,\mc O_{\mc E_R})$-module $\mc M$, we therefore obtain a natural $G_{\widetilde L_{j,\infty}}$-equivariant map
	\begin{equation}\label{eq:etale-phi-base-change}
		T_{\mc O_{\mc E_R}}(\mc M)\to T_{\mc O_{\mc E_{L_j}}}(\mc O_{\mc E_{L_j}}\otimes_{\mc O_{\mc E_R}}\mc M),
	\end{equation}
	where $G_{\widetilde L_{j,\infty}}$ acts on the source via restriction along $G_{\widetilde L_{j,\infty}}\to G_{R_\infty}$. We claim that \eqref{eq:etale-phi-base-change} is an isomorphism. Both sides are finite free $\Z_p$-modules of the same rank, using Theorem \ref{thrm:semistable-etale-phi-modules} for the source and \cite[Prop. 7.3]{kim2015relative} for the target, so it suffices to show that the map is injective modulo $p$ (cf. \cite[\textsection 7.4]{kim2015relative}). The source modulo $p$ embeds into $(\mc O_{\mc E_R}^{\mathrm{unr}}/p)\otimes_{\mc O_{\mc E_R}}\mc M$, and similarly for the target. Since $\mc M$ is projective, we are reduced to the injectivity of $\mc O_{\mc E_R}^{\mathrm{unr}}/p\to\mc O_{\mc E_{L_j}}^{\mathrm{unr}}/p$. The source of this map is a filtered union of connected finite \'{e}tale algebras over the normal domain $E_R$. These are again domains, and are integral over $E_R$, so the injectivity follows from that of $E_R\to\mc O_{\mc E_{L_j}}/p$.
	
	\section{Strongly divisible modules and Breuil modules over CDVRs}
	\label{app:intrinsic-strongly-divisible}
	In this appendix, we restrict to the CDVR setup of \cite[\textsection 2]{moon2024strongly}. In particular, if $k':=\mc O_{L_0}/(p)$, we assume that $k'$ is an extension of the fixed perfect field $k$ with a finite $p$-basis, endow $\mc O_{L_0}$ with the unique Frobenius-compatible $W(k)$-algebra structure lifting $k\to k'$, and assume that $
	\mc O_L=\mc O_{L_0}\otimes_{W(k)}\mc O_K$ (hence $L=L_0\otimes_{K_0}K$). In particular, we take $\pi_L=\pi$ and $E_L(u)=E(u)$ in the notation of Section~\ref{subsec:bk-log-prisms}. These assumptions hold for the CDVRs $\mc O_{L_j}:=R_{(T_j)}^\wedge$ considered in this paper. Let $S_L$ be the resulting Breuil ring. We compare the category $\Mod^{\vi,h,\nabla,\mathrm{proj}}(S_L)$ of Definition \ref{def:relative-breuil-modules} with the category of strongly divisible lattices defined in \cite[Def. 4.3]{moon2024strongly}. In particular, we show that Breuil modules in the CDVR case give rise to strongly divisible lattices inside the $S_L$-module attached to a weakly admissible filtered $(\vi,N,\nabla)$-module, establishing the analogue of \cite[Prop. 2.3.4]{liu2008lattices} in the imperfect residue field case.  
	
	Fix $0\leq h\leq p-2$. Following \cite[\textsection 2.1]{moon2024strongly}, set $R_{0,g}$ to be the $p$-adic completion of $\varinjlim_{\vi}\mc O_{L_0}$, and let $k_g:=R_{0,g}/(p)$. Then $k_g$ is a perfect extension of $k$, and there is a Frobenius-compatible identification $R_{0,g}\simeq W(k_g)$. Let $b_g:\mc O_{L_0}\longrightarrow W(k_g)$ denote the resulting Frobenius-compatible $W(k)$-algebra map, and let $S_g$ be the corresponding classical Breuil ring. The map $b_g$ extends to $S_L\to S_g$. By the second paragraph in the proof of \cite[Prop. 5.5]{moon2024strongly}, the maps $S_L/(p^n)\longrightarrow S_g/(p^n)$ are faithfully flat for every $n\geq1$. The module of log differentials admits a decomposition
	\[
	\w^1_{S_L/\Z_p}
	\simeq
	S_L\,d\log u\oplus
	\left(S_L\otimes_{\mc O_{L_0}}
	\widehat\Omega^1_{\mc O_{L_0}/W(k)}\right).
	\]
	We can split the connection on an object $\ms M\in\Mod^{\vi,h,\nabla,\mathrm{proj}}(S_L)$ as
	\[
	\nabla_{\ms M}
	=(N_u\otimes d\log u,\nabla^0_{\ms M}),
	\]
	where $N_u$ is as in Section~\ref{subsec:log-crys-and-connection}. In particular, the derivation on $S_L$ underlying $N_u$ sends $u$ to $u$. This reverses the convention of \cite{moon2024strongly} and \cite{liu2008lattices}, where the monodromy operator sends $u$ to $-u$; when citing their results, we replace their monodromy operators $N$ by $-N$ without further comment. This adjustment is harmless, since the relation $N\vi=p\vi N$, the conditions on filtrations, and weak admissibility are unchanged under $N\mapsto-N$. Choose lifts $X_1,\ldots,X_b$ of a $p$-basis of $k'$ with $\vi(X_i)=X_i^p$, and let $N_{X_i}$ be the $d\log X_i$-component of $\nabla^0_{\ms M}$. Integrability implies that $N_u$ commutes with these components, while the horizontality condition in Definition \ref{def:relative-breuil-modules} gives the usual compatibilities with Frobenius, namely
	\[
	N_{u}\vi=p\vi N_{u},\quad\text{and}\quad N_{X_i}\vi = p\vi N_{X_i},\;1\leq i\leq b.
	\]
	The category $\Mod^{\vi,N}_{/S_g}$ of what we call \ti{abstract classical strongly divisible lattices} is defined in \cite[\textsection 2.3]{liu2008lattices}. Its intrinsic characterization is due to Breuil: see \cite[Thm. 2.2.3]{breuil2002integral}.
	\begin{lemma}\label{lem:perfect-base-change-strongly-divisible}
		Fix $\ms M\in\Mod^{\vi,h,\nabla,\mathrm{proj}}(S_L)$. Set $
		\ms M_g:=S_g\otimes_{S_L}\ms M$, and let $
		\Fil^h\ms M_g$ be the $p$-adic closure of $\operatorname{im}(S_g\otimes_{S_L}\Fil^h\ms M\to\ms M_g)$ inside $\ms M_g$. Then the pair $(\ms M_g,\Fil^h\ms M_g)$, equipped with the induced divided Frobenius and monodromy, is an object of the category $\Mod^{\vi,N}_{/S_g}$.
	\end{lemma}
	\begin{proof}
		The quotient $\ms M/\Fil^h\ms M$ is finite over $S_L/\Fil^hS_L\simeq\mf S_L/(E^h)$, and in particular finite over $\mc O_{L_0}$. It is $p$-torsion-free by Remark \ref{rem:quotient-pd-classical}, and therefore finite free over $\mc O_{L_0}$. Tensoring the quotient sequence modulo $p^n$ along $S_L/(p^n)\to S_g/(p^n)$ and taking inverse limits gives
		\[
		\ms M_g/\Fil^h\ms M_g
		\simeq W(k_g)\otimes_{b_g,\mc O_{L_0}}(\ms M/\Fil^h\ms M).
		\]
		In particular, $\ms M_g/\Fil^h\ms M_g$ is $p$-torsion-free. The divided Frobenius extends to a continuous map $\Fil^h\ms M_g\to\ms M_g$, and it follows easily that $\vi_h(\Fil^h\ms M_g)$ generates $\ms M_g$. The compatibility of $N_{u}$ with the filtration and divided Frobenius is exactly the $d\log u$-component of Griffiths transversality and horizontality. The base-changed coefficient connection is obtained by composing with the natural map
		\[
		W(k_g)\widehat\otimes_{b_g,\mc O_{L_0}}
		\widehat\Omega^1_{\mc O_{L_0}/W(k)}
		\longrightarrow
		\widehat\Omega^1_{W(k_g)/W(k)}.
		\]
		The target vanishes: indeed, reduction modulo $p$ gives $\widehat\Omega^1_{W(k_g)/W(k)}/p\simeq\Omega^1_{k_g/k}=0$, where the last equality follows because both $k_g$ and $k$ are perfect, hence $\widehat\Omega^1_{W(k_g)/W(k)} = 0$ by $p$-completeness. Thus the coefficient connection $\nabla_{\ms M}^0$ vanishes after applying $b_g$, while the operator $N_{u}$ remains. What we recover is precisely an object of the classical category $\Mod^{\vi,N}_{/S_g}$ of \cite{liu2008lattices}.
	\end{proof}
	Let $I_0:=\ker(S_L\xrightarrow{u\mapsto0}\mc O_{L_0})$, set $D:=D(\ms M):=(\ms M/I_0\ms M)[p^{-1}]$, $D_L:=L\otimes_{L_0}D$, and write $q:\ms M[p^{-1}]\to D$ for the projection. The ideal $I_0$ is stable under Frobenius, monodromy, and the coefficient derivations, so $D$ inherits operators $\vi_D$, $N_D$, and $\nabla_D$. Set $\ms D(D):=\ms D(D(\ms M)):=S_L[p^{-1}]\otimes_{L_0}D$, with Frobenius, monodromy, and coefficient connection
	\[
	\begin{aligned}
		\vi(f\otimes d)&=\vi(f)\otimes\vi_D(d),\\
		N_u(f\otimes d)&=u\frac{df}{du}\otimes d+f\otimes N_D(d),\\
		\nabla^0(f\otimes d)&=d^0f\otimes d+f\nabla_D(d),
	\end{aligned}
	\]
	where $d^0$ differentiates the $L_0$-coefficients and kills $u$. The full log connection is $N_u\otimes d\log u+\nabla^0$. Let $q_\pi:S_L[p^{-1}]\to L$ denote evaluation at $u=\pi$.
	
	Put $K_{g,0}:=W(k_g)[p^{-1}]$ and $K_g:=K_{g,0}\otimes_{K_0}K$. By \cite[Prop. 2.3.4(2)]{liu2008lattices}, which records the intrinsic characterization of strongly divisible modules due to Breuil, there is a weakly admissible filtered $(\vi,N)$-module $D_g$ over $K_{g,0}$. Its rational Breuil realization is
	\[
	\ms D(D_g):=S_g[p^{-1}]\otimes_{K_{g,0}}D_g,
	\]
	with the tensor product Frobenius and monodromy above. The same result supplies an isomorphism
	\begin{equation}\label{eq:classical-rational-realization-appendix}
		\ms D(D_g)\xrightarrow{\sim}\ms M_g[p^{-1}]
	\end{equation}
	compatible with Frobenius, monodromy, and filtration.\footnote{The weight is assumed to be positive in \cite[Assumption 2.3.1]{liu2008lattices}. When $h=0$, the linearization of $\vi_0$ on $\ms M_g$ is an isomorphism, and we take $D_g$ to be the reduction of $\ms M_g[p^{-1}]$ along $S_g[p^{-1}]\to K_{g,0}:u\mapsto0$, with $N=0$ and filtration concentrated in degree $0$ (also cf. \cite[Rem. 2.3.2(1)]{liu2008lattices})} Let
	$q_{\pi,g}:\ms D(D_g)\to(D_g)_{K_g}$ denote specialization at $u=\pi$. The filtration on $\ms D(D_g)$ is defined recursively by $\Fil^0\ms D(D_g)=\ms D(D_g)$ and
	\[
	\Fil^{i+1}\ms D(D_g)
	=
	\left\{
	x\in\ms D(D_g)
	\ \middle|\
	N(x)\in\Fil^i\ms D(D_g),\
	q_{\pi,g}(x)\in\Fil^{i+1}(D_g)_{K_g}
	\right\}.
	\]
	\begin{lemma}\label{lem:specialization-breuil-filtration}
		For every $i\geq 0$, 
		\begin{equation}\label{eq:specialization-of-breuil-filtration}
			q_{\pi,g}\bigl(\Fil^i\ms D(D_g)\bigr)
			=
			\Fil^i(D_g)_{K_g}.
		\end{equation}
	\end{lemma}
	\begin{proof}
		Write $\ms D_g:=\ms D(D_g)$ and $q:=q_{\pi,g}$. The inclusion $
		q\bigl(\Fil^i\ms D_g\bigr)
		\subseteq\Fil^i(D_g)_{K_g}$ is tautological, so we show the reverse inclusion. Observe that the recursive definition of the filtration gives
		\begin{equation}\label{eq:recursive-filtration-jet-criterion}
			x\in\Fil^i\ms D_g
			\quad\Longleftrightarrow\quad
			q\bigl(N^a(x)\bigr)\in
			\Fil^{i-a}(D_g)_{K_g}
			\quad\text{for }0\leq a\leq i.
		\end{equation}
		Fix $y\in\Fil^i(D_g)_{K_g}$ and choose $x_0\in\ms D_g$ such that $q(x_0)=y$: such a lift exists because $S_g[p^{-1}]\to K_g:u\mapsto\pi$ is surjective. For $i=0,1$, this lift already suffices. Set $c:=q\bigl(N(E(u))\bigr)
		=\pi E'(\pi)\neq 0$. We will successively modify $x_0$ by multiples of $E,E^2,\ldots,E^{i-1}$. For $z\in\ms D_g$ and integers
		$a,b\geq0$, the Leibniz rule gives
		\begin{equation}\label{eq:monodromy-jets-E-powers}
			q\bigl(N^a(E^bz)\bigr)=0
			\quad\text{if }a<b,
		\end{equation}
		because every term in the iterated Leibniz expansion still contains a factor of $E$. If $a=b$, the only terms which survive specialization are those in which each of the $b$ factors of $E$ is differentiated exactly once, which simplifies to
		\begin{equation}\label{eq:leading-monodromy-jet}
			q\bigl(N^b(E^bz)\bigr)=b!c^bq(z)
		\end{equation} 
		for any $z\in\ms D_g$. The scalar $b!c^b$ is invertible in $K_g$. Suppose inductively that, for some $1\leq b<i$, we have
		constructed $x_{b-1}\in\ms D_g$ such that $
		q(x_{b-1})=y$ and $q\bigl(N^a(x_{b-1})\bigr)=0$ for each $1\leq a<b$. Choose $z_b\in\ms D_g$ lifting $-\frac{q(N^b(x_{b-1}))}{b!c^b}$ (note that we cannot divide by $c$ in $\ms D_g$, as $c\in K_g$), and set $x_b:=x_{b-1}+E^bz_b$. Since $q(E)=0$, we still have $q(x_b)=y$. Equations
		\eqref{eq:monodromy-jets-E-powers} and
		\eqref{eq:leading-monodromy-jet} show that $q\bigl(N^a(x_b)\bigr)=0$ for $1\leq a\leq b$. Carrying out this construction for
		$b=1,\ldots,i-1$, we obtain an element
		$x:=x_{i-1}$ such that $
		q(x)=y$ and $q(N^a(x))=0$ for all $1\leq a<i$. Since zero belongs to every step of the filtration, criterion \eqref{eq:recursive-filtration-jet-criterion} implies that $x\in\Fil^i\ms D_g$. Hence every element of $\Fil^i(D_g)_{K_g}$ lifts to $\Fil^i\ms D_g$, proving the asserted surjectivity.
	\end{proof}
	\begin{lemma}\label{lem:recover-breuil-filtration}
		For $0\leq i\leq h$, one has
		\[
		\Fil^i(D_g)_{K_g}
		=
		q_{\pi,g}
		\left(
		\left\{
		x\in\ms D(D_g)
		\ \middle|\
		E(u)^{h-i}x\in\Fil^h\ms D(D_g)
		\right\}
		\right).
		\]
	\end{lemma}
	\begin{proof}
		If $y\in\Fil^i(D_g)_{K_g}$, equation \eqref{eq:specialization-of-breuil-filtration} allows us to choose a lift $x\in\Fil^i\ms D(D_g)$ of $y$. Set $j = h-i$. Since the Breuil filtration is multiplicative, we have $E(u)^{j}x\in\Fil^h\ms D(D_g)$. This proves one inclusion.
		
		Conversely, suppose that $E(u)^jx\in\Fil^h\ms D(D_g)$. The recursive filtration gives $N^j(E(u)^jx)\in\Fil^i\ms D(D_g)$. Applying \eqref{eq:leading-monodromy-jet}, we obtain
		\[
		q_{\pi,g}
		\left(N^j\bigl(E(u)^jx\bigr)\right)
		=
		j!\bigl(\pi E'(\pi)\bigr)^j
		q_{\pi,g}(x).
		\]
		The left side belongs to $\Fil^i(D_g)_{K_g}$ by definition. Invertibility of $j!(\pi E'(\pi))^j$ in $K_g$ therefore gives $q_{\pi,g}(x)\in\Fil^i(D_g)_{K_g}$, proving the reverse inclusion.
	\end{proof}
	The Breuil--Kisin equivalence of Proposition \ref{prop:equivalence-of-cat-bk-and-b}, applied to $\mf S_L\to S_L$, writes the underlying Breuil module as $\ms M\simeq S_L\otimes_{\vi,\mf S_L}\mf M$ for a finite free Breuil--Kisin module $\mf M$ of height at most $h$; for $h>0$, this is also \cite[Thm. 5.1.3(1)]{gao2020integral}. Applying \cite[Lem. 4.2]{du2024completed} to $\mf M$ (see also \cite[Lem. 4.19]{moon2024strongly}) gives a unique Frobenius-compatible section $s:D\to\ms M[p^{-1}]$ of $q$ and an isomorphism
	\begin{equation}\label{eq:rational-descent-appendix}
		\iota:=1\otimes s:S_L[p^{-1}]\otimes_{L_0}D\xrightarrow{\sim}\ms M[p^{-1}]
	\end{equation}
	of $S_L[p^{-1}]$-modules. This application only uses finite height and projectivity of $\mf M$, not a prior realization by a Galois representation. Let $q_{\pi,\ms M}:=(q_\pi\otimes1)\iota^{-1}$ and, for $0\le i\le h$, set $F^i\ms M:=\{x\in\ms M:E(u)^{h-i}x\in\Fil^h\ms M\}$. We endow $D_L$ with the decreasing filtration
	\[
	\Fil^iD_L:=\begin{cases}
		D_L&i<0,\\
		q_{\pi,\ms M}((F^i\ms M)[p^{-1}])&0\le i\le h,\\
		0&i>h.
	\end{cases}
	\]
	Thus, just as for $\ms D(D_g)$, we can equip $\ms D(D)$ with the recursively defined filtration given by $\Fil^i\ms D(D)=\ms D(D)$ for $i\leq 0$, and 
	\[
	\Fil^{i+1}\ms D(D)
	=\left\{x\in\ms D(D):N_u(x)\in\Fil^i\ms D(D),\ (q_\pi\otimes1)(x)\in\Fil^{i+1}D_L\right\}
	\]
	for any $i\geq 0$.
	
	\begin{lemma}\label{lem:rational-descent-strongly-divisible}
		The isomorphism
		\[\iota:\ms D(D(\ms M))\xrightarrow{\sim}\ms M[p^{-1}]\]
		provided by \eqref{eq:rational-descent-appendix} commutes with Frobenius, monodromy, and connection, and satisfies
		\[
		\iota(\Fil^h\ms D(D(\ms M)))=(\Fil^h\ms M)[p^{-1}].
		\]
		Moreover, the natural isomorphism
		\[
		K_{g,0}\otimes_{b_g,L_0}D(\ms M)
		\simeq D_g
		\]
		is compatible with Frobenius, monodromy, and the filtrations after extension to $K_g$.
	\end{lemma}
	\begin{proof}
		By Lemma \ref{lem:perfect-base-change-strongly-divisible} and \eqref{eq:classical-rational-realization-appendix}, we obtain the comparison 
		\[\ms D(D_g)\simeq S_{g}[p^{-1}]\otimes_{b_g,S_L[p^{-1}]}\ms D(D).\] Reduction modulo $I_{0,g}:=\ker(S_g\xrightarrow{u\mapsto0}W(k_g))$ identifies $K_{g,0}\otimes_{b_g,L_0}D$ with $D_g$; uniqueness of the section identifies the base change of $\iota$ with the classical comparison.
		
		We first prove that $s$ is horizontal. Let $N$ denote $N_u$ or $N_{X_i}$, and denote the induced operators on $\ms M[p^{-1}]$ and $D$ by $N_{\ms M}$ and $N_D$. The Leibniz terms cancel in $\delta_N:=N_{\ms M}s-sN_D$, so this is an $L_0$-linear map. It vanishes modulo $I_0$ and satisfies
		\begin{equation}\label{eq:delta-phi=p-phi-delta}
			\delta_N\vi_D=p\vi_{\ms M}\delta_N.
		\end{equation}
		Under $\iota$ and the injection $S_L[p^{-1}]\hookrightarrow L_0[[u]]$ (cf. \cite[Not. 3.2.4]{gao2020integral}), expand $\iota^{-1}\delta_N=\sum_{m\geq1}u^m\delta_m$, with $\delta_m\in\operatorname{Hom}_{L_0}(D,D)$. Equation \eqref{eq:delta-phi=p-phi-delta} becomes
		\[
		\sum_{m\geq1}u^m\delta_m\vi_D
		=p\sum_{m\geq1}u^{pm}\vi_D\delta_m.
		\]
		If $n$ is the least index with $\delta_n\neq0$, the coefficient of $u^n$ on the right is zero. Thus $\delta_n\vi_D=0$. Since the linearized Frobenius on $D$ is an isomorphism, $\vi_D(D)$ spans $D$, contradicting $\delta_n\neq0$. Hence $s$ is horizontal. Integrability and quasi-nilpotence descend to the stable lattice $\ms M/I_0\ms M$, and nilpotence of monodromy follows by the faithful extension to $D_g$.
		
		We now verify the filtration comparison using the modules $F^i\ms M$ defined above. If $h=0$, then $\Fil^0\ms M=\ms M$ and the filtrations on $D_L$ and $(D_g)_{K_g}$ are both concentrated in degree $0$, so there is nothing to check. We may therefore assume that $h\geq1$. Since $E^h\ms M\subseteq\Fil^h\ms M$, we have $F^0\ms M=\ms M$ and $\Fil^0D_L=D_L$. Moreover, $F^{i+1}\ms M\subseteq F^i\ms M$, so their images under $q_{\pi,\ms M}$ form a decreasing filtration. Since
		\[
		S_L/\Fil^hS_L\simeq\mc O_{L_0}[u]/(E^h),
		\]
		both $\ms M/\Fil^hS_L\ms M$ and $\ms M/\Fil^h\ms M$ are finite $\mc O_{L_0}$-modules. For $0\leq i\leq h$, we have
		\[
		\frac{F^i\ms M}{\Fil^hS_L\ms M}
		=
		\ker\left(
		\frac{\ms M}{\Fil^hS_L\ms M}
		\xrightarrow{\ E^{h-i}\ }
		\frac{\ms M}{\Fil^h\ms M}
		\right).
		\]
		Since $q_\pi(\Fil^hS_L)=0$, the map $q_{\pi,\ms M}$ factors through
		$\ms M/\Fil^hS_L\ms M$, hence
		\[
		\Fil^iD_L
		=
		\operatorname{im}\left(
		\left(
		\frac{F^i\ms M}{\Fil^hS_L\ms M}
		\right)[p^{-1}]
		\xrightarrow{\ q_{\pi,\ms M}\ }
		D_L
		\right).
		\]
		Now $W(k_g)$ is flat over $\mc O_{L_0}$, so we have identifications
		\[
		W(k_g)\otimes_{\mc O_{L_0}}
		\frac{\ms M}{\Fil^hS_L\ms M}
		\simeq
		\frac{\ms M_g}{\Fil^hS_g\ms M_g},
		\quad\text{and}\quad
		W(k_g)\otimes_{\mc O_{L_0}}
		\frac{\ms M}{\Fil^h\ms M}
		\simeq
		\frac{\ms M_g}{\Fil^h\ms M_g}.
		\]
		Hence base change identifies the displayed kernel with
		\[
		\ker\left(
		\frac{\ms M_g}{\Fil^hS_g\ms M_g}
		\xrightarrow{\ E^{h-i}\ }
		\frac{\ms M_g}{\Fil^h\ms M_g}
		\right)
		=
		\frac{F^i\ms M_g}{\Fil^hS_g\ms M_g},
		\]
		and $q_{\pi,\ms M}$ becomes $q_{\pi,g}$. It follows that
		\[
		K_g\otimes_L\Fil^iD_L
		=
		q_{\pi,g}((F^i\ms M_g)[p^{-1}]).
		\]
		Lemma \ref{lem:recover-breuil-filtration} identifies the right-hand side
		with $\Fil^i(D_g)_{K_g}$, and therefore
		\[
		K_g\otimes_L\Fil^iD_L
		=
		\Fil^i(D_g)_{K_g},\quad\text{for }0\leq i\leq h.
		\]
		We now follow the intersection argument of \cite[Lem. 4.15]{du2024completed}, as used in the semistable setting in \cite[Lem. 4.5]{du2024log}. View $\ms D(D)$ inside $\ms D(D_g)$ using the natural injection $S_L\hookrightarrow S_g$. The preceding equality gives $D_L\cap\Fil^i(D_g)_{K_g}=\Fil^iD_L$. Since monodromy and specialization commute with this inclusion, induction in the recursive definition gives
		\[
		\ms D(D)\cap\Fil^i\ms D(D_g)=\Fil^i\ms D(D),
		\quad \text{for }i\geq0.
		\]
		On the other hand, the quotient identification in Lemma \ref{lem:perfect-base-change-strongly-divisible} makes the map
		\[
		(\ms M/\Fil^h\ms M)[p^{-1}]\longrightarrow(\ms M_g/\Fil^h\ms M_g)[p^{-1}]
		\]
		injective. Taking kernels of the quotient maps therefore gives
		\[
		\ms M[p^{-1}]\cap(\Fil^h\ms M_g)[p^{-1}]
		=(\Fil^h\ms M)[p^{-1}].
		\]
		The classical comparison identifies the two filtrations over $S_g[p^{-1}]$, so these two intersection identities imply
		\[
		\iota\bigl(\Fil^h\ms D(D)\bigr)
		=(\Fil^h\ms M)[p^{-1}].
		\]
		Finally, we check that the coefficient connection $\nabla_D$ lowers the filtration on $D_L$. As $E(u)\in W(k)[u]$, we have $N_{X_j}(E)=0$. For $1\leq i\leq h$ and $x\in F^i\ms M$, Griffiths transversality for $\ms M$ gives
		\[
		E^{h-i+1}N_{X_j}(x)
		=E N_{X_j}(E^{h-i}x)\in\Fil^h\ms M,
		\]
		and hence $N_{X_j}(F^i\ms M)\subseteq F^{i-1}\ms M$. Horizontality of $\iota$ and the fact that the coefficient derivations commute with evaluation at $u=\pi$ show that $q_{\pi,\ms M}$ commutes with these operators. Applying $q_{\pi,\ms M}$ after inverting $p$, and extending $\nabla_D$ $K$-linearly to $D_L$, gives
		\[
		\nabla_D(\Fil^iD_L)\subseteq
		\Fil^{i-1}D_L\otimes_{\mc O_{L_0}}\widehat\Omega^1_{\mc O_{L_0}/W(k)}.
		\]
		For the remaining indices this follows from $\Fil^iD_L=D_L$ for $i\leq0$ and $\Fil^iD_L=0$ for $i>h$. The induction in the proof of \cite[Lem. 4.2]{moon2024strongly} now gives Griffiths transversality for the full recursive filtration on $\ms D(D)$.
	\end{proof}
	\begin{lemma}\label{lem:weak-admissibility-descends}
		The filtered $(\vi,N,\nabla)$-module $D(\ms M)$ is weakly admissible.
	\end{lemma}
	\begin{proof}
		By Lemma \ref{lem:rational-descent-strongly-divisible}, $D_g$ is the filtered base change of $D(\ms M)$. Extension from $L$ to $K_g$ preserves the dimensions of the graded pieces, and $b_g:L_0\to K_{g,0}$ preserves the $p$-adic valuation. Hence Hodge and Newton numbers are unchanged, giving
		\[
		t_H(D(\ms M))=t_H(D_g)=t_N(D_g)=t_N(D(\ms M)).
		\]
		For any $(\vi,N)$-stable subspace $D'\subseteq D(\ms M)$ with its induced filtration, set $D'_g:=K_{g,0}\otimes_{b_g,L_0}D'$. Flatness identifies its induced filtration with the scalar extension of that on $D'$. The weak admissibility of $D_g$ therefore gives
		\[
		t_H(D')=t_H(D'_g)\leq t_N(D'_g)=t_N(D').
		\]
		This proves weak admissibility of $D(\ms M)$.
	\end{proof}
	
	\begin{theorem}\label{thrm:intrinsic-moon}
		Let $0\leq h\leq p-2$. Every $\ms M\in\Mod^{\vi,h,\nabla,\mathrm{proj}}(S_L)$ admits a canonical weakly admissible filtered $(\vi,N,\nabla)$-module $D(\ms M)$ and an identification
		\[
		\ms M[p^{-1}]\simeq\ms D(D(\ms M))
		\]
		under which $\ms M$ is a strongly divisible lattice in the sense of \cite[Def. 4.3]{moon2024strongly}. In particular, the functor from Moon's category of strongly divisible lattices of weight $h$ over $S_L$ to $
		\Mod^{\vi,h,\nabla,\mathrm{proj}}(S_L)$ given by forgetting the ambient weakly admissible filtered $(\vi,N,\nabla)$-module is an equivalence. 
	\end{theorem}
	\begin{proof}
		Lemmas \ref{lem:rational-descent-strongly-divisible} and \ref{lem:weak-admissibility-descends} show that every object $\ms M$ of $\Mod^{\vi,h,\nabla,\mathrm{proj}}(S_L)$ is a strongly divisible lattice in $\ms D(D(\ms M))$ except for the equality $\Fil^h\ms M=\ms M\cap\Fil^h\ms M[p^{-1}]$ which follows as the quotient $\ms M/\Fil^h\ms M$ is $p$-torsion-free (Remark \ref{rem:quotient-pd-classical}).
		
		Conversely, let $\ms M$ be a strongly divisible lattice in $\ms D(D)$ in the sense of \cite[Def. 4.3]{moon2024strongly}. The equality $\Fil^h\ms M=\ms M\cap\Fil^h\ms D(D)$ implies that $Q:=\ms M/\Fil^h\ms M$ is $p$-torsion-free. Moreover, $Q$ is finite over $S_L/\Fil^hS_L\simeq\mf S_L/(E^h)$, so Remark \ref{rem:quotient-pd-classical} gives $\operatorname{pd}_{\mf S_L}(Q)\leq1$. The remaining filtration, monodromy, and connection conditions are inherited from $\ms D(D)$. The only non-formal point is the generation axiom for the divided Frobenius. It follows from weak admissibility by \cite[Lem. 4.4]{moon2024strongly}; the proof there is the argument of \cite[Prop. 2.1.3]{breuil1999representations}. Thus forgetting the ambient rational module does indeed produce an object of $\Mod^{\vi,h,\nabla,\mathrm{proj}}(S_L)$.
		
		The two constructions are quasi-inverse. Starting from an object $\ms M\in\Mod^{\vi,h,\nabla,\mathrm{proj}}(S_L)$, the preceding lemmas recover its rational module and filtration. Starting from a strongly divisible lattice $\ms M\subseteq\ms D(D)$, taking the quotient by $I_0$ recovers $D$, while Lemmas \ref{lem:specialization-breuil-filtration} and \ref{lem:recover-breuil-filtration}, whose proofs apply verbatim to $\ms D(D)$ over $L$, recover its filtration from $\Fil^h\ms M$. Finally, a morphism of objects in $\Mod^{\vi,h,\nabla,\mathrm{proj}}(S_L)$ preserves each $F^i\ms M$, and uniqueness of the Frobenius-compatible sections makes $\iota$ functorial. The induced map on $D$ therefore preserves its filtration, Frobenius, monodromy, and connection.
	\end{proof}
	
	\begin{corollary}\label{cor:equiv-in-imperfect-case}
		Let $0\leq h\leq p-2$. The functor
		\[
		T_{\mathrm{cris}}:
		\Mod^{\vi,h,\nabla,\mathrm{proj}}(S_L)
		\xrightarrow{\sim}
		\Rep_{\Z_p,[0,h]}^{\mathrm{st}}(G_L),\quad
		\ms M\mapsto\bigl(\Acris(\mc O_{\overline{L}})\widehat\otimes_{S_L}\Fil^h\ms M\bigr)^{\vi_h=1},
		\]
		with $G_L$-action given by the Taylor formula \eqref{eq:galois-action-taylor-formula}, is an equivalence of categories.
	\end{corollary}
	\begin{proof}
		By Theorem \ref{thrm:intrinsic-moon}, $\Mod^{\vi,h,\nabla,\mathrm{proj}}(S_L)$ is Moon's category of strongly divisible lattices of weight $h$. Since the monodromy operator of \cite{moon2024strongly} is $-N_u$, the formula \eqref{eq:galois-action-taylor-formula} is the one in \cite[(4.1)]{moon2024strongly}. To keep track of variance, write
		\[
		T_{\mathrm{cris}}^{\vee}(\ms P)
		:=\operatorname{Hom}_{S_L,\Fil,\vi_h}
		\bigl(\ms P,\Acris(\mc O_{\overline{L}})\bigr)
		\]
		for Moon's contravariant realization. For a strongly divisible lattice $\ms P$, let $\ms P^\vee$ be its Cartier dual, with
		\[
		\Fil^h\ms P^\vee
		=
		\{f\in\operatorname{Hom}_{S_L}(\ms P,S_L)
		\mid f(\Fil^h\ms P)\subseteq\Fil^hS_L\},
		\]
		and with the dual divided Frobenius, monodromy, and connection. By \cite[Lem. 4.12]{moon2024strongly}, the assignment $\ms P\mapsto\ms P^\vee$ is an involutive anti-equivalence on the underlying modules without connection. It is compatible with the connections: if $N$ denotes $N_u$ or $N_{X_i}$, then for $f\in\Fil^h\ms P^\vee$ and $x\in\Fil^h\ms P$ we have
		\[
		(E\,N(f))(x)=E\,N(f(x))-f(E\,N(x))\in\Fil^hS_L,
		\]
		which is Griffiths transversality for $\ms P^\vee$. Applying $\vi_h$ to this identity gives horizontality of $\vi_h$ on $\ms P^\vee$, as $\vi_h(\Fil^h\ms P)$ generates $\ms P$. Applying \cite[Lem. 4.15]{moon2024strongly} to $\ms P^\vee$, and using $(\ms P^\vee)^\vee\simeq\ms P$, the evaluation pairing gives a natural isomorphism
		\[
		T_{\mathrm{cris}}^{\vee}(\ms P^\vee)
		\xrightarrow{\sim}
		\left(
		\Acris(\mc O_{\overline{L}})\widehat\otimes_{S_L}\Fil^h\ms P
		\right)^{\vi_h=1}
		=
		T_{\mathrm{cris}}(\ms P).
		\]
		This identification is $G_L$-equivariant. Indeed, the connection and monodromy on $\ms P^\vee$ are defined by requiring the evaluation pairing $\ms P\otimes\ms P^\vee\to S_L$ to be horizontal, and the $G_L$-actions on both sides are obtained from the corresponding Taylor formulas. Hence evaluation intertwines the two actions.
		
		Moon's functor $T_{\mathrm{cris}}^{\vee}$ is an anti-equivalence onto the category of lattices in semistable representations with Hodge--Tate weights in $[0,h]$ by \cite[Thm. 4.22]{moon2024strongly}. Its composite with the Cartier-dual anti-equivalence is therefore a covariant equivalence, and the displayed isomorphism identifies this composite with $T_{\mathrm{cris}}$.
	\end{proof}
	\bibliographystyle{amsalpha}
	\bibliography{mybib}
\end{document}